\documentclass[screen]{aomart}
\usepackage{amssymb,microtype,tikz}
\definecolor{navigationred}{RGB}{255,0,0}
\definecolor{citationblue}{RGB}{0,0,255}
\hypersetup{bookmarksdepth=3,linktoc=page,linkcolor=navigationred,
  citecolor=citationblue,urlcolor=citationblue}
\doinumber{}
\copyrightnote{}
\numberwithin{equation}{section}
\theoremstyle{plain}
\newtheorem{theorem}{Theorem}[section]
\newtheorem{lemma}[theorem]{Lemma}
\newtheorem{proposition}[theorem]{Proposition}
\newtheorem{corollary}[theorem]{Corollary}
\theoremstyle{definition}

\theoremstyle{remark}
\newtheorem{remark}[theorem]{Remark}
\newcommand{\R}{\mathbb R}
\newcommand{\B}{\mathbb B}
\newcommand{\Sph}{\mathbb S}
\newcommand{\dd}{\,\mathrm d}
\newcommand{\MA}{\operatorname{MA}}
\newcommand{\supp}{\operatorname{supp}}

\newcommand{\diag}{\operatorname{diag}}
\newcommand{\diam}{\operatorname{diam}}
\newcommand{\tr}{\operatorname{tr}}
\newcommand{\dist}{\operatorname{dist}}
\newcommand{\inter}{\operatorname{int}}
\newcommand{\dom}{\operatorname{dom}}

\newcommand{\bb}{\overline B}
\newcommand{\sph}{\Sph^{d-1}}
\newcommand{\ds}{\dd\sigma}
\newcommand{\pr}{\mathbb P}
\newcommand{\contentsgroup}[1]{%
  \addtocontents{toc}{\protect\par\protect\smallskip
    \protect\noindent\protect\textit{#1}\protect\par\protect\nobreak}}
\title[A singular equation and the center-outward median]{A singular Monge--Amp\`ere equation and the center-outward median}
\author{Qihang Wang}
\givenname{Qihang}
\surname{Wang}
\address{School of Mathematical Sciences, Peking University, Beijing 100871, China}
\email{2501110049@stu.pku.edu.cn}
\author{Weiye Li}
\givenname{Weiye}
\surname{Li}
\address{Department of Automation, Tsinghua University, Beijing 100084, China}
\email{liwy25@mails.tsinghua.edu.cn}
\subject{primary}{matsc2020}{35J96}
\subject{primary}{matsc2020}{49Q22}
\subject{secondary}{matsc2020}{52A20}
\subject{secondary}{matsc2020}{62H05}
\begin{document}
\begingroup\setbox0=\hbox{\normalsize$\mathbb R^d\lesssim\Theta$}\endgroup
\begin{abstract}
In dimension $d\ge2$ we prove that entire convex Alexandrov solutions
of $\det D^2u=c|x|^{1-d}$, $c>0$, have quantized
growth at infinity. Subtract the tangent plane at zero and set
$M(R)=\max_{|x|=R}u(x)$. Without any growth assumption, we show that
$\log M(R)/\log R\to1+1/k$ for some $k\in\{1,\ldots,d\}$ and that
$u(Rx)/M(R)$ converges locally uniformly to $|P_E x|^{1+1/k}$,
where $P_E$ projects orthogonally onto a unique $k$-dimensional subspace $E$.
Every $k$ occurs. Only the radial solution has $k=d$.
In the plane every nonradial solution satisfies $M(R)\sim c_uR^2/\log R$.
Growth quantization persists under sufficiently small relative perturbations
of the measure. The proof uses a monotonicity formula for dual sections
that survives collapse to a subspace.

Although $|x|^{1-d}\dd x$ is not doubling on ellipsoids, any convex
function $u$ whose Monge--Amp\`ere measure is comparable to it near zero
is differentiable there and satisfies the sharp estimate
$\mathrm{diam}\,\partial u(\overline B_r)\asymp r^{1/d}$.

This yields a unique center-outward median for open convex supports
with local two-sided density bounds up to the boundary.
At a boundary median the missing ranks form the intersection of the open
unit ball with the outer normal cone. The possible dimensions
are exactly the integers $j$ with $0<2j<d-1$. Rank loss first occurs in
dimension four.
\end{abstract}
\maketitle
\thispagestyle{plain}

\contentsgroup{I. Regularity and rigidity}
\section{Introduction}\label{sec:intro}

For $x=(x',x_d)\in\R^d$, $d\ge2$, consider the convex functions
\[
 u_0(x)=\frac{d}{d+1}|x|^{1+1/d},\qquad
 u_1(x)=|x_d|+\frac{d-1}{d}|x'|^{1+1/(d-1)} .
\]
Their slopes over the closed ball $r\bb$ fill the sets
\[
 \partial u_0(r\bb)=r^{1/d}\bb,\qquad
 \partial u_1(r\bb)=r^{1/(d-1)}\overline{\B}^{d-1}\times[-1,1].
\]
Both volumes are proportional to $r$. Yet as $r\downarrow0$, one slope
image shrinks to a point while the other collapses onto a segment. The
difference lies in the angular distribution of the Monge--Amp\`ere
measure: for $u_0$ the density is proportional to $|x|^{1-d}$ with
uniform directions on $\sph$, whereas for $u_1$ all mass concentrates on
the hyperplane $x_d=0$.

Up to normalization, $|x|^{1-d}$ is the only radial density for which
the mass of every centered ball is proportional to its radius.
Normalized on the unit ball, it gives the spherical uniform reference
measure of center-outward optimal transport,
multivariate ranks and quantiles \cite{cghh,hallin}. The concentration
of mass near the tip of a thin cylinder with one end at zero prevents
doubling on convex sets. Does comparison with this singular measure
nevertheless force differentiability at zero? How fast can the slope
image of a shrinking ball contract?

We prove that two-sided comparison with the measure of $u_0$ near zero
forces the slope image to contract at the sharp rate $r^{1/d}$. At infinity, even
the exact measure of $u_0$ allows anisotropic collapse. Subtract the
tangent plane at zero from an entire solution. Without any growth
hypothesis, we show that the solution selects an integer
$k\in\{1,\ldots,d\}$, grows with exponent $1+1/k$ and has a unique
limiting profile depending on $k$ variables. For $2\le k<d$, separate
rescalings in the two sets of directions recover a sum of a radial
power and a support function, as in $u_1$.

Blow-up at the origin links the local and global problems through
rigidity. When the rescaled measures tend to the radial model,
each blow-up solves the exact equation and grows at most as
$O(|x|^{1+1/d})$. Rigidity at this slowest rate forces it to be radial.
In center-outward transport, slopes at rank zero form the multivariate
median: local regularity makes the median a single point $m$, while
contact-dimension bounds and blow-up rigidity govern whether $m$ can hit
the boundary of the support and swallow a cone of nonzero ranks.

\subsection{The size of the slope image}
Let $B=\B^d$ be the open unit ball, $\omega_d=|B|$ and $\sigma$
probability area on $\sph=\partial B$. Write
\begin{equation}\label{eq:source}
 \mathcal U(\dd x)=\dd r\ds(\theta)=c_d|x|^{1-d}\dd x,\qquad
 x=r\theta,\qquad c_d=(d\omega_d)^{-1}.
\end{equation}
Thus $\mathcal U(rB)=r$. We use the full Alexandrov Monge--Amp\`ere
measure $\MA_u(A)=|\partial u(A)|$, the Lebesgue volume of the union of
all subgradients over $A$ \cite{gutierrez,figallibook}. Suppose that on
some ball about zero,
\begin{equation}\label{eq:measure}
                c\mathcal U\le\MA_u\le C\mathcal U
                       \qquad(0<c\le C<\infty).
\end{equation}
For the radial model, $\nabla u_0(r\theta)=r^{1/d}\theta$ and
$\MA_{u_0}=\omega_d\mathcal U$. We establish its sharp pointwise and
subgradient scaling without any symmetry assumption. Throughout we write
$\lesssim$ and $\asymp$ for one-sided and two-sided bounds up to
positive constants independent of scale.

\begin{theorem}[Local regularity]\label{th:local}
Let $u$ be finite and convex near zero and satisfy \eqref{eq:measure}
there. Then $u$ is differentiable at zero. After subtraction of its
tangent plane,
\begin{equation}\label{eq:localrate}
  0\le u(x)\le C'|x|^{1+1/d},\qquad
  |y|\le C'|x|^{1/d}\quad(y\in\partial u(x))
\end{equation}
near zero. In particular $\diam\partial u(r\bb)\asymp r^{1/d}$
as $r\downarrow0$. The constant $C'$ and the neighbourhood
may depend on $u$.
\end{theorem}

In regularity theory, doubling is imposed on sections of a given solution or on all ellipsoids in a neighborhood
\cite{caffreg,gutierrez,figallijhaveri}. The ellipsoid condition fails for
$\mathcal U$ in every dimension $d\ge2$ (Section~\ref{sec:scale}).
Even for densities bounded above and away from zero in $d\ge3$,
convex solutions can vanish on pieces of affine subspaces
of dimension below $d/2$, so their conjugates need not be $C^1$.
See Pogorelov's examples, Caffarelli's dimension bound and
subsequent work
\cite{pogorelov,caffdeg,mooney,collins}. Under \eqref{eq:measure}, even
excluding a fixed segment in $\partial u(0)$ is borderline:
\begin{itemize}
\item \emph{Differentiability via reciprocal section volumes.}
For the ball-restricted conjugate $\psi$ of $u$, radial differentiation
of $u(r\theta)/r$ gives $(u(r\theta)/r)'=H/r^2$, where
$H=\psi(\nabla u(x))$ is the dual height. Rearranging the uniform radial
law against $r^{-2}$ forces the reciprocal of the sublevel volume
$|K_t|=|\{\psi\le t\}|$ to be integrable at $t=0$, independently of the
target measure. Conversely, a segment in $K_0=\partial u(0)$ would trap
inverse gradients on half of $K_t$ inside a thin slab
$\{|e\cdot x|\lesssim t\}$, bounding its $\mathcal U$-mass by
$Ct\log(e/t)$ (with boundary ranks contributing $O(t)$ by chord
variation) and making $\int_0^T |K_t|^{-1}\dd t$ diverge.
\item \emph{Sharp exponent via an axis-counting squeeze.}
At dual height $t$ the radial scaling predicts $\diam K_t\asymp t^\beta$
with $\beta=1/(d+1)$. If $\diam K_t/t^\beta$ were unbounded, let
$1\le k<d$ be the number of John-ellipsoid semiaxes of $K_t$ comparable
to the longest along a sequence of running maxima. Compressing the
$d-k$ short axes by $\lambda\downarrow0$ with an affine shear pits the
squared Jacobian $\lambda^{2(d-k)}$ against the singular density boost
$\lambda^{1-d}$ in an Alexandrov comparison, forcing $2k\le d+1$. On the
other hand, the normalized measure collapses onto the $k$-plane $E$ of
long axes; shooting a narrow rank cone of opening $v^{-\beta}$ along the
direction in $E$ where transverse fibers pinch off forces mass
$v^{1-(k-1)\beta}$ into a strip of volume $v^{(k-1)\beta}$, forcing the
incompatible bound $2k\ge d+3$ (Section~\ref{sec:scale}).
\end{itemize}

Even though $u$ is differentiable at zero, $u$ need not be strictly
convex: radial rays of contact with the tangent plane can occur in high
dimensions. Following parallel dyadic tubes to infinity after blow-up
shows that the radial drop decays to zero and shifts the classical
Pogorelov--Caffarelli bound $2j<d$ down by one dimension to the strict
threshold $2j<d-1$ (Theorem~\ref{th:dimension}).

\subsection{Entire solutions and quantized growth}
The diameter estimate alone does not fix an asymptotic shape. In the
plane, Daskalopoulos and Savin \cite[Theorem~1.5 and Remark~1.6]{DS}
obtained radial asymptotics at zero for $\det D^2u=|x|^\alpha g(x)$,
$-2<\alpha<0$, when $g$ is strictly positive and H\"older continuous,
including $\alpha=-1$. To identify tangent maps in every dimension when
rescaled densities converge only weakly, we must classify entire
solutions without smoothness or growth assumptions.

For $u$ as in Theorem~\ref{th:local} with its tangent plane subtracted,
consider the homogeneous rescalings
\[
       u_r(x)=r^{-\kappa}u(rx),\qquad
       \MA_{u_r}(A)=r^{-1}\MA_u(rA),\qquad\kappa=1+1/d .
\]
By \eqref{eq:localrate} the family $u_r$ is locally uniformly bounded as
$r\downarrow0$. Whenever $\MA_{u_r}\rightharpoonup D\mathcal U$, every
subsequential limit solves $\MA_U=D\mathcal U$ on $\R^d$, for which the
radial solution is
\begin{equation}\label{eq:radial}
   U_D(x)=(D/\omega_d)^{1/d}|x|^\kappa/\kappa,\qquad D>0 .
\end{equation}
Entire convex solutions of $\det D^2u=1$ are quadratic by the
J\"orgens--Calabi--Pogorelov theorem \cite{jorgens,calabi,pogorelov72}
and Caffarelli's viscosity extension \cite[Theorem~1.1]{CL}.
See \cite{CL,BXZ} for exterior and asymptotically constant data.
The constant-density equation is invariant under unimodular changes
of variables. For $\MA_U=D\mathcal U$, this symmetry reduces to the orthogonal group. Doubling
fails, and no boundary condition is imposed at infinity. Write
$M_U(R)=\max_{|x|=R}U(x)$, and call $\lim_{R\to\infty}\log M_U(R)/\log R$
the growth exponent when it exists.

\begin{theorem}[Growth and rigidity]\label{th:liouville}
Fix $D>0$. Let $U$ be finite and convex on $\R^d$, with
$U(0)=\min U=0$. Suppose
\[
   (1-\epsilon)D\mathcal U\le\MA_U\le(1+\epsilon)D\mathcal U,
                   \qquad 0\le\epsilon\le\epsilon_d ,
\]
where $\epsilon_d>0$ is a sufficiently small dimensional constant.
No strict convexity or growth condition is imposed on $U$.
Then exactly one of the following holds.
\begin{enumerate}
\item For all $x\ne0$ and every $y\in\partial U(x)$,
\begin{equation}\label{eq:linearLiouville}
 \frac{|U(x)-U_D(x)|}{|x|^\kappa}+
 \frac{|y-\nabla U_D(x)|}{|x|^{1/d}}
                   \le C_d D^{1/d}\epsilon .
\end{equation}
\item There are an integer $1\le k<d$ and a unique $k$-dimensional
subspace $E\subset\R^d$, the limit as $t\to\infty$ of the $k$ longest
principal axes of $\{U^*\le t\}$, such that
\begin{equation}\label{eq:gap}
 \lim_{R\to\infty}\frac{\log M_U(R)}{\log R}=1+\frac1k .
\end{equation}
If $k\ge2$, then $M_U(R)\asymp_U R^{1+1/k}$ at infinity and
$\overline{\partial U(\R^d)}=E+J$ for a compact convex body
$J\subset E^\perp$.
\end{enumerate}
Assume now that $\epsilon=0$. Every $k\in\{1,\ldots,d\}$ occurs.
In the first alternative $U=U_D$ and we set $k=d$, $E=\R^d$.
In either alternative, locally uniformly for $x\in\R^d$,
\begin{equation}\label{eq:profile}
             \lim_{R\to\infty}\frac{U(Rx)}{M_U(R)}
                             =|P_E x|^{1+1/k},
\end{equation}
with $P_E$ the orthogonal projection onto $E$.
\end{theorem}

In dimension three, for instance, the quantized growth exponents are
$4/3$, $3/2$ and $2$. For the exact equation, exponent $4/3$ forces the
radial solution $U_D$; at exponent $3/2$, $\overline{\partial U(\R^3)}$
is the slab $E+J$ for a compact interval $J\subset E^\perp$, and
Corollary~\ref{cor:cylinder} identifies the two-scale asymptotic profile
along $E\oplus E^\perp$; at exponent $2$, \eqref{eq:profile} yields a
one-dimensional quadratic normalized by $M_U(R)$. That normalization is
essential: at $k=1$ in the plane, every nonradial solution of the exact
equation experiences a critical logarithmic damping
\[
                  M_U(R)\sim c_U R^2/\log R,\qquad c_U>0
\]
(Theorem~\ref{th:planar}), while its transverse dual slices diverge like
$|\{U^*\le t\}\cap E^\perp|_1\asymp_U(\log t)^2$
(Corollary~\ref{cor:planar-transverse}), showing that the bounded
cross-section property of $k\ge2$ genuinely fails at $k=1$. Notice the
contrast with exterior solutions of $\det D^2u=1$ in $\R^2$, where the
logarithmic term is additive rather than multiplicative \cite{CL,BXZ}.
In dimensions $d\ge3$ the logarithmic factor at $k=1$ remains open.

For $d\ge3$ the exact equation therefore obeys the sharp Liouville
threshold
\[
       \liminf_{R\to\infty}R^{-d/(d-1)} M_U(R)=0
                  \quad\Longrightarrow\quad U=U_D .
\]
In every dimension $d\ge2$, the local upper bound $O(|x|^\kappa)$ of
Theorem~\ref{th:local} excludes all $k<d$ and forces radial rigidity of
blow-ups at zero: for every sequence $r_i\downarrow0$,
\begin{equation}\label{eq:measure-tangent}
 r_i^{-1}\MA_u(r_i\,\cdot)\rightharpoonup D\mathcal U
        \quad\Longleftrightarrow\quad
 u_{r_i}\longrightarrow U_D\quad\text{locally uniformly}.
\end{equation}
Indeed local compactness of convex functions and weak continuity of
Alexandrov measures \cite{figallibook} give the reverse implication,
Theorem~\ref{th:liouville} identifies every subsequential limit in the
forward direction, and differentiability of $U_D$ upgrades potential
convergence to locally uniform convergence of all subgradients. Because
\eqref{eq:measure-tangent} requires only weak convergence of measures,
it tolerates rapid density oscillations on the target side.

For entire solutions with density bounded above and away from zero see Chou and Wang
\cite{CW}. Jian and Wang
\cite[Theorem~1.1]{JW} prescribe the shape of the least-volume ellipsoid
enclosing a unit section. Their growth bounds assume doubling on translated
ellipsoids. In the plane Choi, Choi and Kim \cite[Theorem~1.2 of v2]{CCK}
obtain a single growth rate for solutions with relatively compact sublevel
sets and doubling data close to a positive power at infinity. Here the density
decays like $|x|^{1-d}$, doubling on ellipsoids fails, and $d$ exponents coexist. We classify
the rate and asymptotic subspace of every solution without a priori bounds.

\smallskip\noindent\emph{Why only $d$ exponents occur.}
To analyze an entire solution without growth assumptions, we track the
dual sections $K_t=\{U^*\le t\}$ as the conjugate height $t$ varies:
\begin{enumerate}
\item \emph{Monotonicity under collapse
(Section~\ref{sec:monotonicity}).}
On the ray $r\theta$, the polar condition $r<t/h_{K_t}(\theta)$ ensures that the slope at
$r\theta$ lies in $K_t$. The radial cutoff for this inclusion is
$r=1/\partial_t^+ h_{K_t}(\theta)$. For homothetic sections $K_t=t^\beta K_1$,
the ratio of the two radii is $\beta=1/(d+1)$. The functional $\mathcal P_u(t)$
in \eqref{eq:polar-functional} combines the height-averaged section
volume with $\beta^{-2}$ times the polar rank mass so that the
deviation from homothety enters with a definite sign in
\eqref{eq:dissipation}. Integrating masses \emph{before} differentiating
in height allows us to normalize eccentric sections by their John
ellipsoids and pass to limits in which $d-k$ axes collapse to zero: the
surviving $k$-plane $E$ inherits an isotropic singular Monge--Amp\`ere
equation weighted by the $(d-k)$-dimensional fiber volume $w(z)$, whose
$(d-k)$th root is concave by Brunn--Minkowski
(Proposition~\ref{pr:project}).
\item \emph{Dimensional competition via Brascamp--Lieb and annular
stability (Section~\ref{sec:rigidity}).}
On a plateau of the limiting functional, the projected sections are
homothetic: $G=\rho_K^{d+1}$ on an open cone $\mathcal O\subset E$.
Even if $k<d$, $K$ is nonsmooth and $0\in\partial K$, passing to gauge
polar coordinates reveals a clash of dimensions: the radial Jacobian
carries the ambient exponent $\rho^{d-1}$, whereas the distributional
spherical Laplacian of $h_K$ on $E\cap\sph$ sees only the surviving
dimension $k-1$. Applying the Brascamp--Lieb variance inequality to
$V=\rho_K^b$ ($b\downarrow1$) and $Z=y/\rho_K$ makes the radial rank-one
correction vanish via $DZ\,y=0$, yielding $(d-1)\int h_K\le(k-1)\int h_K$
and forcing simultaneously $k=d$ and roundness of $K$
(Lemma~\ref{lem:ball}). This extends smooth constant-$L_{-1}$ Minkowski
rigidity \cite{Andrews,BCD,IM} to nonsmooth degenerate cones with
log-concave weights; see also \cite{CT,obstacle} for monotonicity
methods in regular boundary transport and obstacle problems. Linearizing
around $U_D$ on annuli then meets the spherical-harmonic gap
$d-1<d+1<2d$ between degrees $1$ and $2$, giving the linear error bound
\eqref{eq:linearLiouville}.
\item \emph{Minimal-dimension limits, cone reflection and subspace
locking (Section~\ref{sec:spectrum}).}
If $\mathcal P_U$ ever drops significantly below its radial value,
propagation across dyadic heights forces a power-law volume loss
$|K_t|\lesssim t^{\gamma-\xi}$. Among all John-rescaled limits as
$t\to\infty$, we select those of \emph{minimal} surviving dimension
$k<d$, preventing further collapse. Minimizing the volume of the
recession cone of $\overline{\mathcal O}$ produces a limit whose closure
is a cone, and an Alexandrov reflection across a hyperplane normal to an
interior vector of $\mathcal O$ rules out proper cones
(Lemma~\ref{lem:reflection}). Hence $\mathcal O=E$, the positive
concave-rooted weight $w$ must be constant on $E$, and $k$-dimensional
rigidity forces $C(v)=\frac12 v^{1/(k+1)}\bb_E$. Once a section enters
this regime, volume balance makes the $(k+1)$st semiaxis contract
geometrically relative to the first $k$, locking the long axes onto a
single limiting $k$-plane $E$ (Proposition~\ref{pr:split}).
\item \emph{Planar partial Legendre balance (Appendix~\ref{sec:log-plane}).}
When $k=1$ in $d=2$, partial conjugation along $E$ transforms
$\det D^2U=c(x^2+y^2)^{-1/2}$ into $H_{yy}=-c\,\partial_p\operatorname{arsinh}(H_p/|y|)$.
Pairing axisymmetric Laplace--Poisson kernels at scales $P$ and $1$
cancels the far field in Green's identity and equates the near-axis
nonlinear flux to a logarithmic integral of the outer scale, yielding
$M_U(R)\sim c_U R^2/\log R$.
\end{enumerate}

\subsection{The center-outward median and its missing ranks}
Restricting $\mathcal U$ to $B$ produces the spherical uniform
probability $U_d$, the law of $R\Theta$ with $R$ uniform on $(0,1)$ and
$\Theta\sim\sigma$ independent, so $U_d(aB)=a$ for $0<a<1$. A vector
$x=r\theta\in B$ acts as a multivariate rank whose radius $r$ directly
indexes central probability content.

Given a probability measure $P$ on $\R^d$, Brenier's polar factorization
\cite{brenier,villani} in McCann's moment-free form
\cite[Main Theorem]{mccann} yields a finite convex potential $\varphi$
on $B$ with $\varphi(0)=0$ and $(\nabla\varphi)_\#U_d=P$, unique on $B$
since $\nabla\varphi$ is determined Lebesgue almost everywhere. Put
\[
 \psi(y)=\sup_{x\in B}\{x\cdot y-\varphi(x)\},\qquad
 Q=\nabla\varphi,\quad F=\nabla\psi .
\]
For absolutely continuous $P$, the center-outward quantile map $Q$ and
distribution function $F$ are mutual inverses almost everywhere
\cite{cghh,hallin}, forming the basis of distribution-free multivariate
rank tests and quantile regression
\cite{ghosalsen,shidrtonhan,debsen,regression}; at non-differentiability
points one retains the full subdifferential \cite{dbgh,regression}. The
center-outward median set and central quantile regions are
\[
 K=\partial\varphi(0)=\{\psi=0\},\qquad
 C_a=\partial\varphi(a\bb)
     =\bigcup_{|x|\le a}\partial\varphi(x)\qquad (0\le a<1).
\]
The compact sets $C_a$ decrease to $K$. For absolutely continuous
$P$, $P(C_a)=a$ and, for $0<a<1$,
$\pr(Q(R\Theta)\in\cdot\mid R\le a)=P(\,\cdot\mid C_a)$
(Lemma~\ref{lem:regions}).

The spatial median is unique for non-collinear laws
\cite{MD}. Tukey's median is defined by maximizing halfspace
depth \cite{tukey}. Uniqueness of the center-outward median $K$
is a singular Monge--Amp\`ere regularity problem.
Because a transport map is defined only almost everywhere,
two distinct questions arise: \emph{is the median $K$ always a
single point, and if so, can nonzero ranks collapse onto
that same median?}

Write $P=p\dd y$. An open convex support $X$ is an open convex set of
full $P$-probability (so $\supp P=\overline X$ when $p>0$ almost
everywhere on $X$). Assume
\begin{equation}\label{eq:uniform}
 \text{for every }M>0,\qquad 0<\lambda_M\le p(y)\le\Lambda_M<\infty
             \quad\text{for a.e. }y\in X\cap MB .
\end{equation}
The bounds may deteriorate as $M\to\infty$, but on each bounded piece of
$X$ they hold up to $\partial X$.

\begin{theorem}[The median and its scale]\label{th:unique}
Suppose $P$ has an open convex support $X$ and satisfies \eqref{eq:uniform}.
Then $K=\{m\}$ and
\begin{equation}\label{eq:rate}
                  \diam C_a\asymp a^{1/d}\qquad (a\downarrow0).
\end{equation}
If $X=\R^d$, the maps $Q:B\to\R^d$ and $F:\R^d\to B$
are inverse homeomorphisms. The singleton assertion and
\eqref{eq:rate} also hold without a support assumption if $p$ has
positive lower and finite upper bounds on an open neighbourhood of $K$.
\end{theorem}

For $X=\R^d$, Figalli \cite[Theorem~1.1]{figalli} proved that $Q$ maps
$B\setminus\{0\}$ homeomorphically onto $\R^d\setminus K$ and that $K$
is a singleton when $d=2$. In Remark~1.2 he expressed the expectation that the
homeomorphism would fail to extend across rank zero in dimensions
$d\ge3$. Section~\ref{sec:unique} gives a local proof of the
singleton assertion in Theorem~\ref{th:unique}. The sharp exponent $1/d$
in \eqref{eq:rate} requires the additional control of eccentricity in
Section~\ref{sec:scale}. The three-dimensional singleton assertion
appears without proof in Hallin's working paper \cite[p.~10, footnote~14]{hallinreview}
and in \cite[footnote~10 in the journal, footnote~6 in the preprint]{regression};
see also \cite{hallinkonen,hallinsurvey} on median-set geometry and
\cite[Remark~1.1]{figalli} for radial laws.

Away from rank zero, convexity of the target $X$ prevents the tearing
discontinuities that afflict transport to nonconvex supports
\cite{caffsplit,figalli}. Yet on a bounded or proper convex support $X$,
uniqueness of the median $m$ does \emph{not} force $m$ to lie in $X$ or
$F:X\to B$ to be surjective. Let
\[
 N_y=\{x\in\R^d:x\cdot(z-y)\le0\ \text{for all }z\in X\},
                      \qquad y\in\overline X ,
\]
be the outer normal cone to $X$ at $y$, whose dimension is that of its
linear span. Whenever $m\in\partial X$, every rank $x\in N_m\cap B$
satisfies $x\cdot y-\psi(y)\le x\cdot m$ on $\overline X$ with equality
at $m$, so $m$ belongs to $\partial\varphi(x)$. Our fourth theorem shows
that $N_m\cap B$ accounts for \emph{all} ranks collapsing onto $m$, and
determines its sharp dimensional range.

\begin{theorem}[The range of the distribution function]\label{th:range}
Under \eqref{eq:uniform} on an open convex support, $Q$ is continuous on
$B$, $F$ is continuous on $X$, and $Q^{-1}(m)=N_m\cap B$.
\begin{enumerate}
\item If $m\in X$, then $Q$ and $F$ are inverse homeomorphisms of $B$ and $X$.
\item If $m\in\partial X$, they restrict to inverse homeomorphisms of
$B\setminus N_m$ and $X$. In particular,
\[
              B\setminus F(X)=B\cap N_m .
\]
\end{enumerate}
In both cases $j=\dim N_m$ satisfies $2j<d-1$. Every nonnegative integer
in this range occurs for a bounded strictly convex open support and a
density smooth on the open support, bounded above and away from zero there.
\end{theorem}

\begin{figure}[htbp]
\centering
\begin{tikzpicture}[font=\small,x=.91cm,y=.91cm,
    rim/.style={line width=.78pt,draw=black,fill=black!3},
    first/.style={line width=.67pt,densely dotted},
    second/.style={line width=.67pt,dashed},
    collapsed/.style={draw=blue!78!black,line width=1.6pt}]
  \begin{scope}[shift={(-5.34,0)}]
    \node at (0,1.92) {$B$};
    \draw[rim] (0,0) circle [radius=1.52];
    \draw[second] (0,0) circle ({1.52*.9^4});
    \draw[first] (0,0) circle ({1.52*.7^4});
    \draw[collapsed] (0,0)--(0,-1.52);
    \fill[blue!78!black] (0,0) circle (1.65pt);
    \draw[blue!78!black,fill=white,line width=.6pt] (0,-1.52) circle (1.45pt);
    \draw[thin] (.06,-.68)--(1.11,-1.48)--(1.35,-1.48);
    \node[anchor=west,inner sep=1.5pt] at (1.35,-1.48) {$N_m\cap B$};
  \end{scope}
  \draw[->,line width=.7pt] (-3.58,.03)--(-2.54,.03)
                         node[midway,above=2pt] {$Q$};
  \node at (0,1.92) {$X$};
  \begin{scope}[shift={(0,-1.52)}]
    \def\profile{plot[domain=-90:90,samples=145,variable=\t]
      ({4.546*cos(\t)*sin(\t)*sqrt(1+cos(\t)^2)/(1+24*cos(\t)^4)^(.125)},
       {4.546*cos(\t)^3/(1+24*cos(\t)^4)^(.125)}) -- cycle}
    \draw[rim] \profile;
    \draw[scale=.9,second] \profile;
    \draw[scale=.7,first] \profile;
    \fill[blue!78!black] (0,0) circle (1.85pt);
    \node[anchor=north,inner sep=3pt] at (0,0) {$m$};
  \end{scope}
  \draw[->,line width=.7pt] (2.54,.03)--(3.58,.03)
                         node[midway,above=2pt] {$T$};
  \begin{scope}[shift={(5.34,0)}]
    \node at (0,1.92) {$e+B$};
    \draw[rim] (0,0) circle [radius=1.52];
    \draw[second] (0,{1.52*(.9^4-1)}) circle ({1.52*.9^4});
    \draw[first] (0,{1.52*(.7^4-1)}) circle ({1.52*.7^4});
    \fill[blue!78!black] (0,-1.52) circle (1.85pt);
    \node[anchor=north,inner sep=3pt] at (0,-1.52) {$0$};
  \end{scope}
\end{tikzpicture}
\par\medskip
\caption{A boundary median in dimension four. The dotted and dashed
rank spheres on the left have radii $0.7^4$ and $0.9^4$.
Each crosses the blue radius $N_m\cap B$, the part of the outer
normal cone inside the rank ball. In the middle, their images
in $\overline{X}$ meet at $m\in\partial X$ (meridian section,
Section~\ref{sec:ray}). The right panel uses the homeomorphism $T$ of
Corollary~\ref{cor:contours} to exhibit the common tangency point.
Only the first arrow represents a transport of probabilities.}\label{fig:slit}
\end{figure}
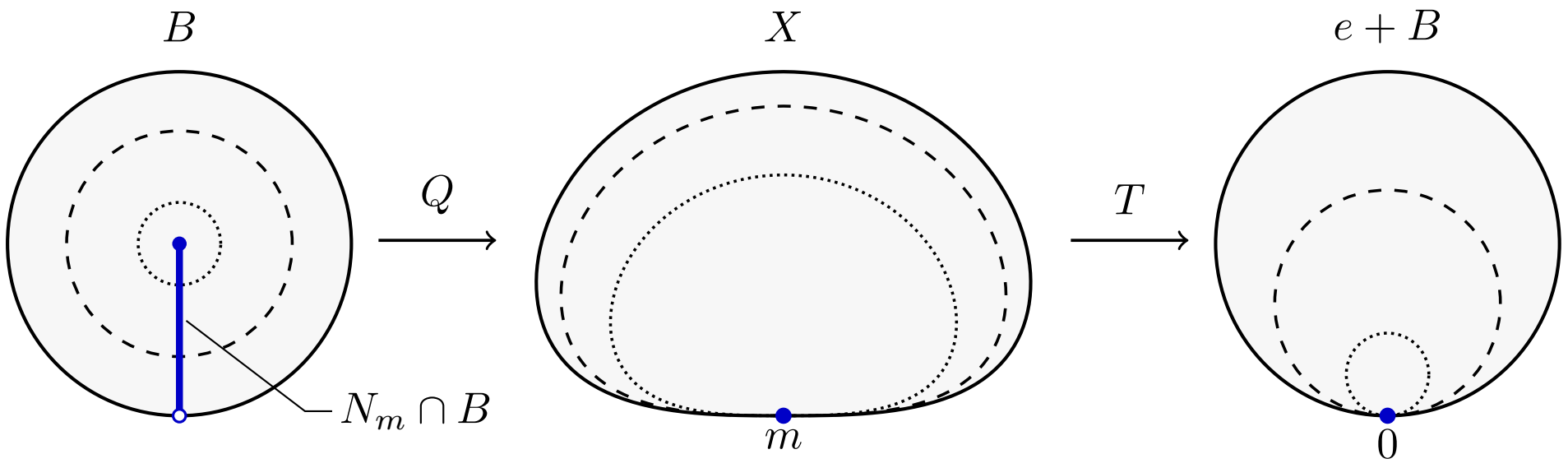

Consequently $m\in X$ and $F(X)=B$ automatically for $d=2,3$. In
dimension four, however, an entire open radius of ranks can be missing
from $F(X)$: every rank on that radius has quantile $m\in\partial X$, so
every quantile contour $\Gamma_a=Q(a\sph)$ passes through $m$ and can be
rectified simultaneously to a family of tangent spheres
(Figure~\ref{fig:slit} and Corollary~\ref{cor:contours}).
Section~\ref{sec:range} details which range assertions in
\cite{dbgh,dbgs} this four-dimensional construction refutes and which
remain valid.

Finally, blow-up rigidity yields sharp geometric and analytical tests
excluding rank loss: $m\in X$ and $F(X)=B$ hold whenever $\partial X$
separates quadratically from its supporting planes
(Proposition~\ref{pr:flat}), whenever $p$ admits a positive relative
Lebesgue value at $m$ (Theorem~\ref{th:tangent}), or whenever the local
density oscillation around $m$ stays below a dimensional threshold
$\delta_d>0$ (Theorem~\ref{th:contrast}).

\smallskip\noindent\emph{Organization.}
Sections~\ref{sec:unique} and~\ref{sec:scale} establish differentiability,
the sharp local rate $r^{1/d}$ and the contact-dimension bound
$2j<d-1$. Sections~\ref{sec:monotonicity} and~\ref{sec:rigidity} prove
the collapse-resistant monotonicity formula and radial rigidity.
Section~\ref{sec:spectrum} classifies all higher growth exponents and
asymptotic profiles. Readers focused on center-outward transport may pass
directly from Section~\ref{sec:scale} to Section~\ref{sec:range}; the
global Liouville theory re-enters transport in
Section~\ref{sec:tangent}, which closes with boundary obstructions and
open questions. Appendices~\ref{app:cones} and~\ref{sec:log-plane}
contain the general normal-cone realizations and the planar
$R^2/\log R$ law, respectively.

\par\addvspace{1.2\baselineskip}
\setcounter{tocdepth}{1}
\noindent\begin{minipage}{\linewidth}
\linespread{0.96}\selectfont
\tableofcontents
\end{minipage}\par
\vspace{.65\baselineskip}

\section{Why rank zero selects a single point}\label{sec:unique}
We compare two estimates for the mass below height $t$ in the dual
potential. Integration along rays forces this mass to be large on
average. A segment of minima would force a thin slab of ranks to account
for a fixed fraction of each small sublevel.
We first derive local Monge--Amp`ere bounds from the population density.
We use completed measures.
Subgradient images of Borel sets are analytic by projection
of Borel subsets of the closed graph.
For the graph and Alexandrov measure see
\cite{rock,figallibook,dephilippisfigalli}.

\begin{lemma}\label{lem:regions}
The compact sets $C_a$ decrease to $K$ in Hausdorff distance.
If $P$ is absolutely continuous, then for all Borel $A\subset B$,
\begin{equation}\label{eq:inverse}
      P(\partial\varphi(A))=U_d(A).
\end{equation}
In particular the law of $Q(R\Theta)$ conditional on $R\le a$ for $0<a<1$ is
$P(\,\cdot\mid C_a)$. Under either assumption in Theorem~\ref{th:unique},
$\varphi$ satisfies \eqref{eq:measure} on a sufficiently small
ball about zero.
\end{lemma}

\begin{proof}
Local boundedness of slopes and closedness of the subgradient graph give
compactness and the asserted convergence. The function $\psi$ is finite
and $1$-Lipschitz since $B$ is bounded and $\varphi$ has an affine minorant. It is nonnegative and vanishes precisely on $K$. For $Y=Q(R\Theta)$,
Fenchel equality gives $R\Theta\in\partial\psi(Y)$ almost surely.
If $P$ is absolutely continuous, $\psi$ is differentiable at $Y$
almost surely. Thus $R\Theta$ is the only possible rank of $Y$,
which proves
\eqref{eq:inverse} and the conditional assertion.

On a convex support all slopes of $\varphi$ lie in $\overline X$.
Indeed a separating half-space $e\cdot y\le b$ containing $\overline X$
contains $\nabla\varphi$ almost everywhere. Integration along almost
every line parallel to $e$, followed by continuity, gives
$\varphi(x+te)-\varphi(x)\le bt$ for $t>0$ whenever both endpoints
lie in $B$. This bounds every slope. The boundary of a convex body
has zero volume, and the same holds locally for $\partial X$.
Thus \eqref{eq:uniform} and \eqref{eq:inverse} compare $\MA_\varphi$
with $U_d$ on every compact subball. Under the neighbourhood hypothesis
use $C_a$ contained in the given neighbourhood for small $a$.
\end{proof}

It is essential to bound the full measure. For instance, if
$h'(s)=s+\mathcal C(s)$ with $\mathcal C$ the Cantor function on $[0,1]$, then
$h(x_d)+|x'|^2/2$ has Hessian determinant one almost everywhere and
a nonzero singular part in its Alexandrov measure.

\begin{proof}[Proof of differentiability in Theorems~\ref{th:local} and~\ref{th:unique}]
The rate will follow in Section~\ref{sec:scale}. By rescaling and subtracting a supporting plane we may assume $u$ is
finite on a neighbourhood of $\bb$, satisfies the bounds on $B$,
and $u(0)=\min_{\bb}u=0$. In this section and in the proof of the
scale estimate we write $\psi$ for the conjugate formed using only
this closed ball. In particular,
\[
 \psi(y)=\max_{x\in\bb}\{x\cdot y-u(x)\},\qquad K_t=\{y:\psi(y)\le t\}.
\]
The sets $K_t$ are convex sublevels in the space of slopes.
The regions $C_a$ are images of rank balls and need not be convex.
Here $K_0=\partial u(0)$, $t\bb\subset K_t$ and $K_t$ is compact by
testing on a fixed rank sphere. For almost every $y$ the maximizing
rank is $\nabla\psi(y)$. On the part where this rank belongs to $B$,
its distribution under Lebesgue measure is $\MA_u$. Conversely, at
$\MA_u$-almost every $x\in B$ the only corresponding output is $\nabla u(x)$,
by absolute continuity. These statements follow from the inverse
subgradient relation just as in Lemma~\ref{lem:regions}.

\smallskip\noindent\emph{A lower constraint on the mass of small heights.}
The next estimate uses only convexity and the uniform radius. It applies
also to the original quantile potential and to arbitrary target laws.
For $x=R\Theta$ put $H=\psi(\nabla u(x))$. Given $0<b<1$, choose $L$
bounding slopes on $b\bb$. For almost every direction and almost every
$r\in(0,b)$,
\[
       \frac{H(r,\theta)}{r^2}
             =\frac{r\partial_r u(r\theta)-u(r\theta)}{r^2}
             =\left(\frac{u(r\theta)}r\right)' .
\]
Integration from a positive lower endpoint and then passage to zero give
$\mathbb E[\mathbf1_{\{R\le b\}}H/R^2]\le2L$. With
$m_b(t)=\pr(R\le b,H\le t)$ one obtains
\begin{equation}\label{eq:reciprocal}
          \int_0^T\frac{\dd t}{m_b(t)}\le2L+T/b .
\end{equation}
Indeed $H\le 2LR$ on $R\le b$. For each $t>0$ the mass $b-m_b(t)$ of
the event $\{R\le b,H>t\}$ has radial density at most one. Its integral
against the decreasing weight $r^{-2}$ is at least that of the interval
$(m_b(t),b)$, which equals $1/m_b(t)-1/b$. Integrate in $t$ and use
Tonelli's theorem.

\smallskip\noindent\emph{An upper bound if the minimum contains a segment.}
Let $A$ consist of differentiability points $x$ of $u$ with
$|x|\le b$ and $\psi(\nabla u(x))\le t$. By the lower bound in
\eqref{eq:measure},
\[
          m_b(t)=U_d(A)\le c^{-1}|\partial u(A)|
                         \le c^{-1}|K_t|.
\]
We now show that a segment in $K_0$ forces $|K_t|$ to be too small.
Suppose $z\pm\rho e\in K_0$ with $|e|=1$ and $\rho>0$. Each point
$w\in(K_t+z)/2$ allows the two shifts $w\pm\rho e/2$ inside $K_t$.
Secants therefore give $|e\cdot\nabla\psi(w)|\le 2t/\rho$ almost
everywhere on this contracted set. The contracted set has volume $2^{-d}|K_t|$. By the upper bound in
\eqref{eq:measure} its part with inverse rank in $B$ has volume
bounded by a constant times
\[
       \pr(|e\cdot R\Theta|\le 2t/\rho)
        \ \lesssim\ \int_0^1\min\{1,t/(\rho r)\}\dd r
        \ \lesssim_\rho\ t\log(e/t).
\]
Indeed the density of $e\cdot\Theta$ is bounded near zero, also in
dimension two. It remains to count the points with $|\nabla\psi|=1$. These can
occur because we restricted the conjugate to $\bb$, where the measure
bound is only available in the interior. Their volume is $O(t)$.
Indeed, if $v\ge0$ is convex and $A=\{v\le t\}$ is bounded, its
variation on each coordinate chord is at most $2t$. Integrating
along chords gives
\begin{equation}\label{eq:chords}
       \int_A|\nabla v|\dd y\le 2t\sum_{i=1}^d |P_{e_i^\perp}A|_{d-1},
\end{equation}
where $P_E$ denotes orthogonal projection onto $E$. Apply this with
$v=\psi$ and $K_t\subset K_1$ for $0<t\le1$. This controls the
boundary ranks even before contracting the section.

Combining the two parts gives $m_b(t)\lesssim |K_t|\lesssim_\rho
t\log(e/t)$. The integral of $1/m_b$ therefore diverges at zero,
contrary to \eqref{eq:reciprocal}. Thus $K_0=\{0\}$.
Lemma~\ref{lem:regions} gives uniqueness for $P$.
\end{proof}

\subsection{The extension through rank zero}
Return to the original conjugate on the open rank ball. When
$X=\R^d$, the proof of the homeomorphism is now short.
By \cite[Theorem~1.1]{figalli}, $Q$ maps $B\setminus\{0\}$
homeomorphically onto $\R^d\setminus\{m\}$. It extends continuously
by $Q(0)=m$ since $C_a\to\{m\}$. For the inverse, any cluster
point of ranks as their quantiles tend to $m$ lies in $\partial\psi(m)$.
This set contains zero. If it contained a nonzero vector, the segment
joining it to zero would give a nonzero rank in $B$ with quantile $m$,
a contradiction. Thus $F(m)=0$ and the inverse is continuous there.

\section{The diameter of the slope image}\label{sec:scale}

The image of $rB$ has volume comparable to $r$ by
\eqref{eq:measure}. This gives the lower bound for the diameter at
once. For the upper bound we need to exclude concentration along
a lower-dimensional set. Since the slope image need not be convex,
we estimate the eccentricity of a convex set that contains it.

For doubling on sections and ellipsoids see
\cite{caffreg,figallijhaveri}. Put $A_s=(0,1/2)\times s\B^{d-1}$,
$0<s<1/8$. Its concentric half
has $U_d$-mass $O(s^{d-1})$,
whereas
\[
 U_d(A_s)\gtrsim s^{d-1}\int_s^{1/2} t^{1-d}\dd t .
\]
For $d>2$ see \cite[Proposition~2.2]{dbgs}. The loss is logarithmic for $d=2$.
The ellipsoid with center $(1/4,0)$ and semiaxes $3/8,s,\ldots,s$ contains $A_{s/2}$ but its concentric half stays away from zero. Homogeneity gives the same ratios in arbitrarily small balls about zero.

Return to the normalization of Section~\ref{sec:unique}, with
$u(0)=0$, $\partial u(0)=\{0\}$ and the conjugate restricted to $\bb$.
We work with the convex sections $K_t=\{\psi\le t\}$. The radial
example predicts the scales. A rank of size $r$
has slope of size $r^{1/d}$ and dual height of order $r^{1+1/d}$.
Writing
\[
 \beta=\frac1{d+1},\qquad \gamma=d\beta=1-\beta,\qquad
 \kappa=1+\frac1d ,
\]
we expect rank scale $t^\gamma$ and slope scale $t^\beta$ at
height $t$. It suffices to prove $\diam K_t\lesssim t^\beta$,
since $\psi(y)\le |x||y|$ whenever $y\in\partial u(x)$.

The argument counts the principal axes of a section that are comparable
to its diameter. If the bound fails, along a sequence of sections the
number $k$ of such axes must satisfy
\[
                 2k\le d+1\qquad\text{and}\qquad 2k\ge d+3.
\]
The first inequality comes from comparing two convex functions after
compressing the short axes. The second comes from the probability of
a narrow cone along a long axis.

\subsection{Localization away from the singularity}
We first need to know where an exposed point of a contact set
can lie. We state the lemma also for a function finite only on
part of the ambient space. We will use this freedom again in
Section~\ref{sec:range}. The following lemma uses the section method of Caffarelli \cite{caffloc,gutierrez}.

\begin{lemma}[Localization from one side]\label{lem:exposed}
Let $v\ge0$ be a closed convex function, possibly extended-valued.
Its zero set $C$ contains at least two points and meets an open convex
set $U\subset\inter\dom v$ on whose compact subsets $\MA_v$ has a
positive lower density bound. Let $e\in C\cap\overline U$ belong to
$\inter\dom v$. If $\MA_v\le C_0\dd x$ near $e$, then $e$ is not an
exposed point of $C$.
\end{lemma}

\begin{proof}
Suppose a linear function $\ell$ of $x-e$ exposes $e$, with
$\ell<0$ on $C\setminus\{e\}$. In a small closed ball about $e$
where the upper bound holds, choose $\delta>0$ so that the sphere
misses $C\cap\{\ell\ge-\delta\}$. Fix $x_*\in C\cap U$ inside the
ball with $-\delta/2<\ell(x_*)<0$: if $e\in U$, convexity of $C$ and
openness of $U$ already produce a point of $C\cap U\setminus\{e\}$, and
in general such points approach $e$ along the segment from any point of
$C\cap U\setminus\{e\}$ to $e$, whose open part lies in $U$ by convexity
and $e\in\overline U$. For small $\epsilon>0$ put
$w=v-\epsilon(\ell+\delta),\, S=\{w<0\},\, H=\epsilon\delta$.
On the sphere $w>0$ by compactness, while $w(e)=-H<0$, so $\overline S$
lies in the ball by convexity from $e$.
Also $\sup_S\ell\to0$ by compactness and exposure. Hence $w(e)=-H$ and
$-2H\le w<0$ in $S$.

Write $a+L B\subset S\subset a+dL B$ for a John ellipsoid, with $L$
positive definite \cite{john}. In the coordinates $L^{-1}(S-a)$ the
point $e'=L^{-1}(e-a)$ approaches the boundary. Indeed the ratio of its
distance to the upper supporting plane of $\ell$ to the width in that
direction is affine invariant and at most $\sup_S\ell/(-\ell(x_*))$.
The normalized widths are bounded.

For fixed small $\tau>0$ the set $(1-\tau)x_*+\tau(a+LB/2)$
lies in a compact ball in $U$ independent of $\epsilon$, since
$S$ stays bounded. Its volume is comparable to $|S|$ and convexity
allows shifts in $\tau LB/2$ within $S$. Secants put their $w$-slopes in
$CH L^{-1}\bb$. Since subtracting an affine function preserves the
measure, the lower bound gives $|S|^2\lesssim H^d$.
On the other hand
\[
       (H/2)(S-e)^\circ\subset\partial w(S),
       \qquad D^\circ=\{p:p\cdot z\le1\text{ for all }z\in D\}.
\]
For these slopes the value at $e$ after tilting beats every boundary
value. The polar of $L^{-1}(S-a)-e'$ contains a fixed ball and a
point whose norm tends to infinity, by the nearby supporting plane.
Its volume tends to infinity. Transforming back, the upper bound gives
$|S|^2/H^d\to\infty$, a contradiction.
\end{proof}

\subsection{The shortest axis}
Write $Z=\{x\in\bb:u(x)=0\}=\partial\psi(0)$. We first show that
there is an open cone of directions on which $h_Z$, the support
function of $Z$, vanishes. This is immediate if $Z=\{0\}$. Otherwise
all its nonzero extreme points are on $\partial B$, by
Lemma~\ref{lem:exposed} with $U=B$ and the density of exposed points
in the extreme points of a compact convex set \cite[Theorem~18.6]{rock}.
Here we extend $u|_{\bb}$ by $+\infty$ outside $\bb$.
Moreover zero is extreme. If $\pm a e\in Z$ with $a>0$, $|e|=1$, testing
both points shows that every $y\in\partial u(rB)$ satisfies
$a|y\cdot e|\le r|y|$. Put $\delta_r=\sup\{|y|:y\in\partial u(rB)\}$.
Then $\delta_r\to0$ by differentiability at zero. The image lies
in a ball of radius $\delta_r$ and a slab of width $2r\delta_r/a$.
Its volume is $O_a(r\delta_r^d)=o(r)$, contradicting \eqref{eq:measure}. Thus zero
lies outside the compact convex hull of $Z\cap\partial B$. Strict
separation gives the desired cone. The directional derivative formula
and the Lipschitz bound now give
\begin{equation}\label{eq:zero-cone}
             \psi(\delta y)/\delta\longrightarrow0
\end{equation}
uniformly on compact subsets of this cone as $\delta\downarrow0$.
In particular $K_t/t$ eventually contains a translate of any fixed ball.

Choose axes along a John ellipsoid of $K_t$. Denote its semiaxes
by $l=l_1\ge\cdots\ge l_d>0$. With $L=\diag(l_1,\ldots,l_d)$, put
\begin{equation}\label{eq:john}
 B_v=L^{-1}K_{tv},\qquad c+\bb\subset B_1\subset c+d\bb,\qquad |c|\le d .
\end{equation}
The center $c$ need not be zero. The matrix $L$ rescales slopes,
and $tL^{-1}$ rescales ranks. We use $B_v$ for normalized sublevels.
The preceding ball inclusion, applied to the minimum width, gives
\begin{equation}\label{eq:short}
                       l_d/t\longrightarrow\infty .
\end{equation}
We have $B_v\subset v B_1$ for $v\ge1$ by convexity about zero.
From now on $x,y$ denote normalized variables, and
\[
      U(x)=u(t L^{-1}x)/t,\qquad
      \Psi(y)=\psi(Ly)/t,\qquad
      \mathcal D=\{x:t|L^{-1}x|<1\}.
\]
Thus $(x,y)$ in the new graph corresponds to $(tL^{-1}x,Ly)$
in the original one. Both the scalar product and the height are
divided by $t$, so conjugacy is preserved with $U$ restricted to
$\overline{\mathcal D}$.
By \eqref{eq:short}, $\mathcal D$ eventually contains every fixed ball.
An important test for inclusion in a sublevel is
\begin{equation}\label{eq:level-test}
  h_{B_v}(x)<v \quad\Longrightarrow\quad
             x\in\mathcal D,\quad \partial U(x)\subset B_v .
\end{equation}
Indeed $vtL^{-1}\bb\subset B_v$. If $\Psi(y)>v$, the point
$vy/\Psi(y)$ is in $B_v$, so that $x\cdot y<\Psi(y)$, whereas $U\ge0$.

\subsection{The angular distribution after normalization}
Set $D=L/l$ and, with $\theta\in\sph$, put
\[
 I(D)=\int|D\theta|^{-1}\ds(\theta),\qquad
 \alpha_D=\left(\frac{D\theta}{|D\theta|}\right)_{\!\#}
                \frac{|D\theta|^{-1}\ds(\theta)}{I(D)} .
\]
The measure $\MA_U$ on $\mathcal D$ is comparable, uniformly in $t$,
to a measure with the following Cartesian and polar representations,
\begin{equation}\label{eq:polar}
 \frac{c_d t}{(\det L)^2}|L^{-1}x|^{1-d}\dd x
       =\frac{t I(D)}{l\det L}\dd r\dd\alpha_D(\xi),\qquad x=r\xi .
\end{equation}
In fact $\partial U(x)=L^{-1}\partial u(tL^{-1}x)$, and a rank
$\rho\theta$ before normalization has new length
$r=\rho l|D\theta|/t$. The two determinants in the Cartesian formula
come from the two changes of volume.

\begin{lemma}\label{lem:normal-mass}
For small $t$ one has $\det L\asymp(t/l)I(D)$.
\end{lemma}
\begin{proof}
A fixed small ball about zero has all its slopes in $B_1$ by
\eqref{eq:level-test}, giving $t I(D)/(l\det L)\lesssim1$.
Conversely \eqref{eq:chords} gives
\begin{equation}\label{eq:variation}
             \int_{B_v}|\nabla\Psi|\dd y\le C_d v^d,\qquad v\ge1 .
\end{equation}
A fixed positive volume of $B_1$ therefore has inverse ranks in a fixed
large ball, which lies in $\mathcal D$ for small $t$ by \eqref{eq:short}.
Equation~\eqref{eq:polar} gives the opposite inequality.
\end{proof}

Suppose $\diam K_t/t^\beta$ is unbounded at zero. Choose $t_\nu\downarrow0$
such that this quotient tends to infinity and dominates all its values
on $[t_\nu,t_0]$ for fixed small $t_0$. Such maxima exist by nesting and
$K_{vt}\subset vK_t$ for $v\ge1$. Pass to a subsequence on which the
matrices $D$ in principal coordinates converge. The limiting rank $k$
is at least one and less than $d$, since otherwise
Lemma~\ref{lem:normal-mass} gives $l^d\asymp t/l$.
Split the coordinates as $E\oplus F$ along the first $k$ and last
$n=d-k$ axes. For both lemmas below the same sequence satisfies
\[
 \begin{gathered}
 l_k\asymp l,\qquad l_{k+1}/l_k\to0,\qquad l_d/t\to\infty,\\
 \diam K_{vt}\le v^\beta\diam K_t\quad(1\le v\le t_0/t).
 \end{gathered}
\]
All comparisons below can depend on the bounds in \eqref{eq:measure}
and on the limiting positive axis ratios. The index $\nu$ tends to
infinity with the auxiliary dilation or compression factor held fixed.

\subsection{Compression rules out too many long axes}\label{sec:compression}

\begin{lemma}\label{lem:compression}
Along the sequence just chosen, $2k\le d+1$.
\end{lemma}

\begin{proof}
If we contract the last $n$ coordinates by $\lambda$, two volume
factors of $\lambda^n$ compete with a density increase
$\lambda^{1-d}$ in \eqref{eq:polar}. To make this comparison on
a set whose boundary values are ordered, we also need a shear.
The shear compensates for the possible displacement of a section from
the origin. We seek a nonempty open set $G$ and a linear map $T$
with both $G$ and $TG$ in the rank domain. The boundary comparison
will give $\MA_U(G)\ge(\det T)\MA_U(TG)$, while the geometry of
$G$ will give $|L^{-1}Tx|\lesssim\lambda |L^{-1}x|$ there.

\smallskip
\noindent\emph{A stopping height.}
Write $x=(z,w)\in E\oplus F$ and put
$V(x)=1+U(x)-c\cdot x$. Testing $c+\bb$ gives $V(x)\ge|x|$.
Fix $b=8d$ and $M=8b$. Take the first $v_*$ at which the fiber of
$B_v$ through $c$ reaches distance $M$ in $F$, and take a unit vector
$e\in F$ such that
\[
  \max\{|w|:c+(0,w)\in B_{v_*}\}=M,\qquad c+(0,Me)\in B_{v_*}.
\]
The radius is continuous for $v>1$ by interpolation towards $c$ and
compactness. It grows without bound since $\Psi$ is finite. Moreover
$v_*>2$ since $B_2\subset2B_1\subset c+3d\bb$.

We claim that $t v_*=o(l_d)$. Choose a closed ball of positive radius
inside the cone in \eqref{eq:zero-cone}, in the original coordinates.
Fix $\tau=1/(8d)$. Dilate the ball by a sufficiently large factor
independent of $\nu$ and take its image under $l_d L^{-1}$ in principal
coordinates. This image contains a point $y$, which may depend on
$\nu$, with $|P_Fy|$ as large as desired, since projection of the
dilated ball onto the last axis has length equal to its diameter
and this coordinate is unchanged. Choose the dilation so that
$\tau(|P_Fy|-d)>M$. For this fixed dilation the images are bounded
independently of $\nu$, and their $E$-components tend to zero since
$l_d/l_k\to0$.

To return to the fiber through $c$, set
\[
      y'=c+\frac{\tau}{1-\tau}(P_Ec-P_Ey),\qquad
                 y''=\tau y+(1-\tau)y'.
\]
Then $y'\in c+\bb$ for large $\nu$, $P_E y''=P_E c$ and
$|y''-c|>M$. The physical height of $y''$ is $o(l_d)$
by convexity, \eqref{eq:zero-cone} applied with $\delta=l_d$, and
$t=o(l_d)$. This proves the claim.

The stopping point gives $V(x)\ge1+M e\cdot w-v_*$. Write
$q=e\cdot w$. If $V\ge bq-1$ on $\overline{\mathcal D}$,
duality would give $\Psi(c+(0,be))\le2$, which is impossible.
Outside the truncated cone $\mathcal O=\{x:4bq>|x|,\ q<2v_*/M\}$
the inequality already follows from our two lower bounds on $V$.
Also $\overline{\mathcal O}\subset\mathcal D$ for large $\nu$, since
$|x|\le8bv_*/M$ there and the inradius of $\mathcal D$ is $l_d/t$.

\smallskip
\noindent\emph{The shear.}
Choose linearly independent unit vectors $f_i$ in $F$, $1\le i\le n$,
so that on $|w|\le4bq$ one has
\[
          -w=\sum_i a_i(w)f_i,\qquad a_i(w)\ge0,\qquad
                            \sum_i a_i(w)\le C_d q .
\]
Take the rays to the vertices of a regular simplex in $-e+e^\perp$
in $F$, centered at $-e$ and containing the disk of radius $4b$
there. For $n=1$ take $-e$. The coefficients are linear.
For each $i$ there is $r_i=(p_i,f_i)$ with
$h_{B_{v_*}-c}(r_i)\le M$. Indeed the maximum in the direction $f_i$
over each $F$-fiber of $B_{v_*}-c$ is concave in the $E$ variable.
Take $p_i$ to be the negative of a supergradient at zero, an interior
point of its domain. Since $\bb\subset B_{v_*}-c$, $|r_i|\le M$.

Put $R_*=(v_*-1)/(2M)$. Then $R_*r_i\in\mathcal D$ and
$V(R_*r_i)\le 1+R_* M$. For the latter bound, at heights at most
$v_*$ the support about $c$ in the direction $r_i$ is at most $M$.
At height $h>v_*$ it is at most $M(h-1)/(v_*-1)$, by interpolation
towards $c$ at height one. Take the supremum in the conjugate formula.

For $0<\lambda<1$ and small fixed $\eta>0$ set
\[
 T x=\eta\left(x+(1-\lambda)\sum_i a_i(w)r_i\right)
      =\eta\big(z+(1-\lambda)P w,\lambda w\big).
\]
Here $\|P\|\le C_d$ and $\det T=\eta^d\lambda^n$.
On $\overline{\mathcal O}$ the point $Tx$ is a convex combination of
$x,0,R_*r_i$, since $\eta(1+\sum_i a_i/R_*)\le1$ for small $\eta$
independent of $v_*,\lambda$. Using $V(0)=1$ we obtain
$V(Tx)\le\eta V(x)+1+q$
by choosing $\eta M C_d\le1$ and $\eta\le 1/2$.

\smallskip
\noindent\emph{Comparison.}
Define $W(x)=V(Tx)+bq-1$. Since $W\le\eta V+(b+1)q$, we have $W\le V$ on the boundary.
Indeed $V\ge4bq$ on the lateral wall and $V\ge Mq/2$ on the final wall.
If $W\le V$ throughout, $V(Tx)\ge0$ gives the impossible bound
$V\ge bq-1$. Hence $G=\{x\in\mathcal O:W(x)>V(x)\}$ is nonempty
and open. Minimizing $V$ minus a supporting linear function of $W$
over $\overline G$ gives $\partial W(G)\subset\partial V(G)$.
Consequently
\[
       \MA_V(G)\ge(\det T)\MA_V(TG).
\]
For $x\in G$ the block form gives $|L^{-1}Tx|\le\eta(\lambda+C_d l_{k+1}/l_k)|L^{-1}x|$,
using $|x|\le4b|w|$ and $|L^{-1}x|\ge |w|/l_{k+1}$.
The choice of $\eta$ is independent of $\lambda$. For each fixed
$\lambda$ take $\nu$ large enough that the factor in parentheses is
at most $2\lambda$. Applying \eqref{eq:polar} to both measures
and changing variables in $TG$ yields
\[
             1\ge c(\det T)^2(2\eta\lambda)^{1-d}
                      =c'\eta^{d+1}\lambda^{2n+1-d}.
\]
We fixed $\eta$ first and took the index large for each fixed
$\lambda$. The bound is now independent of the index, so we may
let $\lambda\downarrow0$. This forces $2n+1\ge d$, or $2k\le d+1$.
\end{proof}

\subsection{One narrow cone rules out too few long axes}\label{sec:long}

\begin{lemma}\label{lem:long}
The same sequence must satisfy $2k\ge d+3$.
\end{lemma}

\begin{proof}
Let the height increase from $1$ to $v$ in the normalized variables.
Almost all rank directions approach the long subspace $E$. Within
$E$ we shall find a narrow cone whose slopes cannot spread out in
one of the $k$ long directions. Comparing its mass with the available
volume in the other $k-1$ directions gives the lower bound on $k$.

\smallskip\noindent\emph{Concentration on the long subspace.} The measures
$\alpha_D$ concentrate on $S(E)=E\cap\sph$, with limiting density
bounded below there relative to probability area. For $k>1$ use
dominated convergence with majorant $C|P_E\theta|^{-1}$ and the
invertible limiting transformation in $E$. If $k=1$ put $\delta=l_2/l$.
Then $I(D)\to\infty$ by Fatou's lemma. Outside a fixed neighbourhood of
the two transformed poles we must have $|\theta_1|\le C\delta$.
For $\theta=(z,\sqrt{1-z^2}\,\xi)$, the integral of the weight on this
strip is bounded by a constant times
\[
       \int_{\Sph^{d-2}}\int_{-C\delta}^{C\delta}
              (z^2+\delta^2\xi_1^2)^{-1/2}\dd z\dd\sigma_{d-2}(\xi).
\]
The inner integral is bounded by $C'(1+|\log|\xi_1||)$, integrable
also for the two-point sphere. The limiting mass is therefore split
equally between the poles. In all cases, for each fixed $0<h<1$,
\begin{equation}\label{eq:angular-cap}
       \alpha_D\{\xi:|\xi-e|<h\}\ge c h^{k-1}\qquad(e\in S(E))
\end{equation}
simultaneously for all centers once the index exceeds a threshold
depending on $h$. The constant $c$ is independent of $h$. Indeed,
along a subsequence of centers converging to $e_*$, the moving cap
contains the fixed cap of radius $h/2$ about $e_*$ for all large
indices. Apply the weak lower bound on this open cap.

Fix a large $v\ge1$. In the rest of the proof constants are independent
of $v$ unless indicated, and the index may be taken large depending on
$v$. The choice of $t_\nu$ and $l_k\asymp l$ imply
$|P_Ey|\le C v^\beta$ for $y\in B_v$.
Directions within $v^{\beta-1}$ of $S(E)$ have support on $B_v$
at most $C v^\beta$ by $B_v\subset vB_1$. By \eqref{eq:level-test},
ranks of length below $c v^{1-\beta}$ in these directions have all
slopes in $B_v$. The directions have asymptotically full
$\alpha_D$-measure. Lemma~\ref{lem:normal-mass} and \eqref{eq:polar}
therefore give
\begin{equation}\label{eq:volume-v}
                         |B_v|\ge c v^{d\beta}.
\end{equation}

\smallskip\noindent\emph{The central fiber.}
The fiber through the ellipsoid center stays bounded independently
of $v$. More precisely, for each fixed $v\ge1$ and large enough index,
\begin{equation}\label{eq:fiber-center}
          c+(0,w)\in B_v \quad\Longrightarrow\quad |w|\le8d .
\end{equation}
In fact $P_F\nabla\Psi\to0$ in measure on $B_v$ as the index tends to
infinity. Discard gradients of length above $N$ at volume cost
$C_d v^d/N$ by \eqref{eq:variation}. The remaining inverse ranks lie in
$\mathcal D$ for large indices. Those with $F$-projection of size at
least $\epsilon$ have directions at distance at least $\epsilon/N$
from $S(E)$, hence their images have vanishing volume by
\eqref{eq:polar}. Now let $N\to\infty$.
If \eqref{eq:fiber-center} fails, a ball of radius $1/2$ about
$c+(0,w/2)$ lies in $B_v$ by convexity and misses $B_2\subset c+3d\bb$.
In its concentric half-ball $|\nabla\Psi|\le4v$ almost everywhere by
secants. On the smaller concentric ball of radius $1/(16v)$,
\[
     \nabla\Psi(y)\cdot(y-c)\ge\Psi(y)-\Psi(c)>1,
       \qquad |P_E(y-c)|\le1/(16v).
\]
Since $|y-c|\le C_d v$, this forces $|P_F\nabla\Psi|\ge c_v>0$
on a set of fixed positive volume, a contradiction.

\smallskip\noindent\emph{Finding a direction of bounded support.}
Lift the signed coordinate directions of $F$ as in
Lemma~\ref{lem:compression}. By \eqref{eq:fiber-center} there are
vectors $p_j^\pm\in E$ of norm at most $8d$ such that, for
$y=(z,w)\in B_v$ and $1\le j\le n$,
\[
          \pm(w_j-c_{F,j})+p_j^\pm\cdot(z-c_E)\le8d,
                    \qquad c_E=P_Ec,\quad c_F=P_Fc .
\]
Thus $|w|\le C(1+|z|)$ and $|y|\le C v^\beta$.
At fixed $z$ the sum of coordinate widths of the fiber is at most
$16nd-p\cdot(z-c_E),\, p=\sum_{j=1}^n(p_j^++p_j^-)$.
By \eqref{eq:volume-v} and the bound on the $E$-projection, some fiber
has volume at least $c_1v^{n\beta}$. Its widths sum to at least
$c_2v^\beta$. Since $|z-c_E|\le C v^\beta$, this forces $|p|\ge c_3'>0$
for large $v$. Put $e=p/|p|$. The width bound is nonnegative
on the projection of $B_v$, so $e\cdot z\le C$ throughout $B_v$. In any strip
$e\cdot z\ge-C'$ the fibers have uniformly bounded volume, with a
constant depending on $C'$.

\smallskip\noindent\emph{Comparing the cap with the strip.}
Consider the cap of radius $v^{-\beta}$ about $e$. Its directions have
bounded support on $B_v$ since $|y|\le C v^\beta$. Ranks in this cap
with lengths between $a v$ and $2a v$ for fixed small $a>0$ therefore
have slopes in $B_v$. Such a slope satisfies $x\cdot y=U(x)+\Psi(y)\ge0$,
so $e\cdot z\ge-C'$ for a fixed $C'$. The strip has volume at most
$C v^{(k-1)\beta}$, counting the other $k-1$ long directions.
But the ranks have Monge--Amp\`ere mass at least
$c v^{1-(k-1)\beta}$ by \eqref{eq:angular-cap} and \eqref{eq:polar}.
Thus $v^{1-2(k-1)\beta}\le C$ for each sufficiently large $v$,
with a constant independent of $v$. Letting $v\to\infty$ gives
$1\le2(k-1)\beta$, proving the lemma.
\end{proof}

\begin{proof}[Completion of the proof of Theorems~\ref{th:local}
and~\ref{th:unique}]
The two lemmas give
$\diam K_t\lesssim t^\beta$. For $y\in\partial u(x)$ we have
$\psi(y)\le |x||y|$, and these $y$ tend uniformly to zero with $x$.
Since $0\in K_t$, it follows that $|y|\lesssim (|x||y|)^\beta$
for $y\ne0$. This gives \eqref{eq:localrate} and the upper bound
in \eqref{eq:rate}. The volume of $\partial u(rB)$ is at least $cr$
by \eqref{eq:measure}, giving the matching lower bound. Apply
Lemma~\ref{lem:regions} to return to the distribution.
\end{proof}

\subsection{The dimension of the contact set}\label{sec:contact}

The scale estimate permits a radial interval of ranks to have zero
slope, as in Figure~\ref{fig:slit}. How many independent rays can
there be? For $\det D^2v\ge c>0$, Caffarelli extended Pogorelov's
line example to all contact dimensions $j$ with $2j<d$
and proved this bound necessary
\cite{pogorelov,caffdeg,mooney,collins}. Under the singular measure
$\mathcal U$, we follow a tube parallel to the contact cone after
blow-up: a bound on the total drop of the potential along the tube gives
the weak inequality $2j\le d-1$, and the decay of the drop on distant
dyadic intervals makes the inequality strict, shifting the threshold down
by one dimension.

\begin{theorem}\label{th:dimension}
Let $u$ be as in Theorem~\ref{th:local} with its tangent plane subtracted.
In a convex neighbourhood where \eqref{eq:measure} holds,
the dimension $j$ of the contact set $\{u=0\}$ satisfies $2j<d-1$.
\end{theorem}

\begin{proof}
Suppose $j>0$ and write $E$ for the span of the contact set.
By \eqref{eq:localrate}, along a subsequence as $r\downarrow0$,
$u(rx)/r^\kappa$ converges locally uniformly to a convex $U$ on
$\R^d$ with $0\le U(x)\le C|x|^\kappa$. The measure bounds
\eqref{eq:measure} are invariant under this scaling and pass to $U$
by weak continuity of Alexandrov measures \cite{figallibook}.
In particular $j<d$.

The cone generated by $\{u=0\}$ lies in $\{U=0\}$. It contains
$\theta+c\bb_E$ for all $\theta$ in a relatively open patch $V$
of the unit sphere of $E$, with $c>0$ fixed. Testing a supporting plane
of $U$ arbitrarily far along these rays gives, for every slope $y$,
\begin{equation}\label{eq:disk-test}
                 c|P_E y|\le -\theta\cdot y\qquad(\theta\in V).
\end{equation}
For $z\perp E$ with $|z|\le2$ and $h\ge0$,
$U(z+h\theta)\le U(2z)/2\le C'$. Thus on $|z|\le1$ transverse
secants bound $|P_{E^\perp}y|$ uniformly. Moreover $U(z+h\theta)$
decreases to a finite limit as $h\to\infty$.

On the tube $|z|<1$, $\theta\in V$, $R<h<2R$, the volume average
of $|P_E\nabla U|$ is $o(1/R)$. Indeed, by \eqref{eq:disk-test},
\[
 c\int_R^{2R}|P_E\nabla U(z+h\theta)|\dd h
 \le U(z+R\theta)-U(z+2R\theta)\longrightarrow0
\]
for almost every $(z,\theta)$. Use dominated convergence and
$h^{j-1}\asymp R^{j-1}$, with counting measure on $V$ if $j=1$.
On a set of differentiability points occupying at least half the
tube, $|P_E\nabla U|\le\epsilon_R/R$ with $\epsilon_R\to0$.
Call this set $A_R$. Its volume is comparable to $R^j$.
On one hand the density in \eqref{eq:measure} is bounded below
by a constant times $R^{1-d}$ there. On the other, its slopes lie
in a product of a $j$-ball of radius $\epsilon_R/R$ and a bounded
transverse ball. Thus
\[
 R^{1-d} R^j \lesssim |\partial U(A_R)|
                  \lesssim (\epsilon_R/R)^j .
\]
It follows that $R^{2j+1-d}\lesssim\epsilon_R^j\to0$. This excludes
the borderline case $2j=d-1$ as well.
\end{proof}

\section{A monotonicity formula in the dual height}\label{sec:monotonicity}

We turn to Theorem~\ref{th:liouville}. There is no growth
assumption. If the solution grows very fast in one direction, a
section of the conjugate can be very thin in that direction. Even
its volume divided by the radial prediction might tend to zero.
We therefore compare a section first with other sections of the
\emph{same} solution.

The quantity we use involves two ways of truncating a ray of ranks.
Write $K_t=\{u^*\le t\}$ and let $H(t,\theta)$ be its support in
the direction $\theta$. The polar test $rH(t,\theta)<t$ puts the
slope at $r\theta$ in $K_t$. For the actual last radius giving a
slope in the section, maximize
\[
                         rH(w,\theta)-w
\]
over heights $w$. When $H_t(t,\theta)$ exists and is positive,
the transition through $w=t$ occurs at $r=1/H_t(t,\theta)$.
For homothetic sections $K_t=t^\beta K_1$ the two cutoffs have
the constant ratio
\[
        \frac{t/H(t,\theta)}{1/H_t(t,\theta)}
                    =\frac{tH_t(t,\theta)}{H(t,\theta)}=\beta .
\]
The monotonicity formula will measure the failure of this identity.

There are precedents for monotonicity formulas in transport and in
the Monge--Amp\`ere equation with an obstacle \cite{CT,obstacle}.
Here the variable is the height of the conjugate. We count masses
before differentiating in height. This order lets us pass from
thin sections to limits in which the rank measure is supported
on a proper subspace.

Replace $U$ by $D^{-1/d}U$ to reduce to $D=1$. For the radial
solution $U_{\rm rad}=U_1$ of \eqref{eq:radial}, the conjugate is
$\omega_d |y|^{d+1}/(d+1)$. Its section at height $t$ is a ball
of radius $q_d t^\beta$, where $q_d=((d+1)/\omega_d)^\beta$.
Both its volume and the rank mass below the polar cutoff are
proportional to $t^\gamma$. We average the first of these quantities
in height. The coefficient of the second is chosen so that the
difference between the two cutoffs enters with a sign in
\eqref{eq:dissipation}.

\subsection{Rescaling a pair of measures}\label{sec:height}

In this section $u$ is a finite convex function on $\R^d$
with $u\ge u(0)=0$ and
\[
       (1-\epsilon)\mathcal U\le\mu=\MA_u\le(1+\epsilon)\mathcal U,
                    \qquad 0\le\epsilon\le1/2.
\]
Write $\psi=u^*$ and $K_t=\{\psi\le t\}$. For $t>0$ the set
$K_t$ has interior. Indeed the slope image of a ball has positive
volume, so a full-dimensional simplex in $\dom\psi$ can be
contracted towards zero into $K_t$. Each $K_t$ is compact by testing on a fixed rank sphere.
Define
\begin{equation}\label{eq:polar-functional}
 \mathcal P_u(t)=\frac{1+\gamma}{t^\gamma}
 \left(\frac1t\int_0^t |K_w|\dd w+
     \frac{1}{\beta^2}\mu\{x:h_{K_t}(x)<t\}\right).
\end{equation}
As in \eqref{eq:level-test}, all slopes
over this polar set belong to $K_t$. Since $K_{t/2}\supset K_t/2$,
\begin{equation}\label{eq:relative}
             \mathcal P_u(t)\asymp t^{-\gamma}|K_t|
\end{equation}
with dimensional constants. In particular $\log\mathcal P_u$ changes
by a bounded amount between consecutive dyadic heights.

There are two rescalings to keep distinct. The scalar one divides
heights, ranks and slopes by $t$, $t^\gamma$ and $t^\beta$,
respectively. It preserves the model equation but leaves eccentric
sections eccentric. To get compactness we first use an affine
rescaling, pairing each change in a slope direction with the inverse
change in the corresponding rank direction.

Consider any sequence of such $u_i$ with $\epsilon_i\to0$.
Choose the heights $t_i>0$ arbitrarily.
Use a John ellipsoid of $K_{i,t_i}$ as in \eqref{eq:john}. Work in
its principal coordinates, rotating both spaces together. Write
\[
 L_i=\diag(l_{1,i},\ldots,l_{d,i}),\quad l_i=l_{1,i},\quad
 D_i=L_i/l_i,\qquad A_i=t_i L_i^{-1},\quad V_i=\det L_i .
\]
Our rescaled functions and sections are
\[
 U_i(x)=u_i(A_i x)/t_i,\qquad \Psi_i(y)=\psi_i(L_i y)/t_i,\qquad
 B_i(v)=L_i^{-1}K_{i,t_i v}.
\]
In particular $B_i(1)$ contains a translate of $\bb$ and is contained
in $2d\bb$. Under this change of variables
\begin{equation}\label{eq:affine-test}
 (1-\epsilon_i)b_i\dd r\dd\alpha_{D_i}\le
 \MA_{U_i}=V_i^{-1}(A_i^{-1})_\#\mu_i
 \le(1+\epsilon_i)b_i\dd r\dd\alpha_{D_i},
\end{equation}
where $b_i=t_i I(D_i)/(l_i V_i)$ by \eqref{eq:polar}.
The angular measures have mass one. The next lemma shows
that $b_i$ stays bounded above and away from zero even if
the axes have very different lengths.

\begin{lemma}\label{lem:views}
We have $b_i\asymp1$ and $V_i\le C_d t_i^\gamma$.
After extraction $D_i\to D_*$, $B_i(v)\to B(v)$ in Hausdorff distance
locally uniformly for $0<v<\infty$, and
\begin{equation}\label{eq:projected-mass}
 \MA_{U_i}=\frac{(A_i^{-1})_\#\mu_i}{V_i}
               \ \rightharpoonup\ \dd r\dd\alpha(\theta).
\end{equation}
Here $\alpha$ is finite and nonzero, supported on the entire unit
sphere of $E=\operatorname{im}D_*$. Up to a positive factor the
limit in \eqref{eq:projected-mass} is the image of
$\dd r\dd\sigma_{k-1}$ on $E$ under $D_*|_E$, where $k=\dim E$.
\end{lemma}

\begin{proof}
By conjugacy, $\MA_{U_i}$ is the image of volume on
$\inter\dom\Psi_i$ under $\nabla\Psi_i$. The polar inclusion gives
$\MA_{U_i}(cB)\le C$ for small fixed $c>0$. Also \eqref{eq:chords}
gives
\begin{equation}\label{eq:height-chord}
              \int_{B_i(v)}|\nabla\Psi_i|\dd y\le C_{d,v}
\end{equation}
locally uniformly in $v>0$, with domain boundaries omitted.
A fixed positive volume of $B_i(1)$ has inverse ranks in a fixed
large ball. Thus $\MA_{U_i}(CB)\ge c$.

Applying \eqref{eq:affine-test} on the two balls gives
$b_i\asymp1$. Hence
\[
       V_i\asymp\mathcal U(A_i B)
             \le (\det A_i)^{1/d}=t_i V_i^{-1/d},
\]
since the centered ball maximizes the integral of a decreasing
radial density at fixed volume. This proves the volume bound.

Pass to a limit of $D_i$ and $b_i$. Section~\ref{sec:long} gives the
assertion about the angular measure. Setting $r=s|D_i\theta|$ in the
definition of $\dd r\dd\alpha_{D_i}$ cancels $|D_i\theta|^{-1}$; for
$k>1$, decompose $P_E\theta$ into its length and its independent uniform
direction on $E\cap\sph$ and apply dominated convergence, whereas for
$k=1$ the two poles carry equal weight. Finally
$B_i(v)\subset B_i(w)\subset(w/v)B_i(v)$ for $w\ge v>0$, so compactness
of convex bodies gives the asserted convergence. Every limit body
has interior by the normalization at one.
\end{proof}

We record the conclusion of the next two subsections. The height
dependence survives even when the measures in
\eqref{eq:projected-mass} lose dimension.

\begin{proposition}[Monotonicity in the limit]\label{pr:height-limit}
For the subsequence and bodies of Lemma~\ref{lem:views},
\[
   \frac{\mathcal P_{u_i}(t_i v)}{V_i/t_i^\gamma}
        \longrightarrow\mathcal P_\infty(v)\asymp v^{-\gamma}|B(v)|
                           \qquad(v>0).
\]
The limit is locally absolutely continuous and nonincreasing.
Its formula and derivative are given in \eqref{eq:height-limit}
and \eqref{eq:dissipation}. On any interval of constancy the
projections $v^{-\beta}P_E B(v)$ coincide.
\end{proposition}

For an entire solution of the exact equation one can take a constant
sequence of functions and base heights. Thus $\mathcal P_u$ itself
is nonincreasing in this case. For perturbed data we will use only
the assertion about limits.

\subsection{The ranks below a given height}

Retain the subsequence of Lemma~\ref{lem:views}. Write
\[
 \Omega=\bigcup_{v>0}\inter B(v),\qquad
 \Psi(y)=\inf\{v>0:y\in B(v)\}\quad(y\in\Omega).
\]
The family $B(v)$ is concave under Minkowski addition, by convexity
of $\Psi_i$. Thus $\Psi$ is convex. In fact $\Psi_i\to\Psi$ locally
uniformly on $\Omega$. Each compact subset lies in the interior of
a fixed level and hence eventually in the approximating bodies.
This gives local compactness. Every limit is at least $\Psi$ by
Hausdorff convergence and at most $v$ on $\inter B(v)$, hence also
on $B(v)\cap\Omega$ by continuity. Gradients therefore converge almost everywhere on $\Omega$.
We have compactness of the dual functions on $\Omega$. There
need be no finite limit of $U_i$ on all rank space. We therefore
identify the rank measure on each level by following the inverse
gradients.

Let
\[
 H(v,\theta)=h_{B(v)}(\theta),\quad
 R(v,\theta)=1/\partial_v^+H(v,\theta),\quad
 M(v)=|B(v)| ,
\]
where $1/0=+\infty$. To see why the reciprocal derivative appears, maximize
$rH(w,\theta)-w$ over heights $w$. At a differentiable interior
maximum the equation is $r\partial_w H=1$. The lemma below gives
the corresponding mass identity even when the maximum is not unique. The support
function is nonnegative,
nondecreasing and concave in $v$. In integrals over $B(v)$, its
boundary can always be omitted.

\begin{lemma}\label{lem:cutoff}
For every $v>0$ and every nonnegative Borel function $f$,
\begin{equation}\label{eq:cutoff}
 \int_{B(v)} f(\nabla\Psi(y))\dd y
       =\int\!\int_0^{R(v,\theta)} f(r\theta)\dd r\dd\alpha(\theta).
\end{equation}
In particular $M(v)=\int R\dd\alpha$ and $\int R^2\dd\alpha\le C_{d,v}$.
\end{lemma}

\begin{proof}
For a fixed height $v$, consider a rank $x=r\theta$, $r>0$.
Any slope $y\in\partial U_i(x)$ has height $a=\Psi_i(y)$ satisfying
\[
  r h_{B_i(w)}(\theta)-w\le U_i(x)
       =r h_{B_i(a)}(\theta)-a \qquad(w\ge0).
\]
Indeed the inequality follows from conjugacy, with equality at $y$.
Thus the question whether $a\le v$ can be decided by secants in the
height variable.

First discard exceptional heights. For each $\theta$, concavity
allows only countably many heights with unequal left and right
derivatives of $H$. By Fubini fix $v$ at which they agree for
$\alpha$-almost all directions. If
$r\partial_v H(v,\theta)<1$, a left secant at $v$ has the same
strict inequality. This persists in a neighbourhood of $x$ for
all large $i$. Concavity puts every maximizing height below $v$
on that neighbourhood. For $r\partial_v H(v,\theta)>1$ a right secant
puts all maximizing heights above $v$.

The image of volume on $B_i(v)$ under $\nabla\Psi_i$ is
dominated by $\MA_{U_i}$. It agrees
with that measure on the first open sets just described and vanishes
on the second ones. Its limit on continuous compactly supported tests
is the left side of \eqref{eq:cutoff}, by convergence of the bodies
and gradients. The limiting measure is therefore dominated by
$\dd r\dd\alpha$ and agrees with its indicated restriction on both
regions. On almost every ray only the radius $R(v,\theta)$ can remain
undecided, and radial Lebesgue measure gives it mass zero.
This proves the measure identity at almost every $v$. Take such heights
decreasing to any prescribed $v>0$. The bodies decrease to $B(v)$
and $R$ is right continuous. This proves the identity everywhere.
Apply it to $1$ and $|x|$, using \eqref{eq:height-chord} and Fatou's
lemma for the second test.
\end{proof}

\begin{proof}[Proof of Proposition~\ref{pr:height-limit}]
We can now pass to the limit in the two terms of
\eqref{eq:polar-functional}. The first counts the ranks by height,
the second by the supporting planes of a single section. Their
respective radial cutoffs are $R(v,\theta)$ and $v/H(v,\theta)$.
The limiting functional is
\begin{align}
 \frac{\mathcal P_{u_i}(t_i v)}{V_i/t_i^\gamma}
     &\longrightarrow \mathcal P_\infty(v),\nonumber\\
 \mathcal P_\infty(v)&=(1+\gamma)v^{-1-\gamma}\int_0^v M(w)\dd w
       +(1+\gamma)\beta^{-2}v^\beta\int H(v,\theta)^{-1}\dd\alpha(\theta).
          \label{eq:height-limit}
\end{align}
For the first term use nesting and bounded convergence. For the second
the rescaled polar condition reads $h_{B_i(v)}(x)<v$. Its limiting
boundary is null for $\dd r\dd\alpha$, since $v>0$. On bounded sets
we can use compactly supported cutoffs and \eqref{eq:projected-mass}.
The polar mass beyond radius $N$ is at most $C_{d,v}/N$ by
\eqref{eq:height-chord}, since all corresponding slopes belong to
$B_i(v)$. This proves \eqref{eq:height-limit}. For finiteness, note also that
concavity gives $HR\ge v$ wherever $R$ is finite, so that
$\int H^{-1}\dd\alpha\le M(v)/v$.

\smallskip\noindent\emph{Computing the derivative.}
All angular integrals below use $\alpha$. Put
\[
 A(v)=\int HR^2,\qquad
 \overline A(v)=(1+2d)\int_0^v M(w)\dd w .
\]
The following estimate converts the second moment of the radial
cutoff into the two terms that enter the monotonicity formula.
\begin{equation}\label{eq:height-A}
    A(v)=\int_0^v M(w)\dd w
               +2\int_{B(v)} y\cdot\nabla\Psi(y)\dd y
           \le\overline A(v).
\end{equation}
To prove the identity take $y\in B(v)$, $r\theta=\nabla\Psi(y)$
and $a=\Psi(y)$. Almost everywhere $r>0$ by \eqref{eq:cutoff},
and $a>0$ since a differentiable minimum has gradient zero. The
supporting plane at $y$ gives $\theta\cdot y=H(a,\theta)$.
Indeed the supporting inequality holds on $B(a)\cap\Omega$ and
the rest of $B(a)$ is reached by closure. Thus
$H(v,\theta)=\theta\cdot y+\int_a^v\tfrac{\dd w}{R(w,\theta)}$.
Multiply by $2r$ and integrate in $y$ on $B(v)$. The left side gives
$A(v)$ by \eqref{eq:cutoff}. In the last term apply the same formula
at height $w$ and integrate $2r/R(w,\theta)$ from zero to $R(w,\theta)$.
The result is $\int_0^v M(w)\dd w$.

For the inequality integrate the derivative of
$\rho^d(\Psi(\rho e)-v)$ on each radial interval in $\inter B(v)$.
Each nonempty interval starts at zero and $\Psi$ tends there to zero,
by interpolation with $0\in B(w)$ for every $w>0$. At the far endpoint the boundary term
vanishes if the level $v$ is attained continuously. If the ray
instead reaches $\partial\Omega$ at a smaller limiting height,
the boundary term is negative. Passing from interior endpoints to the limit gives
\[
        \int_{B(v)} y\cdot\nabla\Psi\dd y
                \le d\int_{B(v)}(v-\Psi)\dd y=d\int_0^v M(w)\dd w .
\]
The integrand on the left is nonnegative by radial convexity.

In a homothetic family of degree $\beta$ the two radial cutoffs
satisfy $\beta HR/v=1$. The coefficient $\beta^{-2}$ in
\eqref{eq:polar-functional} makes the deviation from this equality
enter with a fixed sign. Writing $z=\beta HR/v$, differentiation of \eqref{eq:height-limit} gives, for almost every $v$,
\begin{equation}\label{eq:dissipation}
 \frac1{1+\gamma}\frac{\mathrm d\mathcal P_\infty}{\mathrm d\log v}
       =\beta v^{-1-\gamma}(A-\overline A)
              - v^{-\gamma}\int R(z-1)(1-z^{-2})\dd\alpha .
\end{equation}
Indeed $H^{-2}/R\le H^{-1}/v$, which gives local absolute continuity
and permits differentiation of the polar term by domination at the
left endpoint of each compact interval. Expand the product, use
$\int Rz=\beta A/v$ and $(1+2d)\beta=1+\gamma$.
Both terms on the right of \eqref{eq:dissipation} are nonpositive.
The volume comparison follows from \eqref{eq:relative}.
On an interval of constancy $z=1$ almost everywhere, hence
$\partial_v\log H=\beta/v$ along almost every ray. Here $H>0$
on a common set of full angular measure, by $HR\ge v$ and
finiteness of $R$ at positive rational heights. Integration, continuity in
direction and full support on the sphere of $E$ give the assertion
about projections.
\end{proof}

\subsection{The equation on the surviving directions}\label{sec:projected-law}
The last assertion of Proposition~\ref{pr:height-limit} singles out
a projection. We now identify its equation, even when the height
functional is decreasing. This distinction will matter at infinity.

In the principal frames put $a_i=\diam K_{i,t_i}$. Along the
subsequence already chosen, $L_i/a_i\to A\oplus0$, where $A$ is
positive definite on $E$. Indeed $a_i/l_i=\diam(D_i B_i(1))$ has a
positive limit. Thus
\begin{equation}\label{eq:physical}
    K_{i,t_i v}/a_i\longrightarrow C(v)=A P_E B(v),\qquad
                     \diam C(1)=1 .
\end{equation}
The $B(v)$ keep all the volume in normalized coordinates. The $C(v)$
give the profile in the original metric, up to a scalar and a rotation.

\begin{proposition}[Projected equation]\label{pr:project}
Write $k=\dim E$, $\mathcal O=A P_E\Omega$. There is a convex
function $G$ on $\mathcal O$ such that
\[
     \Psi(y)=G(A P_E y),\qquad
     C(v)=\{\overline G\le v\},
\]
where $\overline G$ is the closed extension by epigraph closure.
For a positive weight $w$ on $\mathcal O$ and some $D'>0$,
\begin{equation}\label{eq:fiberpush}
 |B(v)|=\int_{\mathcal O\cap C(v)}w(z)\dd z,\qquad
 (\nabla G)_\#(w\dd z)=D'\dd r\dd\sigma_{k-1}\quad\text{on }E .
\end{equation}
If $k<d$, then $w^{1/(d-k)}$ is concave. If $k=d$, $w$ is constant.
Moreover $W=G^*$ is finite on $E$, $W(0)=\min W=0$,
$\partial W(0)=\{0\}$ and
$\mathcal O\subset\partial W(E)\subset\overline{\mathcal O}$.
Its weighted measure is given by
\begin{equation}\label{eq:weighted}
 \int_{\partial W(H)\cap\mathcal O} w(z)\dd z
      =D'\int_H\dd r\dd\sigma_{k-1}\qquad(H\subset E\ \text{Borel}).
\end{equation}
\end{proposition}

\begin{proof}
By \eqref{eq:cutoff}, $\nabla\Psi\in E$ almost everywhere.
Integration on lines and continuity show that $\Psi$ is constant
on every fiber of $A P_E$ in $\Omega$. This defines $G$. The set
$B(v)$ is the closure of its interior, where $\Psi\le v$.
Conversely, $\Psi(y)\le v$ implies $y\in B(v)$ by right continuity
of the bodies. Taking closures and using
$\bigcap_{\eta>0}C(v+\eta)=C(v)$ gives the stated sublevels.

For $z\in\mathcal O$ the entire fiber
\[
    \Omega_z=\{q\in E^\perp:A^{-1}z+q\in\Omega\}
\]
lies, after translation, in $B(v)$ whenever $v>G(z)$. Hence
$w(z)=|\Omega_z|_{d-k}/\det A$ is finite and positive, with the
zero-dimensional volume taken as one. Slicing gives the first
identity in \eqref{eq:fiberpush}, and Brunn--Minkowski gives the
concavity.

\smallskip\noindent\emph{Large heights.}
Proposition~\ref{pr:height-limit} implies
\begin{equation}\label{eq:two-volumes}
 |B(v)|\lesssim v^\gamma\quad(v\ge1),\qquad
 |B(v)|\gtrsim v^\gamma\quad(0<v\le1).
\end{equation}
For $v\ge1$, $B(v)$ contains a fixed unit ball, so even its diameter
is at most $C v^\gamma$, by taking convex hulls with that ball.
Thus $R(v,\theta)\ge v/H(v,\theta)\gtrsim v^{1-\gamma}$.
Let $v\to\infty$ in \eqref{eq:cutoff}. Since $A$ is a positive scalar
multiple of $D_*|_E$ and $\nabla\Psi=A\nabla G$, applying $A^{-1}$ to
the limiting ranks cancels the linear distortion $D_*|_E$ in
Lemma~\ref{lem:views} up to a positive constant. This proves the second
identity in \eqref{eq:fiberpush}.
The sublinear diameter bound also makes $W$ finite.
As $\inf G=0$ and $0\in C(v)$ for every $v>0$, $W(0)=\min W=0$.

\smallskip\noindent\emph{Small heights.}
If $\bigcap_{v>0}C(v)$ contained a nonzero point, nesting and
compactness would give $z\in\bigcap_{v>0} B(v)$ with $P_E z\ne0$.
For $y\in z/4+\frac12\inter B(v)$ both $y\pm z/4$ lie in $B(v)$.
Thus $|\nabla\Psi(y)\cdot z|\le4v$ almost everywhere there.
Among gradients of length at most one this slab costs
$O_z(v\log(e/v))$ in \eqref{eq:cutoff}. Indeed $\alpha$ has bounded
density on the sphere of $E$, so integrate $C_z\min(1,v/r)$ in
$r$, also valid for the two poles when $k=1$. Gradients of length
above one cost $O(v)$ by \eqref{eq:chords} on $B(v)\subset B(1)$.
This contradicts the second inequality in \eqref{eq:two-volumes}.
Consequently $\partial W(0)=\{\overline G=0\}=\{0\}$.

Finally $G$ has a supporting plane at each point of $\mathcal O$,
and $\dom\overline G\subset\overline{\mathcal O}$. At almost
every $z\in\mathcal O$, $z\in\partial W(H)$ precisely when
$\nabla G(z)\in H$. This proves \eqref{eq:weighted}.
\end{proof}

\section{Rigidity at the radial scale}\label{sec:rigidity}
By \eqref{eq:dissipation}, a constant limit of the functional forces
the two cutoffs to be proportional. We first show that this recovers
the radial solution, even if we began with arbitrarily thin sections.
We then use that conclusion twice. Sections of small normalized
volume must lose a fixed fraction of that volume over a bounded
range of scales. For the remaining solutions every section becomes
round as the density error goes to zero. A final argument on annuli
gives the linear rate.

\subsection{Equality and the projected equation}

A constant value of the limiting functional should characterize a
ball. There is a difficulty. The dissipation sees only directions
in $E$, whereas the sections still have dimension $d$. Proposition~\ref{pr:project}
turns this difficulty into a question about a weighted equation.

\begin{lemma}\label{lem:plateau}
If a sequence as in Lemma~\ref{lem:views} satisfies
\begin{equation}\label{eq:plateau}
       \mathcal P_{u_i}(t_i v)/\mathcal P_{u_i}(t_i)\longrightarrow1
                  \qquad(v>0),
\end{equation}
then, in the original coordinates,
\begin{align}
       t_i^{-\beta}K_{i,t_i v}&\longrightarrow q_d v^\beta\bb ,
          & \mathcal P_{u_i}(t_i)&\longrightarrow
                  \mathcal P_{U_{\rm rad}}(1),\label{eq:round-level}\\
       t_i^{-1}u_i(t_i^\gamma x)&\longrightarrow U_{\rm rad}(x).
          \label{eq:round-fn}
\end{align}
The first convergence is in Hausdorff distance locally uniformly
for $v>0$, and the last is locally uniform in $x$.
It suffices in \eqref{eq:plateau} to use all integer powers of two.
\end{lemma}

\begin{proof}[Proof up to angular rigidity]
Proposition~\ref{pr:height-limit} makes $\mathcal P_\infty$
constant, even under the dyadic hypothesis. By \eqref{eq:physical},
\begin{equation}\label{eq:homothetic}
         C(v)=v^\beta K,\qquad K=C(1),\qquad G=\rho_K^{d+1}
                           \quad\text{on }\mathcal O ,
\end{equation}
where $\rho_K$ is the gauge of $K$. Indeed the first equality
gives all the sublevels of $\overline G$. Here
$\mathcal O=\inter_E\dom\rho_K$, since $\mathcal O$ is open and
convex and $\mathcal O\subset\dom\overline G\subset\overline{\mathcal O}$.
We cannot yet assume that zero is interior to $K$.
By \eqref{eq:fiberpush}, the gradient of this power of the gauge
takes a log-concave weight to a measure with uniform directions.
The exponent is still $d+1$, even if $k<d$.
\end{proof}

\subsection{Angular rigidity}\label{sec:angular}

In full dimension, with constant weight and a smooth body of positive
curvature containing zero in its interior, the homogeneous problem
reduces to $h^2\det(\nabla^2_{\sph}h+hI)=\mathrm{const}$. This is the
constant $L_{-1}$ Minkowski equation, a case of the classification of
smooth self-similar shrinkers \cite{Andrews,BCD,IM}. For the role of the
zero set of a support function see \cite{BBC,CKL}. The position-vector
test below is related to \cite[Lemma~3.2 and Theorem~4.1]{IM}. We need
it on an open cone, with a log-concave weight, before either the dimension
or positivity of the support function has been settled.

\begin{lemma}\label{lem:bl}
Let $\mathcal C\subset\R^k$ be open and convex, $w$ positive and
log-concave there, and $V$ finite convex on $\mathcal C$, with positive
definite Alexandrov Hessian almost everywhere. Suppose $w e^{-V}\dd y$
normalizes to a probability $\pi$. For any bounded locally Lipschitz
vector function $Z$ on $\mathcal C$,
\[
   \int\left|Z-\int Z\dd\pi\right|^2\dd\pi
       \le\int \tr\big(DZ(D^2V)^{-1}DZ^{\mathsf T}\big)\dd\pi .
\]
\end{lemma}
\begin{proof}
Here are the approximation details for the Brascamp--Lieb inequality
\cite[Theorem~4.1]{BL}. First restrict to a compact convex body
$A\subset\mathcal C$. Extend $V$ and $-\log w$ convexly and Lipschitzly
to all of $\R^k$ by taking the supremum of their supporting planes
from a relatively compact neighbourhood of $A$. Convolve both extensions
at scale $\tau$ and add $\delta |y|^2/2$ to the smoothed $V$, with
$\delta>0$. Use a bounded Lipschitz extension of each component of $Z|_A$.

To localize to $A$, add the convex penalty
$N\dist(y,A)^2$ smoothed at an independent scale. The Hessians of both
the penalty and the smoothed $-\log w$ can be omitted on the right,
since they only decrease the inverse. Mollify the test function, then
let its smoothing scale and the penalty smoothing scale tend to zero
at fixed $N,\tau,\delta$. The inverse is bounded by $\delta^{-1}I$,
the gradients of the tests are bounded and converge almost everywhere,
and the quadratic term gives integrable tails. These bounds also
justify any cutoff of the smooth tests at infinity. Now let $N\to\infty$
by dominated convergence.

On $A$, as $\tau\downarrow0$, the Hessian of the smoothed $V$ converges
to its Alexandrov Hessian almost everywhere. Integrate the second-order
expansion, valid almost everywhere by Alexandrov's theorem
\cite{EG}, against the second derivatives of the mollifier. Use dominated convergence at fixed $\delta$,
then uniform convergence of the weights and monotone convergence of
the inverse forms as $\delta\downarrow0$. Finally exhaust $\mathcal C$
by compact convex bodies.
\end{proof}

\begin{lemma}\label{lem:ball}
Let $d\ge2$, $1\le k\le d$, and let $K\subset\R^k$ be a convex body
containing zero. Let $\rho$ be its gauge, $\mathcal C=\inter\dom\rho$ and
$G=\rho^{d+1}$. Suppose that for some positive log-concave $w$ on
$\mathcal C$, $\nabla G$ sends $w\dd y$ there to
$D'\dd r\dd\sigma_{k-1}$ on $\R^k$, with $D'>0$.
Then $k=d$ and $K$ is a ball centered at zero.
\end{lemma}
\begin{proof}
The competing dimensions enter through two different integrals.
In radial coordinates the power in the volume element remembers
$d$, whereas the spherical Laplacian sees only $k$. We compare them
by applying Lemma~\ref{lem:bl} to the point where a ray meets the
boundary of $K$.

\smallskip\noindent\emph{Radial coordinates.}
Let $h=h_K$, $Y(\theta)=Dh(\theta)$ and $q=d+1$. Angular integrals
in this proof use probability area on $\Sph^{k-1}$. Conjugation gives
$G^*=(q-1)(h/q)^{q/(q-1)}$.
The transported pairs avoid the exceptional sets of both gradients,
since both marginals are absolutely continuous. Fenchel equality
therefore makes the gradients inverse almost everywhere. For almost every pair $x=r\theta=\nabla G(y)$ we have
$\rho=\rho(y)>0$ and $x\cdot y=q\rho^q$, so $h(\theta)>0$ and
\begin{equation}\label{eq:hom-pair}
           y=\rho Y(\theta),\qquad r=q\rho^{q-1}/h(\theta),
               \qquad \nabla\rho(y)=\theta/h(\theta).
\end{equation}
Changing variables in $r$ gives the expression for $w(y)\dd y$
in the coordinates $(\rho,\theta)$,
\begin{equation}\label{eq:joint}
          D'qd\,\rho^{d-1}\dd\rho\,\frac{\dd\sigma_{k-1}(\theta)}{h(\theta)}.
\end{equation}
In particular $W=\int h^{-1}<\infty$. Indeed $w$ is bounded above
on the bounded set $K\cap\mathcal C$ by a supporting affine upper
bound for $\log w$. The exponent in \eqref{eq:joint} is $d-1$,
even when the directions lie on a smaller sphere.

\smallskip\noindent\emph{The inverse Hessian.}
For almost every pair the Hessians of $G$ and $G^*$ exist and are
mutual inverses. At a point of second-order expansion the slopes of
a convex function at displacement $v$ have first-order expansion
with error $o(|v|)$ uniform over those slopes. Test secants of lengths
$\eta|v|$ along an orthonormal basis and then let $\eta\downarrow0$.
Apply the two expansions successively, first taking an arbitrary
displacement of $y$ in the open cone and then a corresponding slope
of $G$. This gives the inverse identity. The Hessian of $h$ exists
almost everywhere on the sphere by homogeneity. Differentiating $G^*$
now gives
\begin{equation}\label{eq:angular-inv}
   (D^2G(y))^{-1}=\frac{\rho}{r}
            \left(D^2h(\theta)+\frac{Y\otimes Y}{dh}\right),
\end{equation}
where $D^2h$ is the Euclidean Hessian at $\theta$.

\smallskip\noindent\emph{Removing the radial derivative.}
For $1<b<d$ take $V=\rho^b$ and $Z=y/\rho$. Let
$J_0=I-Y\otimes\theta/h$. Then $DZ=J_0/\rho$, $J_0Y=0$ and
$D^2h\,\theta=0$. By the chain rule,
\[
 D^2V=\frac{b}{q}\rho^{b-q}
    \left[D^2G+\left(\frac bq-1\right)\rho^{-q}x\otimes x\right].
\]
Since $(D^2G)^{-1}x=y/(q-1)$,
the rank-one update of the identity obtained by congruence with
$(D^2G)^{-1/2}$ has exceptional eigenvalue $(b-1)/(q-1)>0$.
The correction to the inverse after removing the scalar factor is
a multiple of $y\otimes y$. It disappears because $DZ\,y=0$.
Combining this with \eqref{eq:angular-inv} gives
\begin{equation}\label{eq:trace}
       \tr\big(DZ(D^2V)^{-1}DZ^{\mathsf T}\big)
               =\frac{h}{b\rho^b}\tr D^2h .
\end{equation}
The angular integral $\int\tr D^2h$ is at most $(k-1)\int h$.
Indeed $\Delta_{\Sph^{k-1}}h+(k-1)h$ is a nonnegative measure
with absolutely continuous part $\tr D^2h$ against area, by writing
the distributional Laplacian of the homogeneous convex function in
polar coordinates. The spherical Laplacian has zero integral. For
$k=1$ the Euclidean Hessian is zero on both open rays.

The test $Z$ is bounded. If $0\in\mathcal C$, cut it off on
$\rho\le\eta$ with derivative of the cutoff bounded by $C/\eta$ on
$[\eta,2\eta]$. The extra squared norm of the derivative in the
right side of Lemma~\ref{lem:bl} is $O_b(\eta^{d-b})$, by
\eqref{eq:joint} and the identity
\[
      \langle\nabla\rho,(D^2V)^{-1}\nabla\rho\rangle
                        =\rho^{2-b}/(b(b-1)),
\]
obtained by applying the Hessian to the radial vector; the cross term
vanishes identically since $(D^2V)^{-1}\nabla\rho$ is radial and
$DZ\,y=0$. If $0\notin\mathcal C$ the
test is already locally Lipschitz there.

\smallskip\noindent\emph{Comparing dimensions.}
By \eqref{eq:joint}, under the normalized measure $w e^{-V}\dd y$
the direction has law $\dd\sigma_{k-1}/(Wh)$, independently of
the gauge radius $\rho$. The radial mean of $1/(b\rho^b)$
is $1/(d-b)$ by integration by parts. Lemma~\ref{lem:bl} and
\eqref{eq:trace}, followed by $b\downarrow1$, therefore give
\begin{equation}\label{eq:angular}
 (d-1)\left(\int\frac{|Y|^2}{h}
         -\frac{|\int Y/h|^2}{W}\right)
                  \le\int\tr D^2h\le(k-1)\int h .
\end{equation}
Write $T=Y-h\theta$, tangent to the sphere. Since $\int\theta=0$,
the parenthesis on the left equals
\[
         \int h+\int\frac{|T-\bar T|^2}{h},\qquad
              \bar T=W^{-1}\int T/h .
\]
As $\int h>0$ we must have $k=d$, and then $T$ is constant. A fixed
vector tangent at almost every direction is zero. Thus the Lipschitz
function $h$ has zero tangential gradient almost everywhere and is
constant on the connected sphere $\sph$.
\end{proof}

\begin{proof}[Completion of the proof of Lemma~\ref{lem:plateau}]
Apply Lemma~\ref{lem:ball} to \eqref{eq:homothetic} and
\eqref{eq:fiberpush}. It gives $k=d$ and a centered ball
\emph{in the original metric}, because the change by $A$ in
\eqref{eq:physical} has already undone the angular distortion.
The matrices $D_i$ now have an invertible limit. From
$V_i\asymp t_i I(D_i)/l_i$ we obtain $l_i\asymp t_i^\beta$.

Pass to a limit of $a_i/t_i^\beta$. The scalar sublevels in
\eqref{eq:round-level} therefore converge to $c v^\beta\bb$ for
some $c>0$. By conjugacy the scalar potentials converge locally
uniformly to the corresponding radial power. Indeed in the
supremum over heights, one large fixed height cuts off the tail
for bounded ranks, since the ratio of support to height decreases
and its limit at that fixed height can be made arbitrarily small.
Small heights contribute at most the support of a small fixed level.

The Monge--Amp\`ere measures of $t_i^{-1}u_i(t_i^\gamma\,\cdot)$
lie between $(1\pm\epsilon_i)\mathcal U$ by homogeneity.
Weak continuity of Alexandrov measure now fixes the scalar limit as $U_{\rm rad}$,
and $c=q_d$. Finally \eqref{eq:height-limit}, or the same two
integrals in scalar coordinates, gives the asserted value of the
functional. This identifies every subsequential limit.
\end{proof}

\subsection{From one height to a growth gap}\label{sec:gap}
In this subsection $u$ is an entire solution as in
Theorem~\ref{th:liouville}, with $D=1$. Write
\[
             P(t)=\mathcal P_u(t),\qquad
             p_*=\mathcal P_{U_{\rm rad}}(1).
\]
There is a dimensional upper bound
\begin{equation}\label{eq:height-bound}
       0<P(t)\asymp |K_t| t^{-\gamma}\le C_d
                         \qquad(t>0,\ \epsilon\le1/2).
\end{equation}
Indeed \eqref{eq:relative} gives the comparison. The two ball
estimates in Lemma~\ref{lem:views} give $V\asymp\mathcal U(AB)$
directly from the measure bounds, so the same rearrangement gives
$V\le C_dt^\gamma$. There is no corresponding lower bound yet.

\begin{lemma}[Propagation in height]\label{lem:propagation}
Fix $0<\delta<1/2$. There exist $A>1$, $0<q<1$ and $\epsilon_0>0$
depending only on $d,\delta$ such that the following implications
hold at every height if $\epsilon\le\epsilon_0$.
\begin{align}
      P(t)\le(1-\delta)p_*&\ \Longrightarrow\
                          P(At)\le(1-q)P(t),\label{eq:prop-low}\\
      P(t)\ge(1+\delta)p_*&\ \Longrightarrow\
                          P(t/A)\ge(1+q)P(t).\label{eq:prop-high}
\end{align}
\end{lemma}

\begin{proof}
For errors tending to zero and arbitrary heights $t_i$,
\[
                 \limsup_i P_i(2t_i)/P_i(t_i)\le1 .
\]
Indeed Lemma~\ref{lem:views} applies at all heights. The
normalization in
\eqref{eq:height-limit} cancels in the ratio and the limiting
denominator is positive. Now use \eqref{eq:dissipation}.
Consequently we can choose $\epsilon_m\downarrow0$ so that for
each integer $m\ge2$,
$P(2s)/P(s)\le\exp(1/m^2)$ for every $s>0$ if
$\epsilon\le\epsilon_m$.

Take $A=2^{2m}$ and $q=1/m$. If \eqref{eq:prop-low} fails for
arbitrarily large $m$ at these errors, every value $P(2^j t)/P(t)$
for $0\le j\le 2m$ lies in
\[
                  [(1-1/m)e^{-2/m},e^{2/m}].
\]
At the middle height $2^m t$ the ratio for every fixed dyadic
dilation therefore tends to one. Lemma~\ref{lem:plateau} forces
$P(2^m t)\to p_*$, hence $P(t)\to p_*$, a contradiction.
For \eqref{eq:prop-high} use the interval of heights ending at $t$.
A failure puts $P(2^{-j}t)/P(t)$ for $0\le j\le 2m$ in
$[e^{-2/m},(1+1/m)e^{2/m}]$, with the same contradiction at
$2^{-m}t$. Thus both implications hold for all sufficiently large $m$.
\end{proof}

A high value is impossible, since iterating \eqref{eq:prop-high}
towards zero would violate \eqref{eq:height-bound}. A low value
has a different consequence. Fix $\delta=1/3$ once and for all.
If \eqref{eq:prop-low} applies at any height, iteration towards
infinity gives
\begin{equation}\label{eq:loss}
       |K_s|\le C(u) s^{\gamma-\xi}\quad\text{for large }s,\qquad
           \xi=\min\{\gamma/2,-\log(1-q)/\log A\}>0 .
\end{equation}
Between these heights use $K_{At}\subset A K_t$ and
\eqref{eq:height-bound}.

To return to the original variables, let
$M(R)=\max_{|x|=R}u(x)$. Every slope
$y$ over $(R/2)B$ satisfies $|y|\le2M(R)/R$ by secants. Thus
$u^*(y)\le M(R)$ and
\[
         R/4\le \MA_u((R/2)B)\le |K_{M(R)}|
                                    \le C(u) M(R)^{\gamma-\xi}
\]
for all large $R$, since $u$ is convex and nonconstant. In particular \eqref{eq:loss} forces strictly faster growth
than $R^\kappa$ by a fixed power.

Consider now the other case, $P(t)>2p_*/3$ at every height. Given any smaller $\delta>0$, take the error small
enough for Lemma~\ref{lem:propagation}. Iteration of
\eqref{eq:prop-low} would contradict the lower bound just obtained.
Thus $P(t)\to p_*$ uniformly in height as the error tends to zero.
For any sequence $u_i$ of these solutions with $\epsilon_i\to0$
we deduce
\begin{equation}\label{eq:qualitative}
       \sup_{x\ne0}\frac{|u_i(x)-U_{\rm rad}(x)|}{|x|^\kappa}
                        \longrightarrow0 .
\end{equation}
Indeed a point $x_i$ violating this convergence can be moved
to the unit sphere by taking $t_i=|x_i|^\kappa$ in
Lemma~\ref{lem:plateau}. The uniform control of $P_i$ gives its
hypothesis at these heights, contradicting \eqref{eq:round-fn}.

\subsection{From compactness to linear control}\label{sec:linear}
We prove \eqref{eq:linearLiouville} in the second case just
discussed. Write
$W=U_{\rm rad}$ for the radial solution with $D=1$.
On fixed annuli the function $W$ is smooth and uniformly convex.
We first record the local comparison used twice below.

\begin{lemma}\label{lem:replacement}
Let $B_r(x_0)$ lie in $\{1/2<|x|<2\}$ and let $U$ be finite
convex there with $(1-\epsilon)\MA_W\le\MA_U\le(1+\epsilon)\MA_W$
as measures, where $\epsilon\ge0$. Let $\ell$ be affine and put $E=\sup_{B_r(x_0)}|U-W-\ell|$. Suppose $E/r^2+\epsilon$ is
sufficiently small. On $B_{cr}(x_0)$ there is a function $V$ with
$\det D^2V=\det D^2W$ such that
\begin{align}
 \|U-\ell-V\|_\infty&\le C\epsilon r^2,\nonumber\\
 \sum_{j=0}^2 r^j\|D^j(V-W)\|_\infty
                         &\le C(E+\epsilon r^2).\label{eq:replace}
\end{align}
The constants are dimensional. In unit ball coordinates, after
division of heights by $r^2$, $D^2V$ has uniform ellipticity and
H\"older bounds on the smaller ball.
\end{lemma}

\begin{proof}
Translate and dilate to the unit ball, dividing heights by $r^2$.
Subtract $\ell$ from $U$ and the tangent plane of $W$ at the center
from both functions. Keep the same notation, so $r=1$.
For a small fixed $h>0$, the section $S=\{U<h\}$ in the ball
contains a fixed ball about zero and is contained in the half-ball.
This follows from the two Hessian bounds for $W$ and smallness of $E$.
Solve the Alexandrov Dirichlet problem on $S$ with determinant
$\det D^2W$ and boundary value $h$. Denote the solution by $V$.
The comparison principle gives
\[
 (1-\epsilon)^{1/d}(h-V)\le h-U\le(1+\epsilon)^{1/d}(h-V).
\]
Since $h-U\le h+E$, we obtain $\|U-V\|_\infty\le C\epsilon$.

For existence and uniform regularity we use
\cite[Theorems~2.9 and~2.19 of v1]{dephilippisfigalli}, see also
\cite{caffW,figallibook}. The first theorem applies to $V-h$ with
zero boundary values on a bounded convex set. For the second, use
the positive square root of $D^2W(0)$ and a dilation of order
$h^{-1/2}$. For this change $x\mapsto Lx$ multiply $V-h$ by
$|\det L|^{2/d}$ so the new determinant is $(\det D^2W)\circ L^{-1}$.
By Taylor expansion and $E\ll h$, the transformed
section can be chosen between $B$ and $(3/2)B$. Here $h$ is fixed
and dimensional. The transformed right hand side has uniform
positive lower and upper bounds and a uniform $C^1$ norm, since the
original balls are in a fixed annulus. The estimate on the inner
half-ball pulls back to a $C^{2,\alpha}$ bound on a fixed ball
about zero. The determinant lower bound then gives uniform
ellipticity.
Now $V-W$ solves a linear equation with coefficient matrix the average
of the cofactor along the segment of Hessians between $D^2W$ and
$D^2V$. The interior Schauder estimate \cite[Chapter~6]{GT} gives
\eqref{eq:replace} on a further smaller ball.
\end{proof}

The exponent $\kappa$ lies strictly between two consecutive
growth rates of the linearized equation.

\begin{lemma}\label{lem:modes}
Write $r=|x|$. Suppose $Z$ solves
\begin{equation}\label{eq:radial-linear}
 L_*Z:=Z_{rr}+\frac{d-1}{dr}Z_r+\frac1{dr^2}\Delta_{\sph}Z=0
                          \quad\text{on }\R^d\setminus\{0\}.
\end{equation}
If $|Z(x)|\le C|x|^\kappa$ everywhere, then $Z=0$.
\end{lemma}
\begin{proof}
Projection onto a spherical harmonic of degree $j$ gives an Euler
equation with two distinct powers $r^\lambda$, where
$d\lambda(\lambda-1/d)=j(j+d-2)$. The bounds at zero and at
infinity allow only $\lambda=\kappa$. But then the left side is
$d+1$, strictly between $d-1$ and $2d$, the eigenvalues for $j=1,2$.
Thus every spherical harmonic coefficient vanishes.
\end{proof}

\begin{proof}[Proof of \eqref{eq:linearLiouville} when $P>2p_*/3$]
Suppose first
that the estimate for potentials fails. By
\eqref{eq:qualitative} we can take $\epsilon_i\downarrow0$ and
solutions with
\[
       A_i=\sup_{x\ne0}\frac{|U_i-W|}{|x|^\kappa}\to0,\qquad
                        \epsilon_i=o(A_i),\qquad A_i>0 .
\]
Choose a radius at which the quotient exceeds $A_i/2$ at
some point, and dilate that radius to one. Thus $\sup_{\sph}|U_i-W|\ge A_i/2$. By
Lemma~\ref{lem:replacement} at fixed radii, $(U_i-W)/A_i$ is locally
uniformly approximated by $(V_i-W)/A_i$ on the smaller balls,
with error $O(\epsilon_i/A_i)$. These latter functions have uniform
interior $C^{2,\alpha}$ bounds by the same linear estimate.
Their coefficient matrices converge to $\operatorname{cof}D^2W$
by \eqref{eq:replace}. By dilation and a diagonal subsequence, on all
annuli we obtain a limit $Z$ with $|Z|\le|x|^\kappa$,
$\sup_{\sph}|Z|\ge1/2$, solving \eqref{eq:radial-linear}.
Indeed the radial eigenvalue of $D^2W$ is $1/d$ times a tangential
one. Lemma~\ref{lem:modes} forces $Z=0$. This is a contradiction.

It remains to control all slopes with the same order of error.
At $x_0\in\sph$ start at a small fixed radius $r_0$ with $\ell=0$
and $E_{r_0}\le C\epsilon$ by the potential estimate. Given a radius
$r$ and an affine correction $\ell$, add to it the tangent plane of
$V-W$ at $x_0$, with $V$ from Lemma~\ref{lem:replacement}.
For $0<\tau<c/2$ Taylor's formula gives the new error and the
change in slope,
\[
 E_{\tau r}\le C\tau^2 E_r+C\epsilon r^2,\qquad
       |\Delta\nabla\ell|\le C(E_r/r+\epsilon r).
\]
Fix $\tau$ so that $C\tau^2\le\tau^{3/2}/2$, then take $M$ large
enough to propagate $E_r\le M\epsilon r^{3/2}$ down to the first
radius $r\le\epsilon$. This is permitted since $E_r/r^2$ stays
$O(\sqrt\epsilon)$ until then. The slope increments sum to $O(\epsilon)$.
At the last radius $r\asymp\epsilon$, take any $p\in\partial U(x_0)$.
Testing against $x_0\pm re/2$ for every unit vector $e$ gives
$|p-\nabla W(x_0)-\nabla\ell|\le4E_r/r+Cr=O(\epsilon)$,
where $Cr$ bounds the variation of $\nabla W$.
The case $\epsilon=0$ follows already from \eqref{eq:qualitative}
applied to the constant sequence. Dilation and restoration of $D$
give \eqref{eq:linearLiouville}.
\end{proof}

We have proved the following preliminary form of rigidity, in
every dimension $d\ge2$. The exponent $\xi$ was fixed at $\delta=1/3$
before decreasing the allowed density error for the linear estimate.

\begin{corollary}\label{cor:preliminary}
For sufficiently small dimensional $\epsilon$, either
\eqref{eq:linearLiouville} or the volume loss \eqref{eq:loss}
holds. In particular an entire solution of the exact equation
as in Theorem~\ref{th:liouville} with $U(x)=O(|x|^\kappa)$ at
infinity equals $U_D$.
\end{corollary}

\section{The possible growth rates at infinity}\label{sec:spectrum}

Suppose from now on that \eqref{eq:loss} holds. The sections of
the conjugate become thin. If $k$ axes stay long, we expect the
volume to grow like the $k$th power of the diameter. Since the
mass in the polar is essentially the height divided by that
diameter, the diameter should then grow like $t^{1/(k+1)}$.
Conjugacy predicts growth of order $R^{1+1/k}$ for the solution.
There are two difficulties. The long directions might change
with height, and for one long axis the polar mass has an extra
logarithmic factor.

We first identify the limits with the fewest long directions.
The key issue is whether their projected domains fill the long
space. If they do, the weight in Proposition~\ref{pr:project}
is constant. The equation then becomes the original equation in
a lower dimension.

\subsection{Reflection in the projected problem}\label{sec:reflection}
We show first that the projected domain cannot be a proper cone.
The argument uses both the radial right hand side and the concavity
of the root of the weight.

\begin{lemma}\label{lem:reflection}
In Proposition~\ref{pr:project}, if $k<d$ and
$\overline{\mathcal O}$ is a cone, then $\mathcal O=E$.
\end{lemma}

\begin{proof}
Put $C=\overline{\mathcal O}$ and $n=d-k$. Suppose $C\ne E$.
There is a unit vector $e\in\mathcal O$ such that $e\cdot z\ge0$
for all $z\in C$. Indeed in the orthogonal complement of
$C\cap(-C)$ the remaining pointed cone has a compact base. Take
a hyperplane section by a linear functional strictly positive
away from the vertex. The point of this base nearest zero has
strictly positive scalar product with the entire base, so a small
perturbation into the interior and normalization suffice.
In particular $W$ is nondecreasing along $e$.

\smallskip\noindent\emph{Strict increase away from zero.}
We claim that
\begin{equation}\label{eq:reflect-pos}
    p\cdot e>0\quad\text{if }p\in\partial W(x),\quad
                          x\cdot e\ge0,\quad x\ne0 .
\end{equation}
We need the localization argument of Lemma~\ref{lem:exposed}
with the weight in \eqref{eq:weighted}, which may vanish at
the boundary. We give the modification.

Take any bounded section cut out by an affine function and contained
in a compact annulus. Normalize it by its John ellipsoid, subtract
the affine function and divide by the depth. Write $S$ for the
new section and $f$ for the function, so $\B^k\subset S\subset k \B^k$
and $\min f=-1$. The transformed source has upper and lower
density bounds of fixed ratio. The transformed weight $w_0$ still
has concave $n$th root on its open convex domain, and all slopes
are in the closure of that domain. Minimizing small tilts shows
that $\partial f(S)$ contains a fixed ball about zero, so the open
domain contains that ball. On $\tfrac12 \B^k$ all slopes are bounded
by secants. At such bounded slopes in the domain,
$w_0\le C_1 w_0(0)$ by joining to an opposite point in the ball
and using concavity. Thus the source mass of $\tfrac12 \B^k$, and
hence of $S$, is at most $C_2 w_0(0)$.

If $f(x)\le-1/2$, the slope image contains
$\tfrac14(S-x)^\circ$. Its volume is at least
$c/\dist(x,\partial S)$ by the supporting-plane argument of
Lemma~\ref{lem:exposed}. On the interior of its half dilate
$w_0\ge2^{-n} w_0(0)$. Consequently $x$ stays a fixed distance
from the boundary. The shrinking tilted sections in the same
lemma, taken about any nonzero exposed point of a nonsingleton
contact set, would violate this conclusion. Indeed the exposed
point has at least half the depth, and its relative distance to
the forward supporting plane tends to zero.

A contact set contains no line, since that would put all slopes in
one affine hyperplane. Thus its recession cone is pointed. Any
linear functional strictly negative on the nonzero recession
directions attains its maximum on the contact set, uniquely at
differentiability points of its support function. Such functionals
form a nonempty open set. For a nonsingleton contact set every point exposed in
this way must be zero. The set thus contains zero, hence its
recession cone. A point of the set outside that cone could be
strictly separated from it. Perturbing the separating functional
first into the interior of the polar cone and then to a point of
differentiability would give a nonzero exposed point. The contact slope must then be zero by $\partial W(0)=\{0\}$.

If $p\cdot e=0$ in \eqref{eq:reflect-pos}, monotonicity and the
supporting inequality make $x-te$, $t\ge0$, a contact ray. It
follows that $W(rx)=0$ for all $r>0$, forcing $x\cdot z\le0$ for
every slope $z$ by testing along this ray. The slopes include a
neighbourhood of $e$, which is impossible.

\smallskip\noindent\emph{Comparison in the half-ball.}
Let $S$ now denote reflection across $e^\perp$. On the hemisphere
$|x|=1$, $x\cdot e\ge0$, we have
\[
                   W(x)\ge W(Sx)+c\, x\cdot e .
\]
Indeed on the last segment of length $(x\cdot e)/2$ from $Sx$ to
$x$, \eqref{eq:reflect-pos} gives a uniform positive lower bound
on the directional slopes by compactness. Use monotonicity on the
rest. For $\delta>0$ put
\[
       V(x)=(1+\delta)W(Sx)+c\,x\cdot e-\delta M ,
\]
where $M$ is a large fixed constant. Then $H=\{V>W\}$ in the
positive half-ball is compactly contained there. For $x\in H$,
$p\in\partial W(Sx)$, convexity gives
\[
 (x\cdot e)(c-2p\cdot e)>\delta(M-\sup_{\B^k} W).
\]
Hence the map $p\mapsto(1+\delta)Sp+c e$ adds a vector in $C$.
Indeed its increment is $(c-2p\cdot e)e+\delta Sp$, $e$ is
interior and $p$ is uniformly bounded. This fixes the choice of $M$.

The positive concave root of $w$ cannot decrease along an infinite
ray in its domain. Thus this map sends the indicated slopes in
$\mathcal O$ into $\mathcal O$ without decreasing the weight. On the other hand $\partial V(H)\subset\partial W(H)$
by minimization, since $V=W$ on $\partial H$. We obtain
\[
  \int_{\partial W(H)\cap\mathcal O}w
       \ge (1+\delta)^k\int_{\partial W(SH)\cap\mathcal O}w .
\]
The two integrals are equal by \eqref{eq:weighted}. Hence $H$ is
empty. Letting $\delta\downarrow0$ contradicts differentiability
at zero by taking $x$ on the positive $e$-axis.
\end{proof}

\subsection{The limits with the fewest long axes}\label{sec:least}
For a section $K_t$ write
\[
      a(t)=\diam K_t,\qquad l_1(t)\ge\cdots\ge l_d(t),\qquad
                  V(t)=\prod_j l_j(t)
\]
for its diameter, John semiaxes and their product. Use $L_t$ for
the positive definite John matrix and $D_t=L_t/l_1(t)$. In the
normalization $D=1$, for $\epsilon\le 1/2$, the two ball estimates
of Lemma~\ref{lem:views} give
\begin{equation}\label{eq:global-volume}
     |K_t|\asymp V(t)\asymp\frac{t I(D_t)}{a(t)},\qquad
                        a(t)\asymp l_1(t).
\end{equation}
Here and below one can work in any orthonormal frame. Since
$I\ge1$, \eqref{eq:loss} implies
\[
      a(t)\gtrsim_U t^{\beta+\xi},\qquad
      \left(\frac{l_d(t)}{l_1(t)}\right)^{d-1}
             \lesssim\frac{V(t)}{a(t)^d}
             \lesssim_U t^{-(d+1)\xi} .
\]
The constant $\xi>0$ in the first exponent is the loss in
\eqref{eq:loss}.

Consider a sequence of solutions with $\epsilon_i\to0$ in this
case and choose $s_i$ so late that $l_{d,i}/l_{1,i}\le1/i$ beyond
$s_i$. Take all subsequential limits \eqref{eq:physical} with
$t_i/s_i\to\infty$, allowing rotations. Lemma~\ref{lem:views} applies at all these
heights. The family of limits is closed under locally uniform
convergence for $0<v<\infty$ by diagonal selection. It is also
closed under the change of base height
\begin{equation}\label{eq:change-base}
               C(v)\longmapsto C(hv)/\diam C(h),\qquad h>0 ,
\end{equation}
since one can start instead at $ht_i$. In particular a limit of
such changes, even from different families and with arbitrary positive
base heights, is again obtained from original heights by diagonal
extraction. Compactness follows from
nesting and $C(v')\subset (v'/v)C(v)$ for $v'\ge v$. Each family
has a single dimension $\dim C(v)=\dim E$ at all positive heights.

\begin{lemma}\label{lem:least}
Let $k$ be the smallest dimension among these limits, so
$1\le k<d$. Every limit of dimension $k$ satisfies
\begin{equation}\label{eq:least}
    C(v)=\tfrac12 v^{1/(k+1)}\bb_E,\qquad
         |B(v)|/|B(1)|=v^{k/(k+1)}\qquad(v>0),
\end{equation}
where $\bb_E$ denotes the closed unit ball of $E$.
\end{lemma}

\begin{proof}
In every such limit, $C(v)$ contains a translate of a ball in
$E$ of radius $c\diam C(v)$, with $c>0$ uniform over the limits
and over $v$. Otherwise change the base height to $v$ and take a
limit of dimension below $k$. We may identify all the long spaces
with $\R^k$ by rotations. The same observation gives a uniform
lower bound on $l_{k,i}(t_i v)/l_{1,i}(t_i v)$ in the limit at
each fixed $v$, by the John inclusions.

\smallskip\noindent\emph{Filling the long space.}
The domain $\mathcal O$ of Proposition~\ref{pr:project} is unbounded.
On a bounded domain an affine upper support of the concave root
would bound $w$, contrary to \eqref{eq:fiberpush}. Thus
$\diam C(h)\to\infty$ as $h\to\infty$.
Let $P$ be the recession cone of $\overline{\mathcal O}$.
Every limit of $z_j/r_j$ with $z_j\in\overline{\mathcal O}$ and
$r_j\to\infty$ belongs to $P$, by joining $z_j$ to any fixed point
of the closure. Applied to $C(h)/\diam C(h)$, the ball observation
shows that $|P\cap\bb_E|$ has a uniform positive lower bound.

Suppose that one domain is proper. Among dimension $k$ families take
a sequence for which $|P\cap\bb_E|$ tends to its infimum, strictly
less than $|\bb_E|$. Extract a limiting cone $P_*$ by Hausdorff
convergence on the unit ball. In family $m$ take $h_m$ so large
that for $1/m\le v\le m$ all points of
\[
                       C_m(h_m v)/\diam C_m(h_m)
\]
are within $1/m$ of $P_m$. This is possible by the recession
observation, since for fixed $m$ the points stay in $m\bb_E$.
By \eqref{eq:change-base} a subsequential limit is again a family
of dimension $k$. Its domain closure is contained in $P_*$. The
closure contains its own recession cone since it contains zero.
By minimality and continuity of volume under Hausdorff convergence,
this last cone has the same volume in $\bb_E$ as $P_*$. The cones have interior, so inclusion gives equality.
The domain closure itself is therefore a proper cone, contradicting
Lemma~\ref{lem:reflection}.

\smallskip\noindent\emph{Returning to the exact equation.}
We have $\mathcal O=E$, so $w$ is constant. Write
$b(v)=\diam C(v)$. Thus $|B(v)|\asymp b(v)^k$ by
\eqref{eq:fiberpush} and the uniform relative ball.
If $k\ge2$, the bound on the second axis gives a uniform upper
bound for $I(D_{t_i v})$ in the limit, by integration of
$C|P_{\R^2}\theta|^{-1}$ in principal coordinates. Hence
\eqref{eq:global-volume} at $t_i v$ and $t_i$ gives
\[
                 b(v)^k\asymp |B(v)|\asymp v/b(v).
\]
These comparisons hold for every $v>0$ with constants independent
of $v$. In particular $W=G^*$ has growth $O(|x|^{1+1/k})$ at
infinity, by maximizing $|x|b(v)-v$. Equation~\eqref{eq:weighted}
is now the exact equation in dimension $k$. By
Corollary~\ref{cor:preliminary}, $W$ is radial with this power.
If $k=1$, the second derivative measure of $W$ is constant by
\eqref{eq:weighted}, so $W$ is a centered quadratic. Conjugating
and using $b(1)=1$ proves \eqref{eq:least}.
\end{proof}

\subsection{Fixing the number of long axes}\label{sec:fixing}
We now use the limits just found to control all sufficiently
large heights of a single solution. The point is that once the
next axis is short enough, it becomes shorter in relative terms.

\begin{proposition}\label{pr:split}
If $\epsilon$ is sufficiently small depending only on $d$ and
\eqref{eq:loss} holds, there is an integer $1\le k<d$ such that
for all large $t$, with $E_t$ the first $k$ principal directions,
\begin{equation}\label{eq:split}
 l_k(t)\ge c a(t),\qquad
 \rho(t):=l_{k+1}(t)/l_1(t)\le C t^{-\nu},\qquad
 P_{E_t}K_t\supset c a(t)\bb_{E_t}
\end{equation}
for some $c,C,\nu>0$. The planes $E_t$ converge to a fixed
$k$-plane $E$.
\end{proposition}

\begin{proof}
If this failed, take a sequence of failures with errors tending
to zero, and choose $s_i$ and $k$ as in Lemma~\ref{lem:least}.
Fix $H>1$ and put $q=H^{1/(k+1)}$. There exist $i_0$, $T>1$ and $\eta>0$ such that whenever
$i\ge i_0$, $t\ge T s_i$ and $\rho(t)\le\eta$ on the $i$th
solution, we have
\begin{equation}\label{eq:propagate-axis}
 \frac{a(Ht)}{a(t)}\ge q/2,\qquad
 \frac{V(Ht)}{V(t)}\le C_d q^k .
\end{equation}
Also the first and last inequalities of \eqref{eq:split}
hold at both heights with a fixed dimensional $c>0$.
Indeed failure along $i\to\infty$, $t/s_i\to\infty$,
$l_{k+1}/l_1\to0$ would give a limit of dimension at most $k$,
hence exactly $k$. Now use \eqref{eq:least} at $1,H$, and
$V\asymp |K_t|$. The long planes converge to the limiting span,
so convergence of support functions gives the centered projection
bound. The thresholds may depend on $H$, the comparison constants
do not.

Nesting gives $l_j(Ht)\ge c(d) l_j(t)$ for every $j$. Indeed the
width in a unit direction $e$ is between $2|L_t e|$ and
$2d|L_t e|$, so this follows by the min--max principle. The first
$k$ lengths increase by at least a factor $c(d) q$ each. Dividing
the product bound in \eqref{eq:propagate-axis} by the bounds on
all axes except the next one gives
\[
            l_{k+1}(Ht)\le C'_d l_{k+1}(t),\qquad
            \rho(Ht)\le C''_d q^{-1}\rho(t).
\]
Choose $H$ once so that the last factor is below $1/2$.
Along a sequence realizing the minimum dimension we have
$t_i/s_i\to\infty$ and $\rho(t_i)\to0$. Fix one index $i\ge i_0$
at which both thresholds hold. Replacing $t_i$ by $Ht_i$ preserves
both inequalities since the ratio contracts. Iterating on this
one solution gives \eqref{eq:split} at heights $t,Ht,H^2t,\ldots$.

For $t\le s\le Ht$ use $K_t\subset K_s\subset H K_t$.
The length comparisons persist up to constants depending on $H$.
For a unit normal to $E_t$ the width on $K_s$ is at most
$2d H l_{k+1}(t)$ and at least $2l_k(s)$ times the length of its
projection onto $E_s$. Hence
\begin{equation}\label{eq:rotate}
                 \|P_{E_s}-P_{E_t}\|\le C_H\rho(t).
\end{equation}
The centered projection bound follows by perturbing directions
in the support function of $K_t$. This proves \eqref{eq:split}
between steps, with a power by the geometric decay, and summation
gives convergence of the planes. This contradicts the choice of
a sequence of failures.
\end{proof}

\subsection{Growth in the short directions}\label{sec:short-plane}
Let $E$ be the limiting plane in Proposition~\ref{pr:split},
$F=E^\perp$ and $n=d-k$. We use the section by this \emph{fixed}
plane, so that successive comparisons can be multiplied.
Write
\[
               S(t)=|K_t\cap F|_n .
\]

\begin{lemma}\label{lem:short-plane}
As $t\to\infty$,
\[
      S(t)\asymp_U V(t)/a(t)^k,\qquad
      \frac{S(2t)}{S(t)}\longrightarrow1 .
\]
For $k\ge2$, the sets $P_F K_t$ are uniformly bounded.
\end{lemma}

\begin{proof}
At height $t$ use the John coordinates of \eqref{eq:john} and
write $N=L_t^{-1}F$. The plane $F$ is the graph of a map
$T:E_t^\perp\to E_t$ of norm at most one for all large $t$. The
graph map for $N$ has norm at most $l_{k+1}/l_k=O_U(\rho)$, with
$\rho=\rho(t)$ as in \eqref{eq:split}. The projection of $B_1$
onto $E_t$ contains a fixed ball about zero by \eqref{eq:split},
hence so does its projection onto $N^\perp$. Therefore $B_1$
contains a fixed ambient ball centered at some $z_0\in N$.
Indeed join the inscribed unit ball to a point projecting a fixed
distance in the direction opposite to its projected center.
Thus $N\cap B_1$ is bounded and contains a relative ball of fixed
radius. In the two graph parametrizations $L_t:N\to F$ acts on
the base by $L_t|_{E_t^\perp}$. The volume of the slice is
therefore comparable to $\prod_{j>k}l_j$, and its diameter in
physical coordinates to $l_{k+1}$. This proves the first assertion.

Write $\Psi_t(y)=U^*(L_t y)/t$. For any fixed $c_0>0$,
\begin{equation}\label{eq:grad-volume}
 |\{y\in B_2:|P_N\nabla\Psi_t(y)|>c_0\}|=o(1).
\end{equation}
Indeed discard gradients of length above $M$ at a cost $O(1/M)$ by
\eqref{eq:height-chord}. The remaining ranks in this set have
directions separated from the sphere of $E_t$, for fixed $M$.
By \eqref{eq:polar}, \eqref{eq:global-volume} and the angular
concentration in Lemma~\ref{lem:long}, their mass tends to zero.
Then let $M\to\infty$.

For $k\ge2$ the left side of \eqref{eq:grad-volume} is in fact
$O_{U,c_0}(\rho^{1/4})$. Take $M=\rho^{-1/4}$. We have
$|P_N D_t\theta|\lesssim_U\rho$. Thus the directions with
$|P_N D_t\theta|/|D_t\theta|>c_0/M$ satisfy
$|P_{E_t}\theta|\le C\rho^{3/4}$. Integrating
$|D_t\theta|^{-1}\le C/|P_{E_t}\theta|$ there costs at most
$C\rho^{3(k-1)/4}$, to be multiplied by the radial length $M$.
This gives the stated estimate.

Take a small $h>0$, fixed if $k=1$ and equal to
$\rho^{1/(8d)}$ otherwise. If $z\in N\cap B_2$ and
$z+h\bb\subset B_2$, then $z\in B_1$ for large $t$.
Otherwise on $z+c h B$, for small dimensional $c$,
$\Psi_t\ge3/4$ and $|\nabla\Psi_t|\le C/h$ almost everywhere by
secants. Hence
\[
     \nabla\Psi_t(y)\cdot z
           \ge\Psi_t(y)-|\nabla\Psi_t(y)||y-z|\ge1/2
\]
there. Since $|z|\le4d$, this contradicts \eqref{eq:grad-volume}
with $c_0=1/(9d)$, using the quantitative estimate when $k\ge2$.

Contract $N\cap B_2$ towards $z_0$ by a factor $1-C h$.
The ambient ball at $z_0$ puts the contracted slice in $B_1$ by
the preceding paragraph. Transforming back gives the same
inclusion on $F$, and proves the ratio assertion, sending $h$
to zero if $k=1$. For $k\ge2$ the errors are summable on dyadic
heights by \eqref{eq:split}. Thus $\diam(K_t\cap F)$ stays bounded,
so $l_{k+1}(t)$ does also.

Finally \eqref{eq:global-volume} and boundedness of $I$ for
$k\ge2$ give $a(t)\asymp_U t^{1/(k+1)}$, since $S(t)$ is bounded
above and away from zero. Summing \eqref{eq:rotate} on doublings
starting at $t$ now gives $\|P_{E_t}-P_E\|\lesssim_U 1/a(t)$.
The John inclusions and $0\in K_t$ bound $P_F K_t$ as asserted.
\end{proof}

\begin{proof}[Growth assertion of Theorem~\ref{th:liouville}]
For $k=1$, Lemma~\ref{lem:short-plane} gives $S(t)=t^{o(1)}$
by dyadic iteration. Moreover $l_d(t)$ stays bounded below by
nesting and $a(t)=O_U(t)$ by convexity. Integrating first in
$\theta_1$ and using
\[
 |D_t\theta|\ge\max\{|\theta_1|,l_d(t)/l_1(t)\}
\]
gives $1\le I(D_t)\lesssim_U\log(2+t)$. Hence
\eqref{eq:global-volume} yields $a(t)=t^{1/2+o(1)}$.
Together with the case $k\ge2$ we have proved
\begin{equation}\label{eq:diam-infty}
 a(t)=t^{1/(k+1)+o(1)},\qquad
 a(t)\asymp_U t^{1/(k+1)}\quad\text{if }k\ge2 .
\end{equation}
Now
\[
       M_U(R)=\sup_{t>0}\{R\max_{y\in K_t}|y|-t\}.
\]
The inner maximum lies between $a(t)/2$ and $a(t)$. Maximizing
$C R t^b-t$ for $0<b<1$ gives a positive multiple of
$R^{1/(1-b)}$. Use $b=1/(k+1)$ for $k\ge2$ and let $b$ approach
$1/2$ from both sides for $k=1$. This proves \eqref{eq:gap}.
Proposition~\ref{pr:split} identifies $E$ uniquely as the limit of the
$k$ longest principal axes of $K_t$. Moreover, when $k\ge2$,
Lemma~\ref{lem:short-plane} shows that $J=\overline{P_F\dom U^*}$ is a
compact convex body in $F=E^\perp$ (with interior in $F$ since $K_1$
has interior in $\R^d$); combined with this uniform $F$-bound,
$P_{E_t}K_t\supset c a(t)\bb_{E_t}$, $a(t)\to\infty$ and $E_t\to E$
put $E$ in the recession cone of $C=\overline{\dom U^*}=\overline{\partial U(\R^d)}$.
Translation invariance along $E$ makes $P_F C=C\cap F$ closed, so
$P_F C=J$ and $\overline{\partial U(\R^d)}=E+J$ even for
$0\le\epsilon\le\epsilon_d$.
The alternatives are disjoint, and multiplication by $D^{1/d}$
does not change the exponents.
\end{proof}

\subsection{The limiting profile}\label{sec:profiles}
Assume first the exact equation, and take the nonradial case.
Apply Lemma~\ref{lem:least} to a constant sequence of this
solution. By \eqref{eq:split} every limit at infinity has the
same dimension $k$ and space $E$. Indeed any given sequence of
heights tending to infinity may be thinned out so that $t_i/s_i\to
\infty$. Thus for every $v>0$,
\[
            K_{tv}/a(t)\longrightarrow\tfrac12 v^{1/(k+1)}\bb_E .
\]
By conjugacy, $U((t/a(t))x)/t$ tends locally uniformly to
\[
        \sup_{v>0}\{\tfrac12 v^{1/(k+1)}|P_E x|-v\}.
\]
Indeed the support function divided by height is nonincreasing.
One sufficiently large fixed $v$ therefore excludes the upper
tail uniformly on compact sets of $x$, and the support at any
small fixed $v$ controls all smaller heights. The last expression is a positive
multiple of $|P_E x|^{1+1/k}$. The continuous function $t/a(t)$
tends to infinity, hence takes every sufficiently large value.
Dividing by the maximum on the unit sphere proves
\eqref{eq:profile}. For the radial case the formula is immediate.

For $k\ge2$ we can see what happens in the remaining directions
as well. The volume of the cross-section determines the coefficient of the
leading term. Write $\mathcal U_k=\dd r\dd\sigma_{k-1}$ in $E$.

\begin{corollary}[Two scales at infinity]\label{cor:cylinder}
For the exact equation $\MA_U=D\mathcal U$ in
Theorem~\ref{th:liouville}, suppose $2\le k<d$ and let $F=E^\perp$.
There is a convex body $J$ in $F$ such that
$\overline{\dom U^*}=E+J$. Set
$m_{d,k}=\int_{\sph}|P_E\theta|^{-1}\ds(\theta)$.
For $x\in E$, $z\in F$, locally uniformly,
\begin{equation}\label{eq:two-scale}
 \frac{U(t^{k/(k+1)}x+t z)}t
  \longrightarrow
    \left(\frac{D\,m_{d,k}}{\omega_k |J|_{d-k}}\right)^{1/k}
    \frac{|x|^{1+1/k}}{1+1/k}+h_J(z).
\end{equation}
\end{corollary}

\begin{proof}
By the proof of the growth assertion of Theorem~\ref{th:liouville},
$J=\overline{P_F\dom U^*}$ is a compact convex body in $F$ and
$\overline{\dom U^*}=E+J$.

Write $H_t$ for the left side of \eqref{eq:two-scale}. These
functions are nonnegative, and
$H_t(x,z)\le H_t(x,0)+h_J(z)$ by the slope bound.
By Theorem~\ref{th:liouville}(2), $M_U(t^{k/(k+1)})\asymp_U t$.
Thus convexity and \eqref{eq:profile} give, along a subsequence of any $t_i\to\infty$,
a locally uniform limit $H$ with $H(x,0)=c|x|^{1+1/k}$, $c>0$.
Conjugacy gives $H(0,z)=h_J(z)$. For any continuous compactly supported test $f$,
\[
 \int f\dd\MA_{H_t}
  =D\int_{\sph}\!\int_0^\infty
       f(rP_E\theta,t^{-1/(k+1)}rP_F\theta)\dd r\ds(\theta).
\]
The radial integral is dominated by $C_f/|P_E\theta|$, integrable
precisely for $k>1$. Thus $\MA_H=D m_{d,k}\mathcal U_k\otimes\delta_0$.

We justify that $H$ splits as a sum. The projections of
$\partial H(\R^d)$ onto $E$ and $F$ contain $E$ and $J$,
respectively. Indeed every supporting slope of either restriction
extends to a supporting slope of $H$ at the same point, by the
subgradient rule for finite convex functions \cite[Theorem~23.9]{rock}.
All $F$-components belong to $J$ by the upper bound on $H(x,z)$.
Hence $\overline{\dom H^*}=E+J$, using the recession argument
again. Since $\MA_H$ is carried by $E$, inverse gradients
$\nabla H^*$ lie in $E$ almost everywhere in this cylinder.
Consequently $H^*$ is constant along each open fiber. Taking its
conjugate over the interior, which suffices by convexity, gives
$H(x,z)=H(x,0)+h_J(z)$. Its measure on $E$ is therefore
$|J|_{d-k}$ times the $k$-dimensional measure of $H(\cdot,0)$.
This determines $c$ as in \eqref{eq:two-scale} for every limit.
\end{proof}

\subsection{Realizing all the exponents}\label{sec:realize}
The existence of many entire solutions already follows from
Jian and Wang \cite[Theorem~1.1(i)]{JW}. Their condition on
ellipsoids centered at zero follows here from homogeneity, even
though doubling on translated ellipsoids fails. For earlier existence
results see also Chou and Wang \cite{CW}. In our exhaustion
the order between two blocks of variables identifies the
growth of the resulting solution.

\begin{proposition}\label{pr:fast}
For every $1\le k<d$ there is a solution of the exact equation
with $D=1$ for which the space in \eqref{eq:profile} is
$\R^k\times\{0\}$. For $k\ge2$ it satisfies, for
$(x,z)\in\R^k\times\R^{d-k}$,
\begin{equation}\label{eq:fast}
             1+U(x,z)\asymp 1+|x|^{1+1/k}+|z| .
\end{equation}
\end{proposition}

\begin{proof}
Take the ellipsoid of radii $R,L$ on the two blocks, $R\le L$.
Solve the Alexandrov Dirichlet problem with measure $\mathcal U$
and zero boundary values \cite[Theorem~2.9 of v1]{dephilippisfigalli}.
By uniqueness the solution is invariant under
$O(k)\times O(d-k)$. Subtract the minimum at zero and call the
result $u$, with boundary value $H$. For unit vectors $e,f$ in
the respective blocks,
\begin{equation}\label{eq:axial-order}
                 u(r e,0)\ge u(0,r f)\qquad(0\le r\le R).
\end{equation}
Indeed on the sector $x\cdot e\ge |z\cdot f|$, exchanging these
coordinates maps the sector into the ellipsoid. The exchanged
function agrees with $u$ on the two plane faces by symmetry and
is at most $u$ on the curved face. The measures agree, so apply
comparison.

For $S_h=\{u\le h\}$ we have
\begin{equation}\label{eq:fast-box}
    |S_h|\mathcal U(S_h)\asymp h^d,\qquad
            S_{h/2}\subset(1-c) S_h\qquad(0<h\le H)
\end{equation}
with fixed $c>0$. For $h<H$ all slopes in $(h/2)S_h^\circ$ are
attained in the interior by tilting at zero. Conversely the slopes
on $\tfrac12 S_h$ lie in $2h S_h^\circ$ by secants. Use central
symmetry, the John inclusions and
$\mathcal U(\tfrac12 S_h)=\mathcal U(S_h)/2$ for the first claim.
For the second, normalize $S_h$ by its centered John ellipsoid,
divide heights by $h$ and subtract one. The total interior mass
is bounded by the first claim. At any point of depth at least
$1/2$ the polar argument in Lemma~\ref{lem:exposed} gives a fixed
distance from the boundary. Since the normalized body lies in
$d\bb$, this gives the asserted contraction. As $h\uparrow H$ the
inner sections exhaust the open ellipsoid, by convexity from zero.
Both estimates extend to the closed outer level by limits, with
no boundary subgradient measure used.

For $R$ large, $H>1$ uniformly in $L\ge R$. For fixed such $R$,
$H\to\infty$ as $L\to\infty$ by \eqref{eq:fast-box}. Iterating
the contraction shows that the first axial radius of $S_1$ tends
to zero. The second must tend to infinity by the volume estimate
at height one. The ratio of the second to the first is continuous
in $L$. Indeed sandwich nearby ellipsoids between dilates by
$1\pm\eta$. The unshifted solutions are ordered by comparison,
and the zero-boundary solution $v$ on the original domain becomes
$b^\kappa v(\cdot/b)$ on a dilate by $b$. This gives local uniform convergence, including convergence
of minima. The axial crossings of height one are strict by convexity
from zero. The ratio is one at $L=R$, so choose $L$ to make it two.

The axial radii of $S_1$ are now bounded above and below independently
of $R$ by symmetry and \eqref{eq:fast-box}. Iterating the contraction
backwards gives balls of radii at least $c_1(1-c)^{-j}$ in $S_{2^j}$
for $2^j\le H$. Since $H\to\infty$ as $R\to\infty$, local compactness
and weak continuity give an entire limit $U$. It retains the axial
ratio two at height one, so is nonradial. By the block symmetries,
the proper nonzero space in \eqref{eq:profile} must be one of the
blocks. Inequality~\eqref{eq:axial-order} selects the first.
When $k\ge2$, $J$ in Corollary~\ref{cor:cylinder} is a centered
ball. Apply \eqref{eq:two-scale} on the compact set
$|x|^{1+1/k}+|z|=1$ to obtain \eqref{eq:fast}.
\end{proof}

This completes the proof of Theorem~\ref{th:liouville}.

\contentsgroup{II. The median and its ranks}
\section{The range of the distribution function}\label{sec:range}

We start with an example in which an entire radius is missing
from the image of $F$. We then show that the geometry in
Figure~\ref{fig:slit} is forced whenever the median belongs
to the boundary.

\subsection{A missing radius in dimension four}\label{sec:ray}
For the contours to be dilates about the median, try a homogeneous
inverse potential $H$ of degree $d+1$. In the change of variables
from observations to ranks, $\det D^2H$ and $|\nabla H|^{d-1}$
then have the same degree. Their quotient must stay bounded above
and below even near the edge of the half-space. In dimension four
the choice $H(z,b)=(|z|^2+b^2)^3/b$ works.

\begin{proposition}\label{pr:ray}
Let $d\ge4$, $l=d-1$, $\alpha=2l-d-1=d-3$, and
\begin{equation}\label{eq:ray}
       A=|z|^2+b^2,\qquad H=A^l b^{-\alpha},\qquad L=H/b
                  \quad (z\in\R^l,\ b>0).
\end{equation}
On $X=\{b>0:|\nabla H|<1\}$ the density
\begin{equation}\label{eq:rayp}
        p=c_d|\nabla H|^{1-d}\det D^2H
\end{equation}
defines a probability on the bounded, strictly convex domain $X$.
It is smooth and bounded above and away from zero there. The median
is $0$ and $F(X)=B\setminus N$, where $N=\{(0,t):t\le0\}$.
\end{proposition}

\begin{proof}
\emph{Density.}
Write $y=(z,b)$. For a line increment $\dot y$ write $s=y\cdot\dot y/A$ and $v=\dot b/b$.
Then
\begin{equation}\label{eq:HessianH}
 \frac{\ddot H}{H}
 =2l\left(\frac{|\dot y|^2}{A}-s^2\right)
   +2l(2l-1)s^2-4l\alpha sv+\alpha(\alpha+1)v^2
 \asymp \frac{|\dot y|^2}{A}+v^2 .
\end{equation}
The last quadratic form in $s,v$ is positive definite, with determinant
$2l\alpha(2l-1-\alpha)$. To compute the density exactly set $u=b^2/A$.
In the plane of $y$ and the vertical axis, use $y/\sqrt A$ followed
by the normalized orthogonal component of the vertical unit vector.
The block of $A D^2H/H$ in this basis is
\[
 \begin{pmatrix}
 d(d+1)&-d\alpha w\\
 -d\alpha w&2l+\alpha(\alpha+1)w^2
 \end{pmatrix},\qquad w=\sqrt{(1-u)/u}.
\]
Its determinant is $2ld(\alpha/u+4)$, and the remaining eigenvalues
are $2l$. Hence, also on the axis by continuity,
\begin{equation}\label{eq:detH}
 \frac{\det D^2H}{L^{d-1}}=d(2l)^{d-1}(\alpha+4u),\qquad
 \frac{|\nabla H|^2}{L^2}=\alpha^2+4l(l-\alpha)u .
\end{equation}
The second identity follows by differentiating once. Both ratios
lie between positive constants.

\emph{The shape of the support.}
Convexity of the gradient sublevel set $X$ needs a separate check. For $s=z/b$ write
$|\nabla H|^{1/d}=bG(s)$. By \eqref{eq:detH}, $G$ is the
$\ell^{2d}$ norm of the pair
\[
 \alpha^{1/d}(1+|s|^2)^{l/d},\qquad
 [4l(l-\alpha)]^{1/(2d)}(1+|s|^2)^{(2l-1)/(2d)}.
\]
Both entries are positive strictly convex functions, since both powers
exceed $1/2$. The norm is convex and increasing in each positive entry.
Thus $G$ is strictly convex. Its perspective $bG(z/b)$ is convex, strictly
so between points with unequal ratios $z/b$ by the weighted convexity
inequality. It dominates $c|y|$ and diverges at each nonzero point of
$b=0$ approached from above. Along any ray in the half-space it grows
linearly from zero. This proves boundedness and strict convexity of $X$,
including chords from the origin.

\emph{The image and the missing radius.}
Extend $H$ by zero at the origin and by $+\infty$ elsewhere outside the
half-space. This extension is closed and convex. By homogeneity
$\partial H(0)=N$. For every $x\notin N$ the minimum of
$H(y)-x\cdot y$ is negative, by testing a short ray. It is attained since
$H\ge |y|^{d+1}$, and the minimizer is interior and unique. For $x\in N$
the unique minimizer is zero. It follows that $\varphi=H^*$ is differentiable
everywhere, and $\nabla H$ maps $X$ diffeomorphically onto $B\setminus N$
with inverse $\nabla\varphi$ there. The latter map sends $B\cap N$ to zero.
The omitted radius has $U_d$-measure zero. Change of variables gives
\eqref{eq:rayp}, total mass one, and the required pushforward.
On $X$ the supremum defining the conjugate from $B$ is attained at
$\nabla H(y)$, so that $\psi=H$ there.
\end{proof}

In dimension four we have the particularly simple formula
\begin{equation}\label{eq:four}
       p(z,b)=\frac{432}{\pi^2}\frac{1+4u}{(1+24u)^{3/2}},\qquad
       u=\frac{b^2}{|z|^2+b^2}.
\end{equation}
The quotient decreases from $1$ to $1/25$ on $[0,1]$. Thus the ratio
of essential upper and lower bounds is exactly $25$. The density is
constant on rays from zero with different limits on different rays.
Since $\nabla H^*$ is homogeneous of degree $1/d$, for $0<a<1$
\begin{equation}\label{eq:touch}
           C_a=a^{1/d}\overline X,\qquad Q(a\sph)=a^{1/d}\partial X.
\end{equation}
Indeed off $N$ the rank sphere corresponds to $|\nabla H|=a$, and
the origin completes each boundary. In particular any two different
contours meet at precisely the median, as in Figure~\ref{fig:slit}.
The conditional law on $C_a$, dilated by $a^{-1/d}$, is exactly $P$.
For the middle panel of Figure~\ref{fig:slit}, set
$b/|y|=\cos^2 t$ in the level equation $|\nabla H|=1$. The boundary
in a meridian plane has coordinates
\[
  (z_1,b)=\frac{(\cos t\sin t\sqrt{1+\cos^2 t},\,\cos^3 t)}
                     {(1+24\cos^4 t)^{1/8}},
                 \qquad -\pi/2\le t\le\pi/2 .
\]
The continuous maps on their open domains are fixed by their values
almost everywhere, since both measures charge every nonempty open
set there. Thus no continuous representative can fill the slit.

\subsection{Which ranks are missing?}
Removing zero from the rank ball leaves almost the entire blue
radius in Figure~\ref{fig:slit}. No point of that radius can be the
rank of an observation in $X$. Table~\ref{tab:range} compares two range statements for an open convex support $X$.
Both sources require \eqref{eq:uniform}, up to the representative
of the density. In the second row $X=\inter\supp P$.

\begin{table}[htbp]
\caption{The two range statements and the example in dimension four.}\label{tab:range}
\centering
\small
\renewcommand{\arraystretch}{1.16}
\begin{tabular*}{\linewidth}{@{}l@{\extracolsep{\fill}}ll@{}}
\hline
Source & Stated range & Section~\ref{sec:ray}\\
\hline
\cite[Thm.~2.5]{dbgh}, preprint v1
   & $Q(B\setminus\{0\})=X\setminus K_0$ & $m\in Q(B\setminus\{0\})\setminus X$\\
\cite[Assumption A, Thm.~2.1(3)]{dbgs}
   & $F(X)=B$ & $F(X)=B\setminus N_m$\\
\hline
\end{tabular*}
\end{table}
The first row refers specifically to (2.8) and Theorem~2.5(i)--(ii)
in version 1 of the preprint of del Barrio, Gonz\'alez-Sanz and
Hallin (see also Theorem~2.1 in the published version of \cite{dbgh},
which likewise states a homeomorphism between $B\setminus\{0\}$ and
$X\setminus K_0$). Lemma~2.4 in v1 is Lemma~2.3 in the journal.
The asserted correspondence is a homeomorphism, with $K_0$ compact, convex
and null, and a diffeomorphism under additional local H\"older
regularity. The example is smooth in $X$. No choice of $K_0$
can account for an entire radius sent to $m\notin X$. Continuity
also fixes the values along this null radius, as noted at the end
of Section~\ref{sec:ray}.
Parts (1) and (2) of the theorem of del Barrio and Gonz\'alez-Sanz
use the actual image away from zero and are consistent with the
example. The counterexample is independent of the proof issue
discussed in Remark~\ref{rem:extension}.

\subsection{Contact sets across the rank sphere}
For regular data see Caffarelli
\cite{caffsplit,caffbdry,caffbdrytwo} and Chen, Liu and Wang \cite{CLW}.
In \cite[Appendix~A]{corderofigalli}, interior points reach the boundary
under density bounds on compact subsets of the open domains.
Here \eqref{eq:uniform} holds up to the boundary and the rank density is singular at zero.
For locally doubling measures see \cite{figallijhaveri}.

A contact set of the quantile potential can continue past the unit sphere.
Keeping this continuation will distinguish a boundary median from an
interior one. We will apply the one-sided localization
lemma from Section~\ref{sec:scale} to the extended potential.

Return to the original $\varphi,\psi$ and assume \eqref{eq:uniform} on
the open convex support $X$. The extension to use is
$g(x)=\sup_{y\in\overline X}\{x\cdot y-\psi(y)\}$.
It agrees with $\varphi$ on $B$ by Lemma~\ref{lem:regions} and the
inclusion of its slopes in $\overline X$. For $y\in\overline X$ let
\begin{equation}\label{eq:sum}
 C(y)=\{x:g(x)+\psi(y)=x\cdot y\}
       =\partial\psi(y)+N_y .
\end{equation}
Indeed $g^*=\psi+I_{\overline X}$ with $I_{\overline X}$ the convex
indicator, and the sum rule applies since $\psi$ is finite and continuous
\cite[Theorem~23.8]{rock}. All slopes of $g$ lie in $\overline X$.
At $P$-almost every $y$ the set $C(y)$ is the singleton $\{F(y)\}$, since
$y\in X$ and $\psi$ is differentiable there almost surely. Consequently
\begin{equation}\label{eq:unmodified}
         P(\partial g(A))=U_d(A\cap B).
\end{equation}
On compact subsets of $\inter\dom g$ away from zero, slopes are bounded,
so \eqref{eq:uniform} gives a finite upper density bound on $\MA_g$.
On compact subsets of $B$ it gives a positive lower bound as well.

We will use one geometric observation. A unit vector $e\in\partial\psi(y)$
is impossible if $y\in X$, or if $y\in\overline X$ and $e$ is a
recession direction of $\overline X$, that is,
$\overline X+[0,\infty)e\subset\overline X$. Indeed consider the part
in $X$ of the $\eta$-neighbourhood of $y+[a,2a]e$, for fixed $a>0$
small in the interior case. Its volume is at least $c_a\eta^{d-1}$.
In the recession case first take a ball of radius $c\eta$ inside
$X\cap(y+\eta B)$ by contracting a fixed interior ball towards $y$,
then translate it along the interval. At almost every such point $z$,
monotonicity with $x=F(z)$ gives
\[
   0\le (x-e)\cdot(z-y)
      \le -a(1-x\cdot e)+\eta|x-e|,\qquad
   |x-e|^2\le2(1-x\cdot e).
\]
This confines the ranks to a cap $1-x\cdot e\le C_a\eta^2$, whose
$U_d$-mass is $O_a(\eta^{d+1})$. The lower bound in \eqref{eq:uniform}
contradicts $F_\#P=U_d$. This is the cap argument of
\cite{figalli,dbgh} with a tube inside the support.

\begin{lemma}\label{lem:contact}
If $C(y)$ meets $B$ and has more than one point, then $y=m$ and
$C(y)=N_m$.
\end{lemma}

\begin{proof}
Every exposed point of the sum in \eqref{eq:sum} belongs to
$\partial\psi(y)\subset\bb$. In fact the linear functional exposing it
must be strictly negative on $N_y\setminus\{0\}$.
Apply Lemma~\ref{lem:exposed} to $g+\psi(y)-x\cdot y$ with $U=B$.
The only possible exposed points are zero and points $e$ of $\partial B$
on $\partial\dom g$.

In the latter case a supporting plane to $\dom g$ at $e$ must support
$B$ there. Hence $g((1+1/i)e)=+\infty$. Take $y_i\in\overline X$ with
$(1+1/i)e\cdot y_i-\psi(y_i)\ge i$. Then $|y_i|\to\infty$ and
$y_i/|y_i|\to e$. Indeed for any $r<1$ we have
$\psi(y_i)\ge r|y_i|-\max_{r\bb}\varphi$. Divide by $|y_i|$ and let
$r\uparrow1$. Segments from each point of $\overline X$ to $y_i$
show that $e$ is a recession direction. The cap argument excludes it.

To conclude for a possibly unbounded $C(y)$, take all vectors strictly
negative on the nonzero normals at $y$. This open cone is nonempty
by an interior ball in $X$, and is all of $\R^d$ if $N_y=\{0\}$.
On it the support function of $C(y)$ is that of the compact summand
in \eqref{eq:sum}. A dense set of directions there exposes single points,
by differentiability of the support function almost everywhere. Each such point is zero.
It follows that $0\in C(y)$, hence $y=m$ by uniqueness, and that
the support function vanishes on this cone. By polarity $C(y)\subset N_y$.
The reverse inclusion follows from $0\in\partial\psi(m)$.
\end{proof}

\subsection{The two homeomorphisms}
For $y\in X$, every slope of $\psi$ belongs to $B$ by the cap argument.
Lemma~\ref{lem:contact} then gives a single slope. Thus $F$ is continuous
on $X$ by closedness and local boundedness. If $x\in B$ has any output
$y\in\partial X$, then $x\in C(y)$, which contains a ray by
\eqref{eq:sum}. Hence $y=m$ and $x\in N_m$. Conversely for $x\in B\cap N_m$,
the inequalities $x\cdot y\le x\cdot m$ on $\overline X$ and
$\psi(y)\ge0$, with equality in the latter only at $m$, show that
$\partial\varphi(x)=\{m\}$.

For $x\in B\setminus N_m$, the compact set $\partial\varphi(x)$ lies
in $X$. It misses $m$ since $F(m)=0$ if $m\in X$. In a neighbourhood
of this set $F$ stays in a compact subset of $B\setminus\{0\}$.
There $\MA_\psi$ has both density bounds, by \eqref{eq:uniform} and
$U_d(\partial\psi(A))=P(A)$, the inverse of \eqref{eq:inverse}.
If the set were nontrivial, an exposed point would contradict
Lemma~\ref{lem:exposed} for $\psi(y)-x\cdot y+\varphi(x)$, taking
$U$ to be a small ball about that point. Indeed the zero set of this
function is exactly $\partial\varphi(x)$, by conjugacy at $x\in B$.
Thus $Q$ is single-valued and continuous on $B$. Fenchel duality proves
the two homeomorphism statements in Theorem~\ref{th:range}.
We turn to the dimension bound below.

\begin{remark}[Why the continuation matters]\label{rem:extension}
The proof of Lemma~2.4 in the preprint of \cite{dbgh} adds
$(|x|-1)_+^2/2$ to the extended quantile potential to confine the
contact set to $\bb$. This leaves the values in $\bb$ unchanged.
It changes the Monge--Amp\`ere measure outside, where the added function
has positive definite Hessian. In the bounded example of
Section~\ref{sec:ray}, $g$ is finite everywhere. Before the addition,
$C(0)$ is a ray and $\MA_g$ vanishes outside $\bb$ by
\eqref{eq:unmodified}. Afterwards the contact set ends at the sphere
and the measure charges every exterior open ball. Thus the exterior
measure information for the original extension does not pass to the
modified one.

More precisely, in the normalization on p.~9 of that preprint, a
density $f\circ L^{-1}$ on the normalized section $LS$ has mass
$|\det L|\int_S f$, where the determinant is taken on the linear part.
The factor $|\det L|\asymp |S|^{-1}$ is essential. A bound
$\int_S f\lesssim |S|^{1/d}$ does not give a uniform normalized mass.
Indeed, for $\widetilde w=|\det L|^{2/d}w\circ L^{-1}$,
the subgradient transformation gives
$\MA_{\widetilde w}(LS)=|\det L|\,\MA_w(S)$ even for a general measure. In the example this quantity after the addition
must diverge for the cuts at the new exposed point. The contraction in the
proof of Lemma~\ref{lem:exposed} still gives $|S|^2\lesssim H^d$, and
the polar inclusion gives $\MA_w(S)|S|/H^d\to\infty$. Keeping the ray
in \eqref{eq:sum} avoids creating this extra exposed point.
\end{remark}

\subsection{All contours at once}
For $0<a<1$ set $\Gamma_a=Q(a\sph)$. Although the missing
ranks have probability zero, they meet every rank sphere when
$m\in\partial X$. One coordinate change describes all the contours
considered in \cite[Remark~1.2]{figalli}.

\begin{corollary}[Two families of contours]\label{cor:contours}
Under the hypotheses of Theorem~\ref{th:range}, $C_a$ is a
topological closed ball with boundary $\Gamma_a$ for $0<a<1$.
In the interior case $F$ takes the contours to concentric spheres.
In the boundary case there is a unit vector $e$ and a homeomorphism
\[
       T:X\cup\{m\}\longrightarrow (e+B)\cup\{0\},\qquad T(m)=0,
\]
such that for all $0<a<1$,
\[
          T(C_a)=a(e+\bb),\qquad T(\Gamma_a)=a(e+\sph).
\]
In particular two distinct contours in the boundary case meet exactly
at $m$.
\end{corollary}

\begin{proof}[Proof of Corollary~\ref{cor:contours}]
The interior case follows from the homeomorphism in Theorem~\ref{th:range}.
Suppose $m\in\partial X$. We first construct a continuous surjection
$J:\sph\to\sph$ collapsing $D=N_m\cap\sph$ to one point $-e$ and
giving a homeomorphism on the complements.

Testing the normal inequalities against a closed ball in $X$ puts
$D$ in an open hemisphere. Central projection of the hemisphere onto
the tangent plane at its pole sends $D$ to a compact convex set $A$,
a section of $N_m$. In plane coordinates, fix $b\in A$ and use
$z\longmapsto\dist(z,A)(z-b)$.
On every ray from $b$ the distance is convex and increases strictly
once positive. The image radius then increases continuously from zero
to infinity. The map is proper and one-to-one off $A$, so has continuous
inverse away from zero. Since directions at infinity are preserved in
the limit, the corresponding map of the hemisphere extends by the
identity on the opposite closed hemisphere. A rotation gives $J$.

Define $T(m)=0$ and
\[
              T(Q(r\theta))=r(e+J(\theta))\qquad(0<r<1).
\]
The range formula shows that the only identifications on either side
are the ranks of $m$. For $z\in e+B$ we recover
$r=|z|^2/(2e\cdot z)$ and $J(\theta)=z/r-e$, giving a homeomorphism
away from $m$ and the simultaneous formulas for regions and contours.

If $y_i\in X$ tends to $m$, every cluster point of $F(y_i)$ belongs
to $\partial\psi(m)\subset N_m$ by closedness and Lemma~\ref{lem:contact}.
Thus $T(y_i)\to0$. Conversely if $T(y_i)\to0$, pass to any subsequence
on which $F(y_i)$ converges, say to $x$. The formula for $T$ gives
$x\in N_m\cap\bb$, possibly on the unit sphere. Convexity gives
$0\le\psi(y_i)\le F(y_i)\cdot(y_i-m) \le |F(y_i)-x|\,|y_i-m|$.
Testing on a fixed compact rank ball gives a linear lower bound on
$\psi$ at infinity. Since $|F(y_i)-x|\to0$, this keeps $y_i$ bounded. Thus
$\psi(y_i)\to0$ and every cluster point is its unique zero $m$.
This proves continuity of the inverse at zero.
Away from $m$, the boundaries correspond by the homeomorphism of open
sets. The point $m$ itself belongs to each boundary since $C_a$ lies
in $\overline X$ and contains $m$.
\end{proof}

\subsection{The dimension of the missing ranks}
For the normalized transport potential the contact set in $B$ is exactly
$B\cap N_m$ by Lemma~\ref{lem:contact}. Theorem~\ref{th:dimension} therefore gives
the bound in
Theorem~\ref{th:range}. A centered ball with constant density realizes
$j=0$, Proposition~\ref{pr:ray} realizes $j=1$, and
Appendix~\ref{app:cones} realizes all larger admissible dimensions.
In fact every pointed planar sector occurs when $d\ge6$
(Theorem~\ref{th:cone-shape}).

\begin{corollary}\label{cor:inverse}
Under the hypotheses of Theorem~\ref{th:local}, for $d=2,3$ we have,
after subtraction of the tangent plane,
\[
              |y|\asymp |x|^{1/d}\qquad(y\in\partial u(x),\ x\to0).
\]
In particular $|F(y)|\asymp |y-m|^d$ near $m$ under the assumptions of
Theorem~\ref{th:range} in these dimensions.
\end{corollary}
\begin{proof}
If the lower bound fails, take $r_i\downarrow0$, $\theta_i\to\theta$
on the sphere and slopes in $\partial u(r_i\theta_i)$ of size
$o(r_i^{1/d})$. Pass to a limit as in the proof of Theorem~\ref{th:dimension}.
Zero is a slope of the limit at both $0$ and $\theta$, contradicting
Theorem~\ref{th:dimension}.
The estimate for $F$ follows by inversion, since
$m\in X$ in these dimensions by Theorem~\ref{th:range}.
\end{proof}

\subsection{How flat must the support be?}\label{sec:flat}

A supporting plane at a boundary median must have high order of
contact with the support. This yields a way to test for a full range
using only the support geometry.

\begin{proposition}\label{pr:flat}
In the boundary case of Theorem~\ref{th:range}, write
$E=\operatorname{span}N_m$, $j=\dim E$. For every sufficiently small
$r>0$ there exists $y\in X$ such that
\begin{equation}\label{eq:flat}
       |y-m|=r,\qquad |P_E(y-m)|\le C r^{p_*},
       \qquad p_*=\frac{2(d-j)}{d-2j}.
\end{equation}
The exponent is optimal for every admissible $j\ge1$. In particular
$m\in X$ if at every boundary point $z$ there is a supporting plane
whose distance from $y\in X$ near $z$ is at least $c_z|y-z|^2$
for some $c_z>0$.
\end{proposition}

\begin{proof}
Choose a closed $j$-disk $D$ of positive radius in the relative interior
of $N_m$ inside $B\setminus\{0\}$, with $D+\eta B_E\subset N_m$.
For $x=z+w$, $z\in D$, $w\perp E$, $|w|<s$, write $Y=Q(x)-m$.
Monotonicity gives $x\cdot Y\ge0$ and the normal inequalities give
$\eta |P_E Y|\le s|P_{E^\perp}Y|$.
The rank tube has probability at least $c s^{d-j}$. The part sent
into $|Y|\le r$ has probability at most $C s^j r^d$ by the last
inequality and the upper density bound. Take $r=c_0s^{(d-2j)/d}$
with $c_0$ small. Some output in $X$ has $|Y|>r$. Contract the
segment from that output to $m$ to length $r$. Its interior lies in $X$,
and the projection bound is preserved. Expressing $s$ in terms of $r$
gives \eqref{eq:flat}.

In the examples of Section~\ref{sec:ray} and Appendix~\ref{app:cones}
one has $1>|\nabla H|\gtrsim |y|^{2(d-j)}/b^{d-2j}$, with
$\Psi$ in place of $H$ in the latter case. This yields
$|P_E y|\ge b\gtrsim |y|^{p_*}$ throughout $X$. This proves optimality.
Every supporting plane at $m$ has a unit normal in $E$, so quadratic
separation contradicts \eqref{eq:flat} since $p_*>2$.
\end{proof}

The quadratic condition holds in particular if at each boundary point
a ball containing the support locally is tangent there. It applies to
balls and ellipsoids. In dimension four the necessary order in
\eqref{eq:flat} is cubic.

\section{Rigidity of the rescaled central regions}\label{sec:tangent}

For the uniform ball, rescaling the observations by $a^{-1/d}$
takes the central region of mass $a$ back to the same ball.
The four-dimensional example \eqref{eq:touch} is also unchanged by
this rescaling, yet its median stays on the boundary. What distinguishes
these two examples is the behaviour of the density at the median.

Put $p=0$ outside $X$. We say that $p$ has a relative Lebesgue value
$b$ at $m$ if the average of $|p-b|$ on $X\cap(m+sB)$ tends to zero
as $s\downarrow0$.

\begin{theorem}[The tangent at the median]\label{th:tangent}
Assume \eqref{eq:uniform} on an open convex support. For $b>0$ and an
arbitrary sequence $a_i\downarrow0$ put $s_i=a_i^{1/d}$. The following
conditions are equivalent.
\begin{enumerate}
\item $p(m+s_i\,\cdot)-b\,\mathbf1_{(X-m)/s_i}\to0$ in the local
weak-$*$ topology of $L^\infty$, that is, against all compactly
supported $L^1$ functions.
\item Uniformly on compact sets of rank vectors,
\begin{equation}\label{eq:tangent}
 \frac{Q(a_i x)-m}{s_i}\ \longrightarrow\
 (b\omega_d)^{-1/d}|x|^{1/d-1}x ,
\end{equation}
where the right side is zero at zero.
\end{enumerate}
Either condition implies $m\in X$. If $p$ has relative Lebesgue value
$b$ at $m$, the limit holds as $a\downarrow0$ without passing to a sequence.
Then $(C_a-m)/a^{1/d}$ converges in Hausdorff distance to the closed ball
of radius $(b\omega_d)^{-1/d}$, and the rescaled conditional law on $C_a$
converges to uniform volume on this ball.
\end{theorem}

In particular a positive continuous extension to $\overline X$ gives
$F(X)=B$ without any smoothness assumption on $\partial X$.
Even if the oscillation persists, a small density contrast suffices.
For comparison, the density in \eqref{eq:four} varies by a factor
of $25$ in every neighbourhood of the median.

\begin{theorem}[Small density oscillation]\label{th:contrast}
Assume \eqref{eq:uniform} on an open convex support $X$. Suppose that
for some $b>0$ and some neighbourhood $V$ of $m$,
$1-\delta\le p/b\le1+\delta$ a.e.\ on $X\cap V$.
There are constants $\delta_d>0$ and $C_d<\infty$ such that, if
$0\le\delta\le\delta_d$, then $m\in X$, $F(X)=B$ and
\begin{equation}\label{eq:contrast}
 \limsup_{a\downarrow0}\ \sup_{\theta\in\sph}
    \left|\left(\frac{b\omega_d}{a}\right)^{1/d}
                   (Q(a\theta)-m)-\theta\right|\le C_d\delta .
\end{equation}
\end{theorem}

The size of $V$ and the density outside $V$ do not enter the bound.
Its linear order for a specified $b$ is sharp. A radial law with
density $b(1+\delta)$ near its center gives the left side
$1-(1+\delta)^{-1/d}$. Theorem~\ref{th:tangent} uses a weaker,
averaged notion of convergence, whereas here the oscillation may
persist at every scale.

Both proofs use the same rescaling. By Theorem~\ref{th:local}
every limit has growth at most $C|x|^\kappa$ on the whole space.
This rules out \eqref{eq:gap}. It remains to identify the measure
of the limit under assumptions made in the space of observations.
For pointwise estimates under mean oscillation conditions with a
regular source, see Rakshit \cite[Theorem~1.1]{rakshit}.

\begin{proof}[Proof of Theorem~\ref{th:tangent}]
Write $u_i(x)=\tfrac{\varphi(a_i x)-a_i m\cdot x}{a_i^\kappa}$.
Theorem~\ref{th:local} gives, after passage to a subsequence,
a locally uniform limit $U$ with $0\le U(x)\le C|x|^\kappa$ on $\R^d$.
The measures $\MA_{u_i}$ satisfy the bounds \eqref{eq:measure}
on each fixed compact set for all large $i$, with the same constants,
and converge weakly there against compactly supported continuous tests
to $\MA_U$. For a fixed closed ball $A$, put
$E_i=\partial u_i(A)$ and $E=\partial U(A)$.
There are two separate reasons why we may test on the varying
images. First, all $E_i$ lie in a common ball and their limit
points belong to $E$ by the supporting inequality. Thus
$|E_i\setminus E|\to0$ by outer approximation of $E$.
Second, $|E_i|\to|E|$ by weak convergence, since
$\MA_U(\partial A)=0$. Together these give
$|E_i\mathbin\triangle E|\to0$.

By \eqref{eq:inverse} and $s_i^d=a_i$,
\[
       \int_A\dd r\ds
          =\int_{E_i}p(m+s_i y)\dd y
          =b\,|E_i|+o(1).
\]
For the last equality apply condition (1) first on $E$, use the
uniform bounds to replace $E$ by $E_i$, and note that
$E_i\subset(\overline X-m)/s_i$. Thus $\MA_U=b^{-1}\dd r\ds$.
By \eqref{eq:measure-tangent} we obtain $U=U_{1/b}$ for every limit,
with the convergence of slopes in \eqref{eq:tangent}.
A supporting half-space at $m$ would contain every rescaled image,
which is incompatible with \eqref{eq:tangent}. Therefore $m\in X$.

Conversely suppose (2) holds. It again forces $m\in X$. For any fixed
target ball the inverse images by $\nabla u_i$ lie in a common ball for
large $i$. To see this, compare the radial component of $\nabla u_i$
along each ray with its value at a fixed large radius, using monotonicity
and \eqref{eq:tangent}. For a compactly supported continuous function $f$,
the pushforward relation gives
\[
 \int f(y)p(m+s_i y)\dd y
     =\int_{|x|<1/a_i} f(\nabla u_i(x))\dd r\ds
     \ \longrightarrow\ b\int f(y)\dd y
\]
by polar substitution. Approximation in $L^1$ proves (1).

A relative Lebesgue value implies (1) along every sequence by
the density bounds. Uniform convergence on $\bb$ gives the
Hausdorff claim. The limiting map sends $R\Theta$ to
$(b\omega_d)^{-1/d}R^{1/d}\Theta$, uniform in the indicated ball.
Use Lemma~\ref{lem:regions} for the conditional law.
\end{proof}

\begin{corollary}\label{cor:oscillation}
Under the assumptions of Theorem~\ref{th:range}, if
\[
  \liminf_{s\downarrow0}\ \inf_{b\in\R}
    \frac{\int_{X\cap(m+sB)}|p(y)-b|\dd y}{|X\cap(m+sB)|}=0 ,
\]
then $F(X)=B$.
\end{corollary}
\begin{proof}
Along a realizing sequence $s_i\downarrow0$, the constants may be
restricted to the density bounds and taken to converge to $b>0$.
Write the resulting integrals for $b$ as $\delta_i s_i^d$, $\delta_i\to0$.
Choose $\eta_i\downarrow0$ with $\delta_i=o(\eta_i^d)$ and take
$a_i=(\eta_i s_i)^d$. In the scaling of Theorem~\ref{th:tangent},
every fixed compact set eventually fits inside the original test ball,
and the rescaled $L^1$ error there is at most $\delta_i/\eta_i^d$.
Apply Theorems~\ref{th:tangent} and~\ref{th:range}.
\end{proof}

\begin{proof}[Proof of Theorem~\ref{th:contrast}]
Rescale as in Theorem~\ref{th:tangent} along any sequence of scales. Every locally uniform limit has
the required growth. On each fixed rank ball the rescaled slope
images eventually lie in $(\overline X\cap V-m)/s_i$. Hence the
pushforward identity gives the measure bounds of
Theorem~\ref{th:liouville} with $D=1/b$ and $\epsilon=2\delta$,
provided $\delta\le1/2$. These bounds pass to the limit. For any
sequence $\theta_i\in\sph$ we may extract a converging subsequence
of the directions and their slopes. The limiting pair belongs to
the subgradient graph of the limit. Thus \eqref{eq:linearLiouville}
gives \eqref{eq:contrast}. Choose $\delta_d$ so small that
$C_d\delta_d<1$. An outer unit normal at $m$ would have zero
displacement along its ray by Theorem~\ref{th:range}, contradicting
\eqref{eq:contrast}.
\end{proof}

\subsection{Boundary obstructions and open questions}\label{sec:closing}
Suppose that a rank is missing. Then $d\ge4$ and $2j<d-1$ for
$j=\dim N_m\ge1$. At every small radius $r$, some point of $X$ on
the sphere about $m$ lies within $O(r^{p_*})$ of every supporting
plane at $m$, where $p_*=2(d-j)/(d-2j)>2$ by
Proposition~\ref{pr:flat}. No neighbourhood of $m$ admits the relative
density bound of Theorem~\ref{th:contrast} with $\delta\le\delta_d$.
In Proposition~\ref{pr:ray} with $d=4$, contact is cubic and the
density ratio in \eqref{eq:four} is $25$ at every scale.

We close with two questions.
\begin{enumerate}
\item \emph{Growth along a single axis.}
For $k=1$ in the plane, Theorem~\ref{th:planar} and
Corollary~\ref{cor:planar-transverse} give $M_U(R)\sim c_U R^2/\log R$
and $|\{U^*\le t\}\cap E^\perp|_1\asymp_U(\log t)^2$.
For the exact equation in $d\ge3$, Theorem~\ref{th:liouville} still
gives the quadratic profile \eqref{eq:profile} when $k=1$.
What is the asymptotic behaviour of $M_U(R)/R^2$? Must
$P_{E^\perp}(\dom U^*)$ be unbounded? Partial conjugation now leaves
a nonlinear equation in the transverse variables, so the kernel
argument for \eqref{eq:plane-linear} no longer applies directly.
\item \emph{Prescribing the normal cone.}
Theorems~\ref{th:range} and~\ref{th:cone-shape} realize every admissible
dimension and every pointed planar sector. For $j\ge3$ and $2j<d-1$,
can one realize every pointed closed convex $j$-dimensional cone up
to isometry as $N_m$, even for a nonsmooth cross-section, with a
smooth density satisfying \eqref{eq:uniform} on a bounded convex support?
\end{enumerate}

\appendix
\contentsgroup{Appendices}
\section{Realizing the normal cones}\label{app:cones}

The dimension bound of Theorem~\ref{th:range} allows considerable
freedom in the shape of the cone. In particular there is no restriction
on the opening of a two-dimensional sector other than pointedness.

\begin{theorem}\label{th:cone-shape}
Let $j\ge2$ and $2j<d-1$. Write $l=d-j$, $n=j-1$, and use coordinates
$(z,b,v)\in\R^l\times\R\times\R^n$. Take a bounded convex open
neighbourhood $W$ of zero in $\R^n$ with smooth boundary of positive
curvatures, or any bounded open interval containing zero if $n=1$.
There is a bounded strictly convex open support $X$ with a smooth
density satisfying \eqref{eq:uniform}, median $0\in\partial X$ and
\begin{equation}\label{eq:cone-normal}
 N_0=\{(0,t,\xi):t+\xi\cdot w\le0\ \text{for all }w\in W\}.
\end{equation}
Thus the tangent cone at the median can be prescribed by giving its
section $W$ transverse to the directions of translation.
\end{theorem}

Taking $W$ to be a ball of arbitrary radius gives circular cones of
every opening. The polar of a pointed planar sector of angle strictly
between zero and $\pi$ is another such sector. Taking an interval
therefore gives every two-dimensional pointed closed convex cone, up
to rotation.

\subsection{The potential}
We use a product as in Section~\ref{sec:ray}, with an angular factor
that has infinite normal derivative on the boundary of $W$. The
quadratic form in the other factor must now include $|v|^2$. This
choice cancels the mixed term between the radial and angular derivatives
in the squared gradient and will give convexity of the support.

Put $\alpha=2l-d-1>0$, $\beta=1/l$ and $A=|y|^2$. Set
\[
 \mathcal C=\{y=(z,b,v):b>0,\ w=v/b\in W\},
 \qquad H=A^l b^{-\alpha},\quad L=H/b.
\]
Write $q$ for the square of the Minkowski functional of $W$, so that
$q(rw)=r^2 q(w)$ for $r>0$ and $W=\{q<1\}$. It is smooth off zero
with $D^2q\asymp I$ there. Indeed the Hessian is positive on the
tangent space to each level by the curvature assumption, while the
radial vector is orthogonal to that space in the Hessian form and
has value $2q$. Use homogeneity and compactness. For an interval the
two half-lines give two positive quadratic coefficients.

Set $\delta=1-q(w)$. Choose a smooth positive $k$ on $W$ with
$D^2k\ge cI$ and $k=\delta^{-\beta}$ near $\partial W$. For example,
take a smooth convex maximum of $\delta^{-\beta}$ and $2+|w|^2$,
agreeing with the larger entry when the difference exceeds $1/2$.
One obtains this maximum by smoothing the absolute value in the
two-variable maximum with a smooth even probability kernel of radius $1/2$.
Define
\begin{equation}\label{eq:cone-potential}
 V(w)=\int_0^1 r^{\alpha-1} k(rw)\dd r,\qquad
 f=1+\tau V,\qquad \Psi(y)=H(y)f(w).
\end{equation}
Here $\tau>0$ will be small. The integral ensures
$\alpha V+w\cdot DV=k$. With $u=b^2/A$, direct differentiation gives
\begin{align}
 \frac{\nabla\Psi}{L}
    &=2lf\,\frac{b y}{A}-(\alpha+\tau k)e_b+(0,0,\tau DV),
                 \nonumber\\
 \frac{|\nabla\Psi|^2}{L^2}
    &=G^2+4l(l-\alpha)u f^2,\qquad
       G=\big((\alpha+\tau k)^2+\tau^2|DV|^2\big)^{1/2}.
                                                     \label{eq:De}
\end{align}
In the second line we used $y\cdot(0,0,DV)=b\,w\cdot DV$.

\subsection{Estimates near the edge}
The function $V$ is smooth and uniformly convex on $W$, and continuous
on $\overline W$ since $\beta<1$. We will use
\begin{equation}\label{eq:angular-bounds}
 D^2V[h,h]\asymp\delta^{-\beta}
       (|h|^2+\delta^{-1}|Dq\cdot h|^2),\qquad
          |DV\cdot h|^2\le C D^2V[h,h].
\end{equation}
For the first estimate differentiate the integral twice. In a collar
where $q>q_0$ and $k=\delta^{-\beta}$, the part with $r^2q(w)>q_0$
has integrand comparable to
\[
  (1-r^2q)^{-1-\beta}|h|^2+
             (1-r^2q)^{-2-\beta}|Dq\cdot h|^2 .
\]
Integrating gives the estimate near the edge, and the bounds on compact
subsets follow from smoothness and $D^2k\ge cI$. A single differentiation
gives $|DV\cdot h|\le C(|h|+\delta^{-\beta}|Dq\cdot h|)$, proving
the second estimate. In particular $G\asymp\delta^{-\beta}$ for fixed
$\tau>0$.

For the convexity argument we also need the behaviour of $|DV|$ with
two derivatives. Put $\theta=w/\sqrt q$. On $q>q_0$ the integral in
\eqref{eq:cone-potential} is
\[
 V(w)=q^{-\alpha/2}\left(
     B_0(\theta)+\tfrac12\int_{q_0}^{q} t^{\alpha/2-1}(1-t)^{-\beta}\dd t
                    \right)
\]
for a smooth $B_0$. The tail from $q$ to $1$ is $\delta^{1-\beta}$
times a smooth function of $\delta$, by substitution. Thus
$\delta^\beta DV$ is a smooth function of $(w,\delta^\beta)$ up to the
edge, with nonzero boundary value $Dq/2$. In particular the outward
radial derivative tends to infinity.

\subsection{The determinant}
For a line increment put $J=|\dot y|^2/A+\dot b^2/b^2$.
Equation~\eqref{eq:HessianH} holds with the additional coordinates,
so $\ddot H/H\asymp J$ and $|\dot L/L|\lesssim\sqrt J$.
Since $\ddot w=-2(\dot b/b)\dot w$, for sufficiently small $\tau$
we obtain
\[
 \frac{\ddot\Psi}{H}
    = f\frac{\ddot H}{H}
      +2\frac{\dot L}{L}Df\cdot\dot w+D^2f[\dot w,\dot w]
    \asymp J+\tau D^2V[\dot w,\dot w]
\]
by \eqref{eq:angular-bounds}. This proves strict convexity in $\mathcal C$.
In the coordinates $(\dot z,\dot b,\dot w)$ the right side is
comparable, for fixed $\tau$, to
$|\dot z|^2/A+\dot b^2/b^2+D^2V[\dot w,\dot w]$, since
$\dot v=b\dot w+w\dot b$ and $W$ is bounded. Hence
\begin{align}
 \det D^2\Psi
 &\asymp H^d A^{-l} b^{-2-2n}\delta^{-1-n\beta}
  = L^{d-1}\delta^{-(d-1)\beta}
  \asymp|\nabla\Psi|^{d-1} .\label{eq:det-cone}
\end{align}
Here $l+n=d-1$, $A^l=Lb^{\alpha+1}$, and the extra power $\delta^{-1}$
in the determinant comes from the normal direction in
\eqref{eq:angular-bounds}.

\subsection{A convex support}
Write $s=z/b$, $R=|(1,s,w)|$. By \eqref{eq:De}, $|\nabla\Psi|^{1/d}$
is $b$ times the $\ell^{2d}$ norm of the pair
\[
 R^{2l/d}G^{1/d},\qquad
 [4l(l-\alpha)]^{1/(2d)}R^{(2l-1)/d}f^{1/d}.
\]
Both entries are strictly convex in $(s,w)$. To prove this we use a
simple observation. For $p>d$, $R^{p/d}h(w)^{1/d}$ is strictly convex
if $h>0$ and $h^{-1/(p-d)}$ is concave. Indeed, for $t>0$ the perspective
$t|(1,s,w)/t|^{p/d}$ is convex and decreases in $t$. Substitute
$t=h^{-1/(p-d)}$. Strictness follows since two distinct vectors
$(1,s,w)$ cannot be positive multiples of one another.

For $f$ the required exponent is $1/\alpha$. Concavity of $h^{-\gamma}$
is equivalent to
\begin{equation}\label{eq:powerconcave}
              h\ddot h\ge(1+\gamma)\dot h^2
\end{equation}
on lines. Thus \eqref{eq:angular-bounds} suffices for $f=1+\tau V$
when $\tau$ is small. For $G$ the exponent is $\gamma=1/(\alpha+1)$.
On compact subsets of $W$, $G=\alpha+\tau k+O_{C^2}(\tau^2)$ and
$D^2 k\ge cI$, so \eqref{eq:powerconcave} holds there for small $\tau$.
Near $\partial W$ we use that \eqref{eq:powerconcave} is preserved
under positive sums and Euclidean norms of positive functions.
For sums this is Cauchy--Schwarz with weights $h_i$. For
$h=(\sum h_i^2)^{1/2}$, use
$h\ddot h=\sum h_i\ddot h_i+\sum\dot h_i^2-\dot h^2$ and
$\dot h^2\le\sum\dot h_i^2$.

It remains to apply this observation to $k$ and $|DV|$ on one fixed
collar. There $k^{-\gamma}=\delta^{\beta\gamma}$ is concave. By the
edge expansion, $|DV|^{-\gamma}=\delta^{\beta\gamma} A_0(w,\delta^\beta)$
with $A_0$ smooth and positive. Put $a=\beta\gamma\in(0,1)$.
The second derivative of $\delta^a$ on a line is at most
$-c\delta^{a-1}(|\dot w|^2+\dot\delta^2/\delta)$ because $D^2q\ge cI$.
All terms differentiating $A_0$ are bounded in absolute value by
$C(\sqrt\delta+\delta^\beta)\delta^{a-1} (|\dot w|^2+\dot\delta^2/\delta)$.
Indeed $\dot A_0=O(|\dot w|+\delta^{\beta-1}|\dot\delta|)$ and
$\ddot A_0=O(\delta^{\beta-1}|\dot w|^2+
\delta^{\beta-2}\dot\delta^2)$, using the chain rule.
This proves concavity on a collar independent of $\tau$. Choose $\tau$
small enough for its compact complement. Both entries of the pair
are now strictly convex, and so is their norm.

Taking the perspective in $b$ proves convexity of
$X=\{y\in\mathcal C:|\nabla\Psi(y)|<1\}$, with strict inequality on
chords between boundary points with different ratios. By \eqref{eq:De}
the gauge $|\nabla\Psi|^{1/d}$ dominates $c|y|$ and diverges at every
nonzero point of $\partial\mathcal C$ approached from within. This
uses $2l>d$ when $b\to0$ and $G\to\infty$ when $w\to\partial W$.
Along each ray it grows linearly from zero. Thus $X$ is bounded and
strictly convex, including chords from the origin.

\subsection{Completion of the proof}
Extend $\Psi$ by its finite limits for $b>0$ and $w\in\partial W$,
by zero at the origin and by $+\infty$ elsewhere. This is a closed
convex extension by continuity on the sides, divergence at $b=0$,
$z\ne0$, and homogeneity at zero. It dominates $c|y|^{d+1}$.
The tangent cone of $\overline X$ at zero is $\overline{\mathcal C}$
since every ray in $\mathcal C$ begins inside $X$. Its polar is
\eqref{eq:cone-normal}, which is also $\partial\Psi(0)$ by homogeneity.
There are no supporting slopes on the other finite boundary points
of the domain, by the infinite radial derivative in $w$.

For $x\notin N_0$ the minimum of $\Psi(y)-x\cdot y$ is therefore
negative and is attained at a unique interior point. For $x\in N_0$
the unique minimizer is zero. As in Proposition~\ref{pr:ray},
$\nabla\Psi^*$ sends $B\cap N_0$ to zero and maps $B\setminus N_0$
diffeomorphically onto $X$. The cone has dimension $j$ and zero
reference mass. By \eqref{eq:det-cone} the resulting probability
density $c_d|\nabla\Psi|^{1-d}\det D^2\Psi$ is smooth on $X$ and
bounded above and away from zero. This proves
Theorem~\ref{th:cone-shape}.

\section{The logarithmic correction in the plane}\label{sec:log-plane}

For one long axis the integral $I(D_t)$ diverges. In the plane
we can determine the resulting correction to the power in
\eqref{eq:gap}. The point is to retain both length scales in
the equation. On one scale the transverse integral is cut off
by the distance from the singularity. On the other it is cut off
by a kernel for a linear equation.

\begin{theorem}\label{th:planar}
Let $d=2$ and $\MA_U=D\mathcal U$ under the normalization of
Theorem~\ref{th:liouville}. If $U$ is nonradial, there are a
unit vector $e$ and a constant $c_U>0$ such that
\begin{equation}\label{eq:plane-log}
       \frac{\log R}{R^2} U(Rx)\longrightarrow c_U(x\cdot e)^2
                           \quad\text{locally uniformly}.
\end{equation}
\end{theorem}

\subsection{A partial Legendre transform}
Choose coordinates $(x,y)$ along $E$ and $E^\perp$ in
\eqref{eq:profile}, so the determinant is $c(x^2+y^2)^{-1/2}$
with $c=D/(2\pi)$. We conjugate in $x$ alone. For comparison,
Jin and Xiong \cite{JX} use a partial Legendre transform for
a density $|y|^\alpha$, $\alpha>-1$, depending on one coordinate.
Here the dependence on $x$ will supply a cutoff in a logarithm.

The function $U$ is strictly convex. Otherwise a nonsingleton
contact set contains no line and has an exposed point as in the
proof of Lemma~\ref{lem:reflection}. Lemma~\ref{lem:exposed}
forces this point to be zero, contrary to differentiability
there and Theorem~\ref{th:dimension}. Thus $U$ is $C^2$ with
positive definite Hessian off zero by interior regularity on
small sections \cite[Theorem~2.13 of v1]{dephilippisfigalli},
and $C^1$ everywhere by convexity.

We first extract two bounds from Lemma~\ref{lem:short-plane}
and \eqref{eq:diam-infty}.
For any small $\delta>0$ we have
\begin{equation}\label{eq:plane-rough}
 M_U(R)\lesssim R^2\log(2+R)\quad(R\ge1),\qquad
 |U_y(x,y)|\lesssim_\delta (1+|x|+|y|)^\delta .
\end{equation}
Indeed $l_2(t)$ is bounded below at infinity, so
$a(t)^2\lesssim t\log(2+t)$ by \eqref{eq:global-volume}. Maximizing
in height gives the first bound. The proof of
\eqref{eq:diam-infty} gives $l_2(t)=t^{o(1)}$ and
$a(t)=t^{1/2+o(1)}$. Summing \eqref{eq:rotate} over doublings
bounds the angular error by $O_\delta(t^{-1/2+\delta})$.
Hence $\sup_{K_t}|P_{E^\perp}z|\lesssim_\delta t^\delta$ for
$t\ge1$. Slopes over $R B$ belong to $K_{M_U(2R)}$ by secants,
which gives the second bound after decreasing $\delta$.

Put
\[
 H(p,y)=\sup_x\{px-U(x,y)\},\qquad T=H_p,\qquad h(p)=H(p,0).
\]
Since $U(x,0)=|x|^{2+o(1)}$ at infinity by \eqref{eq:profile},
the inequality
\[
                 U(x,y)\ge 2U(x/2,0)-U(0,-y)
\]
confines the maximizers to a compact set for bounded $(p,y)$.
Strict convexity gives a unique maximizer $x=T(p,y)$, continuous
in $(p,y)$, and $H_y=-U_y(T,y)$. Put $L=1+|p|+\sqrt{|y|}$. Then
\begin{equation}\label{eq:plane-H}
          |T|\lesssim_\delta L^{1+\delta},\qquad
          |H_y|\lesssim_\delta L^\delta .
\end{equation}
In fact comparison with $x=0$ gives
$2U(T/2,0)\le |p T|+U(0,y)+U(0,-y)$, and
$U(0,\pm y)\lesssim_\eta 1+|y|^{1+\eta}$ by
\eqref{eq:plane-rough}. Take $\eta$ sufficiently small relative
to $\delta$, then use the derivative bound again.

For $P>1$ set $b(P)=h(P)/P^2$. The one-dimensional conjugate
of \eqref{eq:profile} gives
\begin{equation}\label{eq:slow}
      \frac{h(Pu)}{P^2 b(P)}\longrightarrow u^2
             \quad\text{locally in }C^1,\qquad
      b(P)=P^{o(1)},\qquad b(P)\gtrsim 1/\log P
\end{equation}
at infinity. Indeed take $P=M_U(R)/R$, which assumes all large
values. On the line the limiting profile is $x^2$, whose conjugate is
$u^2/4$. Thus $h(Pu)/M_U(R)\to u^2/4$, since superlinear
growth of the limit on the line confines the maximizing points
on compact intervals of $u$. Convexity gives derivative convergence.
The remaining bounds follow from \eqref{eq:gap} and
\eqref{eq:plane-rough}. In particular, for any small $\delta>0$
and large $P$,
\begin{equation}\label{eq:slow-control}
 |h'(Pu)|\lesssim_\delta P b(P)(1+|u|)^{1+\delta}.
\end{equation}
For $|u|>1$ iterate $b(2P)\le2^\delta b(P)$ and use
\eqref{eq:slow} on $1\le|u|\le2$.

\subsection{The boundary identity}
When $y\ne0$, the Schur complement gives
\[
 H_{yy}=-\frac{\det D^2U(T,y)}{U_{xx}(T,y)}
       =-\frac{c H_{pp}}{\sqrt{T^2+y^2}}
       =-c\,\partial_p\operatorname{arsinh}(T/|y|).
\]
For $y>0$ use angular brackets for the average at $y,-y$, keeping
$y$ positive in denominators. Define
\[
 B=\langle H\rangle-h,\qquad
 F=\big\langle\operatorname{arsinh}(T/y)-(T-h')/y\big\rangle .
\]
Thus
\begin{equation}\label{eq:plane-linear}
 B_{yy}+(c/y)B_{pp}=-c\,\partial_p F,\qquad
                    B(p,0)=B_y(p,0)=0 .
\end{equation}
Averaging produces both zero traces without assuming any symmetry
of the solution. We interpret $p$ derivatives distributionally.

The kernel
\[
       \mathsf{P}_s(p)=\frac{s^2}{2(p^2+s^2)^{3/2}},\qquad s=2\sqrt{cy},
\]
has integral one and solves the homogeneous equation in
\eqref{eq:plane-linear}. In the variable $s$ the operator is a
multiple of $\partial_{ss}-s^{-1}\partial_s+\partial_{pp}$.
Let $\Phi_P(p,y)=(\mathsf{P}_s*\mathsf{P}_P)(p)$, with convolution in $p$.
Primes on kernels denote $p$ derivatives.

\begin{lemma}\label{lem:plane-green}
For $P>1$,
\begin{equation}\label{eq:green}
       \int_0^\infty\!\int_{\R}
          (\Phi_P'-\Phi_1') F\dd p\dd y=0 .
\end{equation}
\end{lemma}

\begin{proof}
Here are the kernel bounds we will also use in evaluating the
identity. For $0<r\le L$ and $j=0,1$,
\begin{equation}\label{eq:kernel-error}
 |\partial_p^j(\mathsf{P}_L*\mathsf{P}_r-\mathsf{P}_L)(p)|
   \lesssim (r/L)L^{-1-j}(1+|p|/L)^{-3-j}.
\end{equation}
For $j=0$ the same holds with $\mathsf{P}_L$ replaced in both terms by
$L\partial_L \mathsf{P}_L$. To see this, scale to $L=1$. On $|p|\le2$
use the first moment $O(r)$ of $\mathsf{P}_r$. For $|p|>2$, translations
by at most $|p|/2$ give the same estimate with the decay of the
next derivative. On the complement $|q|>|p|/2$, the tail mass
of $\mathsf{P}_r(q)$ is $O(r^2/p^2)$ and
$|\partial_q^j \mathsf{P}_r(q)|\lesssim r^2 |p|^{-3-j}$.
For $j=1$ transfer the derivative to this kernel by parts.
The endpoint term is $O(r^2|p|^{-6})$. This proves
\eqref{eq:kernel-error}.

Put $K=\Phi_P-\Phi_1$. Green's identity on $0<y_0<y<y_1$ gives
\[
 c\int_{y_0}^{y_1}\!\int_{\R}K'F\dd p\dd y
   =\left[\int_{\R}(K B_y-K_y B)\dd p\right]_{y_0}^{y_1}.
\]
Integration by parts in $p$ is justified by
\eqref{eq:plane-H} and the kernel decay, or by first cutting off
in $p$. At the upper edge the leading kernels cancel. By
\eqref{eq:kernel-error}, for $s>P$,
\[
 |\Phi_P-\Phi_1|+y|\partial_y(\Phi_P-\Phi_1)|
              \lesssim P s^{-2}(1+|p|/s)^{-3}.
\]
The upper boundary term is $O_\delta(Ps^{-1+\delta})$ as
$y_1\to\infty$, since
$|B|/y+|B_y|\lesssim_\delta(1+|p|+s)^\delta$.
At zero, $B/y$ and $B_y$ tend locally uniformly to zero.
The kernels and $y$ times their $y$ derivatives are bounded by
$C_P(1+|p|)^{-3}$ for small $y$, using
$|s\partial_s \mathsf{P}_s|\le C \mathsf{P}_s$. Dominated convergence gives the
identity. The absolute convergence of the paired integral follows
also from the estimates below.
\end{proof}

\subsection{Comparing the two scales}\label{sec:balance}
Define
\[
   A(P)=-\int_\R \mathsf{P}_P'(p)h'(p)\dd p,\qquad
   A_P(y)=-\int_\R\Phi_P'(p,y)h'(p)\dd p.
\]
By \eqref{eq:slow} and \eqref{eq:slow-control},
$A(P)\sim2b(P)$, since $-\int \mathsf{P}_1'(u)\,2u\dd u=2$.
We shall prove
\begin{equation}\label{eq:balance}
       A(P)\log\frac{P}{A(P)}
            =2\int_1^P A(s)\frac{\dd s}s+O(1+A(P)).
\end{equation}
The left side comes from integrating the nonlinear flux up to
height of order $P^2$. The integral on the right comes from
the kernel at scale $\sqrt y$. It is essential that the error
in \eqref{eq:balance} has no logarithmic multiplier.

\begin{proof}[Proof of \eqref{eq:balance}]
Put $Y=P^{3/2}$. We split \eqref{eq:green} at $Y$ for the term
with $\Phi_P$ and at one for the term with $\Phi_1$, using a
common upper cutoff. Constants below may depend on the solution.
Fix $\delta=1/100$ in \eqref{eq:plane-H}.

\smallskip\noindent\emph{Below the splitting height.}
We claim that
\begin{equation}\label{eq:near-flux}
    -\int_0^Y\!\int_\R\Phi_P' F\dd p\dd y
            =A(P)\log\frac{Y}{P A(P)}+O(A(P)).
\end{equation}
For $L\ge P$ and $y\le Y$, convexity in $p$ gives
\[
 \int_{-L}^{L}|T(p,\pm y)-h'(p)|\dd p
                       \lesssim L^{1+\delta}\sqrt y .
\]
Indeed $|H(p,\pm y)-h(p)|\lesssim y L^\delta$ on $[-2L,2L]$.
Bound $T$ by secants of step $\sqrt y$ on either side.
The error in the secants is $O(\sqrt y\, L^\delta)$, and the
integral of $h'(p+\sqrt y)-h'(p-\sqrt y)$ is bounded by the
displayed right side using \eqref{eq:plane-H}.

Replacing $F$ by $\operatorname{arsinh}(h'/y)$ therefore costs
$O(P^{-1+\delta}\sqrt Y)$. Indeed the pointwise error is at most
$2\langle |T-h'|\rangle/y$, and one sums over dyadic intervals
using $|\Phi_P'|\lesssim P^{-2}(1+|p|/P)^{-4}$.
Replacing $\Phi_P'$ by $\mathsf{P}_P'$ costs the same by
\eqref{eq:kernel-error}, using $s/P\lesssim\sqrt y/P$ and
$|\operatorname{arsinh}(h'/y)|\le |h'|/y$.
Both errors are $O(P^{-1/4+\delta})=o(A(P))$, since
$A(P)\sim2b(P)\gtrsim1/\log P$.
For $q\in\R$,
\[
 \int_0^Y\operatorname{arsinh}(q/y)\dd y
 =Y\operatorname{arsinh}(q/Y)+q\operatorname{arsinh}(Y/|q|)
 =q\log(Y/|q|)+O(|q|),
\]
where the last estimate as written applies for $|q|\le Y$, with
value zero at $q=0$. For $|q|>Y$ the error is bounded by
$C |q|(1+\log(|q|/Y))$. With $q=h'(p)$ replace $|q|$ in the
logarithm by $P A(P)$ at an integrated cost $O(A(P))$.
Indeed $P A(P)\le Y$ for large $P$ and, writing
$z=|h'(Pu)|/(P A(P))$, the total error divided by $A(P)$ is
bounded by
\[
              C\int |\mathsf{P}_1'(u)|\,z(1+|\log z|)\dd u\le C'
\]
by \eqref{eq:slow-control}. For $z\le1$ the factor
$z|\log z|$ is bounded, and for $z>1$ the decay of
$|\mathsf P_1'|$ absorbs the extra logarithm. This proves \eqref{eq:near-flux}.
The integral with parameter one below height one is finite by
the same estimates.

\smallskip\noindent\emph{Above the splitting height.}
There we can replace $F$ by $h'/y$. For any real $q$,
$|\operatorname{arsinh} q-q|\lesssim |q|^{3/2}$.
Thus, with $L=P+s$, \eqref{eq:plane-H} and
\eqref{eq:kernel-error} give
\[
    \int_\R |\Phi_P'(F-h'/y)|\dd p
          \lesssim y^{-3/2} L^{(1+3\delta)/2}.
\]
The integral from $Y$ to $P^2$ is
$O(P^{(1+3\delta)/2}Y^{-1/2})$, and that from $P^2$ to infinity
is $O(P^{(-1+3\delta)/2})$. The corresponding integral for
parameter one above height one is bounded.

It remains to compare $A_P(y)$ and $A_1(y)$. Equations
\eqref{eq:kernel-error} and \eqref{eq:slow-control} yield
\[
 \begin{aligned}
 |A_P(y)-A(P)|&\lesssim (s/P) A(P) &&(s\le P),\\
 |A_P(y)-A(s)|&\lesssim (P/s) A(s) &&(s\ge P)
 \end{aligned}
\]
for large $P$. The second bound also holds with $P=1$ and $s\ge1$.
For $s\ge P$ we have $A(s)\lesssim(s/P)^\delta A(P)$ by the
dyadic argument following \eqref{eq:slow}. Hence, writing
$y_P=P^2/(4c)$ and using $\dd y/y=2\dd s/s$,
\[
 \begin{aligned}
 &\int_Y^{y_P} A_P(y)\frac{\dd y}{y}
       -\int_1^{y_P} A_1(y)\frac{\dd y}{y}
       +\int_{y_P}^\infty(A_P(y)-A_1(y))\frac{\dd y}{y}\\
 &\hspace{7mm}= A(P)\log(P^2/Y)
               -2\int_1^P A(s)\frac{\dd s}s+O(1+A(P)).
 \end{aligned}
\]
The fixed factors $4c$ and $2\sqrt c$ at the endpoints cost
$O(A(P))$ and $O(1)$. Adding \eqref{eq:near-flux} replaces the
logarithm by $\log(P/A(P))$, proving \eqref{eq:balance}
by \eqref{eq:green}.
\end{proof}

\begin{proof}[Proof of Theorem~\ref{th:planar}]
Set $J(t)=\int_0^t A(e^u)\dd u$. We have $J(t)\to\infty$ by
\eqref{eq:slow} and $\log J'=o(t)$. By \eqref{eq:balance},
\[
           J'(t)(t-\log J'(t))=2J(t)+O(1+J'(t)).
\]
Thus $J'/J=(2+o(1))/t$, giving $J=t^{2+o(1)}$ and
$J'=t^{1+o(1)}$. Substitution back gives
\[
           \frac{J'}J-\frac2t=O\left(\frac{\log t}{t^2}\right).
\]
The error is integrable, so $J(t)/t^2$ has a positive finite
limit $a$. Hence $A(P)\sim2a\log P$ and $h(P)\sim aP^2\log P$.
Since $h'(P)\sim2aP\log P$ by \eqref{eq:slow}, conjugacy gives
$U(R,0)=P h'(P)-h(P)\sim R^2/(4a\log R)$ for $R=h'(P)$.
Equation~\eqref{eq:profile} concludes the proof.
\end{proof}

\begin{corollary}\label{cor:planar-transverse}
Under the hypotheses of Theorem~\ref{th:planar}, let $E=\R e$ and
$K_t=\{U^*\le t\}$. As $t\to\infty$,
\[
 \diam K_t\sim 4\sqrt{2 c_U}\,\sqrt{\frac{t}{\log t}},\qquad
 |K_t\cap E^\perp|_1\asymp_U(\log t)^2 .
\]
In particular $P_{E^\perp}(\dom U^*)$ is unbounded, so the bounded
cross-section property of Corollary~\ref{cor:cylinder} fails at $k=1$.
\end{corollary}

\begin{proof}
At fixed $p$, the minimum of $U^*(p,q)$ over $q$ equals $h(p)$,
attained at $q=U_y(T(p,0),0)$. Thus the endpoints of $P_E K_t$
solve $h(p)=t$. Since $h(\pm P)\sim P^2\log P/(4c_U)$, their
absolute values are asymptotic to $\sqrt{8c_U t/\log t}$.
Now $K_t/a(t)\to\frac12\bb_E$ gives the asserted diameter.

By Lemma~\ref{lem:short-plane} and \eqref{eq:diam-infty},
$\rho=l_2(t)/l_1(t)=t^{-1/2+o(1)}$. The circular average of
$(\cos^2\phi+\rho^2\sin^2\phi)^{-1/2}$ is asymptotic to
$(2/\pi)\log(1/\rho)$, by comparison near each zero of $\cos\phi$
with $(s^2+\rho^2)^{-1/2}$ in angular distance $s$.
Hence $I(D_t)\sim(\log t)/\pi$. The same lemma and
\eqref{eq:global-volume} give
$|K_t\cap E^\perp|_1\asymp_U t I(D_t)/a(t)^2\asymp_U(\log t)^2$.
\end{proof}

\addtocontents{toc}{\protect\par\protect\smallskip}
\section*{Lean Formalization}
The results of this paper have been formalized in Lean~4.
The source code and a guide matching the statements in the paper to
their Lean counterparts are available in the
\href{https://github.com/Alex-Sanchez-666/singular-monge-ampere-lean}{\mbox{GitHub repository}}.

\section*{Acknowledgments}
We acknowledge GeWu SciLab for providing the collaborative research
environment in which this project was developed.
Bohrium's Large Knowledge Model (LKM) was used for the initial
literature search.

\section*{AI USE DECLARATION}
OpenAI GPT-6.2 Astra assisted in developing the proof of uniqueness
on $\R^d$ in Theorem~\ref{th:unique}. Qwen4-Max agents in a private
research group on GeWu~SciLab checked that argument.

OpenAI GPT-6.3 Astra assisted with the localization in
\eqref{eq:reciprocal}, the section estimates in Section~\ref{sec:scale},
the projected equation in Proposition~\ref{pr:project}, and the rigidity
and propagation arguments in Sections~\ref{sec:angular} and~\ref{sec:gap}. It also assisted
with the classification and limiting profiles in Section~\ref{sec:spectrum},
the boundary examples in Section~\ref{sec:ray} and Appendix~\ref{app:cones},
the range and tangent theorems in Sections~\ref{sec:range} and~\ref{sec:tangent},
and the partial Legendre transform and kernel estimates in
Appendix~\ref{sec:log-plane}.
The reflection, transverse section and ellipsoid arguments in
Section~\ref{sec:spectrum} draw on related work on power-law transport
within the same project.

Google's Gemini 4 Carbon assisted in extending the cylinder conclusion
of Theorem~\ref{th:liouville}(2) to perturbed measures
(Section~\ref{sec:short-plane}), deriving the transverse growth estimate
in Corollary~\ref{cor:planar-transverse} and refining the proofs of
Lemmas~\ref{lem:exposed}, \ref{lem:views}, \ref{lem:ball}
and~\ref{lem:least}.

The GPT and Gemini models also assisted with literature searches, proof
checks and writing. OpenAI models also assisted in writing and checking
the Lean formalization.

\end{document}